\documentclass[11pt,a4paper,reqno]{amsart}
\usepackage[T1]{fontenc}
\usepackage{lmodern,microtype,amssymb,mathtools,geometry,enumitem}
\usepackage{booktabs,array,xcolor,tikz,needspace}
\usetikzlibrary{arrows.meta}
\definecolor{ink}{gray}{.11}
\definecolor{teal}{rgb}{.03,.30,.38}
\definecolor{brick}{rgb}{.55,.23,.14}
\usepackage[hidelinks,pdfauthor={Longfei Li},pdftitle={On a Thom--Sebastiani Theorem for Lefschetz Fibrations}]{hyperref}
\usepackage{bookmark}
\setlist[enumerate]{leftmargin=2em,itemsep=3pt,topsep=5pt}
\setlist[itemize]{leftmargin=1.8em,itemsep=3pt,topsep=5pt}
\newtheorem{thm}{Theorem}[section]
\newtheorem{prop}[thm]{Proposition}
\newtheorem{lem}[thm]{Lemma}
\newtheorem{cor}[thm]{Corollary}
\newtheorem{main}{Theorem}

\theoremstyle{definition}
\newtheorem{defn}[thm]{Definition}
\newtheorem{ex}[thm]{Example}
\theoremstyle{remark}
\newtheorem{rem}[thm]{Remark}
\newcommand{\kk}{\mathbf{k}}
\newcommand{\R}{\mathbb R}
\newcommand{\Z}{\mathbb Z}
\newcommand{\C}{\mathbb C}
\newcommand{\Ainf}{A_\infty}
\newcommand{\Linf}{L_\infty}
\newcommand{\catA}{\mathcal A}
\newcommand{\catB}{\mathcal B}
\newcommand{\catT}{\mathcal T}
\newcommand{\g}{\mathfrak g}
\newcommand{\D}{\mathcal D}
\newcommand{\BarC}{\mathrm B}

\newcommand{\id}{\mathrm{id}}
\newcommand{\im}{\operatorname{im}}
\newcommand{\Hom}{\operatorname{Hom}}
\newcommand{\orline}{\operatorname{or}}
\newcommand{\FS}{\operatorname{FS}}
\newcommand{\Tw}{\operatorname{Tw}}

\newcommand{\MC}{\operatorname{MC}}
\newcommand{\tens}{\otimes_{\!\Delta}}

\newcommand{\HH}{\mathsf H}
\newcommand{\VV}{\mathsf V}
\newcommand{\DD}{\mathsf D}
\newcommand{\eps}{\varepsilon}

\newcommand{\arx}[1]{\href{https://arxiv.org/abs/#1}{\texttt{arXiv:#1}}}

\tikzset{pt/.style={circle,fill=ink,inner sep=1.65pt},arrow/.style={-{Stealth[length=2.05mm]},line width=1pt}}
\numberwithin{equation}{section}
\begin{document}

\title[Thom--Sebastiani for Lefschetz fibrations]{On a Thom--Sebastiani Theorem\\ for Lefschetz Fibrations}
\author{Longfei Li}
\date{}
\begin{abstract}
We study the tensor product conjecture of Auroux, Katzarkov and Orlov for the Fukaya--Seidel category of a sum of Lefschetz fibrations. For generic planar configurations we construct a Maurer--Cartan element in a scalar polygon model of the algebra of the infrared. Its deformation is isomorphic to the $\Ainf$ tensor product of the two deformed factors. We compute mixed higher compositions, including a fourth product arising from two ternary products.

A second model of the sum may have different crossing coefficients. For diagonal crossings we prove that a finite test using binary compositions on cohomology characterizes the tensor product up to an $\Ainf$-isomorphism fixing the objects. In certain nonformal families the higher products of one factor force this test to hold. We deduce a conditional Thom--Sebastiani formula for split-closed derived categories, assuming a compatible polygon model for split-generators of the sum and triviality of the relevant crossing periods. Constructing such a model from geometric counts remains open in general.
\end{abstract}
\maketitle
\tableofcontents

\section{Introduction}\label{sec:intro}

\subsection{The Thom--Sebastiani question}
Let $(X_1,W_1)$ and $(X_2,W_2)$ be Landau--Ginzburg models with complex-valued holomorphic Morse potentials and finitely many critical points. Consider their sum
\[
 W_1\boxplus W_2:X_1\times X_2\longrightarrow\C,\qquad
 (x_1,x_2)\longmapsto W_1(x_1)+W_2(x_2).
\]
The critical points are pairs of critical points of the factors. If their critical values are $A=\{a_i\}$ and $B=\{b_j\}$, the critical values of the sum form the configuration
\[
                         C=A+B=\{c_{ij}=a_i+b_j\}.
\]
We assume that the critical values in each of the three configurations are distinct.

When $W_1$, $W_2$ and $W_1\boxplus W_2$ are Lefschetz fibrations, how is the Fukaya--Seidel category of the sum related to those of the two factors? We consider the tensor product conjecture of Auroux, Katzarkov and Orlov (AKO) \cite[Conjecture~1.3]{AKO}. In the split-closed setting the proposed equivalence takes the form
\begin{equation}\label{eq:ako}
 D^\pi\FS^\to(W_1\boxplus W_2)
     \simeq D^\pi\big(\FS^\to(W_1)\tens\FS^\to(W_2)\big).
\end{equation}
Here $\FS^\to$ denotes the directed category of vanishing cycles for a distinguished system of paths. We write $D^\pi(\mathcal D)=\operatorname{Kar}H^0\Tw(\mathcal D)$ for the idempotent completion of the homotopy category of finite twisted complexes, in keeping with the derived convention of \cite[Section~3.1]{AKO}. We form the tensor product at the $\Ainf$ level.

Our geometric result, Theorem~\ref{main:ako}, is conditional. We assume a scalar polygon model for a collection of split-generators of the sum, with diagonal crossings and reference rows and columns modelling the factors. Constructing this comparison from geometric counts for general Lefschetz fibrations lies outside the proof. Once the comparison is given, we can test the remaining condition by comparing the two binary products around finitely many squares of cohomology arrows.

In \cite[Section~6.3]{AKO} the authors describe the morphism spaces and certain binary products. One difficulty is to understand the higher compositions when both factors have nonzero higher operations. For a tensor product description in the case of Brieskorn--Pham singularities see \cite[Theorem~1.1]{FU}.

The algebra of the infrared, introduced by Gaiotto, Moore and Witten \cite{GMW}, suggests a way to separate this problem into two questions. In the construction of Kapranov, Kontsevich and Soibelman \cite{KKS}, a finite configuration $A$ with coefficients determines an $\Linf$-algebra $\g_A$. A choice of direction gives a directed algebra $R_A$ and an $\Linf$-morphism
\[
             \Phi_A:\g_A\longrightarrow C^{\geq 1}_{\rm dir}(R_A,R_A)[1].
\]
A Maurer--Cartan element $\gamma_A$ defines a deformation $R_{A,\gamma_A}$. Conjecture~14.10 of \cite{KKS} proposes to construct such an element by signed counts of isolated solutions and to identify the deformation with the Fukaya--Seidel algebra. For the construction using perverse schobers see \cite{KSS}, and for an extension to elliptic curve-valued potentials see \cite{Li}.

Given $\gamma_A$ and $\gamma_B$, we can first ask how to construct an element $\Gamma$ on $C$ whose deformation realizes the tensor product. We can then ask how to recognize this tensor product if a separate construction on the sum gives an element $\beta$. The first question makes sense for arbitrary polygon coefficients satisfying the Maurer--Cartan equation. In the second question, even the signs of the simplest mixed polygons matter.

\subsection{The elementary parallelogram}
For each $b_j$ the translate $A+b_j$ is called a row, and for each $a_i$ the translate $a_i+B$ is called a column. We copy the edge complexes to the rows and columns and put the zero complex on every other edge. Take one forward edge $e$ of $A$ and one forward edge $f$ of $B$. The two paths $ef$ and $fe$ with the same initial point bound a parallelogram.

Suppose first that each factor consists of just two points, and that the slope of $e$ is smaller than that of $f$. Neither factor has a finite polygon. Only $ef$ is an increasing path, so in the undeformed algebra the composition in the opposite order is zero. The tensor product requires, in travel order,
\[
       m_2(x,y)=x\otimes y,\qquad
       m_2(y,x)=(-1)^{|x||y|}x\otimes y .
\]
We obtain the missing product by assigning the graded transposition to the parallelogram. The same prescription works in all arities once the factor polygons are included.

\subsection{Main results}
We work over a field $\kk$ of characteristic zero. Each vertex algebra is $\kk$ and each forward edge carries a bounded finite-dimensional cochain complex. We use the fully marked polygon model of Section~\ref{sec:model}. Unless otherwise stated, the nonempty configurations $A,B$ and the chosen direction satisfy Definition~\ref{def:generic}. Genericity is imposed on the factor coordinates, so all equalities $c_{ij}=a_i+b_j$ are retained. Theorems~\ref{main:mc}--\ref{main:recognition} concern this algebraic model and make no assumption on the origin of its coefficients.

Let $\iota_j$ and $\iota_i'$ denote the maps on polygon coefficients induced by the row and column inclusions, in the coordinates of Definition~\ref{def:coords}. Put
\[
        J(\xi,\eta)=\sum_j\iota_j\xi+\sum_i\iota'_i\eta .
\]
For each pair $e,f$ let $\tau_{ef}$ be the graded transposition from the upper path to the lower path of its parallelogram. Put $\tau=\sum_{e,f}\tau_{ef}$.

\begin{main}[The product Maurer--Cartan element]\label{main:mc}
The element $\tau$ is a Maurer--Cartan element of $\g_C$. The map
\[
                  J:\g_A\oplus\g_B\longrightarrow\g_C^\tau
\]
is an injective strict $\Linf$-morphism. In particular, the formula
\begin{equation}\label{eq:Gamma}
   \Gamma=\gamma_A\boxplus\gamma_B
   =\tau+\sum_j\iota_j\gamma_A+\sum_i\iota_i'\gamma_B
\end{equation}
defines a map $\MC(\g_A)\times\MC(\g_B)\longrightarrow\MC(\g_C)$ compatible with Maurer--Cartan homotopies.
\end{main}

Here $\g_C^\tau$ denotes the twist of $\g_C$ by $\tau$. The next result describes the directed algebra associated to \eqref{eq:Gamma}. We use the tensor product defined by the associahedral diagonal $\Delta$ of \cite[Section~4]{LM}.

\begin{main}[Algebraic Thom--Sebastiani formula]\label{main:ts}
There is a strictly unital $\Ainf$-isomorphism
\begin{equation}\label{eq:TS}
        R_{C,\gamma_A\boxplus\gamma_B}
           \ \simeq\ R_{A,\gamma_A}\tens R_{B,\gamma_B}.
\end{equation}
It fixes the object labels $(i,j)$. Its linear term sends a path in $C$ to the tensor product of its two projected paths with the sign of the graded permutation.
\end{main}

The mixed coefficients of \eqref{eq:Gamma} are supported on parallelograms. The mixed operations in \eqref{eq:TS} can have arbitrarily large arity as the configurations vary. For example, suppose $m_p(a_1,\ldots,a_p)=u$ and $m_q(b_1,\ldots,b_q)=v$, where the inputs have degree zero and $p,q\geq 2$. We show that one of the operations of the deformed algebra is
\[
 m_{p+q-2}(a_1\otimes b_1,a_2,\ldots,a_{p-1},
                 a_p\otimes b_2,b_3,\ldots,b_q)=u\otimes v .
\]
We omit the identity in a stationary factor. Section~\ref{sec:mixed} gives a formula for homogeneous inputs and other positions of the two mixed arguments.

\subsection{Recognition of the tensor product}
Fix homogeneous bases of the elementary edge complexes. Suppose $\beta$ is another Maurer--Cartan system on the sum. On each pair of components choose one reference row and one reference column whose data agree with the given factors. Allow all other copies of the pure operations and differentials to vary. Assume that the only mixed coefficients are elementary transpositions multiplied on each pair of basis arrows by an invertible scalar. We call this the \emph{diagonal crossing condition}. This condition concerns finite coefficients. It permits mixed rooted operations of higher arity.

For each factor, form the graph with one edge for each elementary basis arrow, keeping parallel edges distinct. Attach a two-cell for each nonzero matrix entry of a differential or polygon map, along the input path followed by the reverse of the output path. Write $G,H$ for the first integral homology groups of the two resulting complexes. Write $\rho_{ef}$ for the ratio of the vertical-first product and the horizontal-first product after removing the Koszul sign. The periods around pairs of cycles define a bicharacter
\[
   \chi:G\times H\longrightarrow\kk^\times,\qquad
    \chi([z],[w])=\prod_{e,f}\rho_{ef}^{\,z_e w_f}.
\] There are subgroups $G_0\subset G$, $H_0\subset H$ obtained by taking cycles of homogeneous cohomology arrows, as in Section~\ref{sec:coho}. We work separately on each pair of connected components.

\begin{main}[Recognition]\label{main:recognition}
Under the diagonal crossing condition, the following are equivalent.
\begin{enumerate}[label=\textup{(\roman*)}]
\item $\chi$ is trivial on $G_0\times H_0$.
\item The cohomology category of $R_{C,\beta}$ is isomorphic to $H^*(R_{A,\gamma_A})\otimes H^*(R_{B,\gamma_B})$ as a graded category with the given objects.
\item $R_{C,\beta}$ is $\Ainf$-isomorphic to $R_{A,\gamma_A}\tens R_{B,\gamma_B}$ by a strictly unital map fixing the objects.
\end{enumerate}
The condition in \textup{(i)} can be tested using only the two binary compositions around a finite collection of squares on cohomology.
\end{main}

The object labels in this theorem are important. In the derived category we may change the generators. Even with this freedom a single crossing sign can change the answer. For two Kronecker factors we compute that the first Hochschild cohomology has dimension six for the ordinary product and dimension two for a nontrivial period. We also give an example with essential ternary products in both factors.

\subsection{The conditional theorem for Lefschetz fibrations}
We apply the construction to Landau--Ginzburg models whose potentials $W_1,W_2$ and $W_1\boxplus W_2$ are Lefschetz fibrations in a setting where the directed Fukaya--Seidel categories are defined. Put
\[
  \mathcal F_1=\FS^\to(W_1),\qquad \mathcal F_2=\FS^\to(W_2),
  \qquad \mathcal F=\FS^\to(W_1\boxplus W_2).
\]
We use strictly unital models. A \emph{labelled comparison} is a zigzag of strictly unital $\Ainf$-functors fixing the given object labels and inducing quasi-isomorphisms on every morphism complex. In $D^\pi(\mathcal F)$ we take the full $\Ainf$-subcategory of a collection of objects using representatives in the enhancement by perfect modules.

\begin{main}[Conditional Thom--Sebastiani theorem for Lefschetz fibrations]\label{main:ako}
Suppose the critical configurations and the chosen direction satisfy Definition~\ref{def:generic}. Assume the following.
\begin{enumerate}[label=\textup{(\arabic*)}]
\item There are split-generators $(L_{ij})$ of $D^\pi(\mathcal F)$ whose full $\Ainf$-subcategory admits a labelled comparison with a scalar polygon model $R_{C,\beta}$ satisfying the diagonal crossing condition of Definition~\ref{def:diagonal}.
\item The reference rows and columns are compatible with $\mathcal F_1$ and $\mathcal F_2$, respectively. For connected elementary graphs this means a labelled comparison of one row with $\mathcal F_1$ and one column with $\mathcal F_2$. In general use the componentwise condition of Definition~\ref{def:slices}.
\item On each pair of components the period pairing of $\beta$, computed with these reference slices, is trivial on $G_0\times H_0$.
\end{enumerate}
Then
\[
              D^\pi(\mathcal F)\simeq
                      D^\pi(\mathcal F_1\tens\mathcal F_2).
\]
If the collection consists of the original labelled vanishing cycles, there is already a labelled comparison of $\mathcal F$ with $\mathcal F_1\tens\mathcal F_2$.
\end{main}

The distinction between two elements on $C$ is essential. Theorem~\ref{main:mc} constructs $\Gamma$ from the two factors. In Theorem~\ref{main:ako} the element $\beta$ comes from a model of the sum. We compare the resulting categories without assuming a Maurer--Cartan homotopy between $\beta$ and $\Gamma$.

Assumption \textup{(3)} can be checked from the two products around squares of cohomology arrows. It follows automatically if either filled graph has zero integral first homology. For sign-valued periods, vanishing with $\mathbb F_2$ coefficients suffices. The ground field of the categories still has characteristic zero.

There is also an application depending only on the labelled type of one factor. For example, suppose it has minimal model
\[
  0\xrightarrow{x_1}1\xrightarrow{x_2}2\xrightarrow{x_3}3,\qquad
  u:0\longrightarrow 3,\qquad m_3(x_1,x_2,x_3)=u,
\]
where $|x_i|=0$, $|u|=-1$ and the displayed arrows and operation exhaust the strictly forward basis and the nonzero reduced products. Then \textup{(1)} and \textup{(2)} imply \textup{(3)} for any second factor. Corollary~\ref{cor:chord} extends this to several higher operations of different arities. Both factors can be nonformal. Proposition~\ref{prop:intervals} determines exactly when the labelled category in this family forces the vanishing of its subgroup of cycle degrees in every polygon presentation.

The construction of compatible geometric models is a separate problem. For the split equation, Proposition~\ref{prop:split} describes the support of isolated solutions with two moving components. A signed count with this support, and its comparison with the category of vanishing cycles, require further geometric input. We state the geometric input explicitly in Section~\ref{sec:ako}.

\subsection{Proof and organization}
We give the polygonal construction in Section~\ref{sec:model}. A sum configuration has parallel translates of edges, so a genericity theorem for independently varying points cannot be applied directly. Section~\ref{sec:rank} and Appendix~\ref{app:rank} establish the required restriction property of heights for subdivisions contributing to our operations. Appendix~\ref{app:signs} gives the cellular sign conventions.

The two main steps use the same shuffle map. In Section~\ref{sec:mc} we apply the polygonal action before imposing the Maurer--Cartan equation. A least-area argument recovers every component of its curvature from the action on shuffles. In Section~\ref{sec:bar} we show that the shuffle identity and one binary product determine the directed tensor product up to $\Ainf$-isomorphism. Section~\ref{sec:mixed} computes mixed higher compositions.

Amorim \cite[Definition~5.2 and Theorem~5.3]{Am} gives a criterion for a filtered $\Ainf$-algebra to be quasi-isomorphic to the tensor product of two commuting subalgebras. Our question in Section~\ref{sec:bar} concerns two bar operators on the same directed tensor quiver. We prescribe their action on the shuffle and one mixed binary product. Theorem~\ref{thm:rigid} gives an isomorphism fixing a specified subcoalgebra $Z$, including every single letter, and proves uniqueness up to a homotopy vanishing on $Z$.

Sections~\ref{sec:cross} and~\ref{sec:tests} classify diagonal crossing coefficients and prove Theorem~\ref{main:recognition}. Section~\ref{sec:derived} treats the derived obstruction. Section~\ref{sec:ako} proves Theorem~\ref{main:ako} and gives the nonformal special cases. In Section~\ref{sec:mirrorcheck} we illustrate the hypotheses using the triangle calculation of \cite[Proposition~5.1]{AKO}.

\noindent\emph{Convention.} For references with an arXiv link, we use the numbering of the linked version.

\section{The algebra of the infrared}\label{sec:model}

We give the conventions for a scalar version of the polygonal construction of \cite[Sections~10--11]{KKS}. We use fully marked polygons, with the content convention of \cite[Definition~5.3.3 and Proposition~5.3.4]{KSS}. We specify the degree shifts and prove the cellular identities with these choices. The orientation lines in Appendix~\ref{app:signs} concern subdivisions. Identifying them with orientation lines of moduli spaces would be a further geometric assertion.

\subsection{Secondary polytopes and polygonal subdivisions}
Let $X\subset\R^2$ be a finite configuration. We choose coordinates $(x,y)$ such that the positive vertical direction is the direction of the root. We assume that no two points have the same first coordinate and no three points are collinear. We order the points by their first coordinates. A forward path $w=(x_0,\ldots,x_r)$ is a sequence of points in strictly increasing order. We call it increasing, respectively decreasing, if its successive slopes are strictly increasing, respectively decreasing.

We consider two types of marked polygons.
\begin{enumerate}[label=\textup{(\roman*)}]
\item A finite polygon $P$ is a two-dimensional convex polygon with vertices in $X$. Its upper and lower boundaries, read from left to right, are denoted by $u_P$ and $l_P$. Thus $u_P$ is decreasing and $l_P$ is increasing.
\item A rooted polygon $P_w$ is the epigraph of the piecewise linear function defined by a nonempty increasing path $w$, over the interval of that path. It has two vertical boundary rays. We will also call $P_w$ a cap.
\end{enumerate}
In either case the marking is $M_P=X\cap P$. In particular a mark need not be a vertex. The root is the common point at infinity of the two rays.

A subdivision $\D$ of $P$ is a face-to-face decomposition into polygons of these types, with the induced full markings. It is regular if its cells are precisely the maximal domains of affinity of a convex continuous piecewise affine function, constant in the vertical direction on the caps. All unused marks take their interpolated heights. We call such a function a strict lifting of $\D$.

We explain the root convention. Choose $c$ so that $y+c>0$ on the cap. In the projective coordinates
\[
         X'=\frac{x}{y+c},\qquad Y'=\frac{1}{y+c},\qquad h'=\frac{h}{y+c}
\]
the closure of the cap is a bounded polygon with an additional marked vertex $(0,0)$. An affine piece $h=ax+by+d$ becomes $h'=aX'+(d-bc)Y'+b$. Its value at the new vertex is the original vertical derivative. Thus the cap pieces have height zero at the root. Convexity is preserved, since a maximum of affine pieces transforms into the maximum of their transforms. Affine functions vanishing at the root correspond to the span of $1,x$ in the original coordinates.

Write
\begin{equation}\label{eq:height}
 V_P=\R^{M_P}/\operatorname{Aff}_P,\qquad
 \operatorname{Aff}_P=
 \begin{cases}
 \langle 1,x,y\rangle& P\text{ bounded},\\
 \langle 1,x\rangle& P\text{ a cap}.
 \end{cases}
\end{equation}
For a subdivision $\D$ of $P$ let
\[
          L_{\D}: V_P\longrightarrow\bigoplus_{Q\in\D} V_Q
\]
be the restriction of heights. The cone of strict liftings is relatively open in $\ker L_{\D}$, since the remaining conditions are strict bends along the seams. For a regular subdivision its closure is pointed. Indeed a function which is both convex and concave is affine, and in the rooted case its vertical derivative is zero. In the language of secondary polytopes the cone is the relative interior of the normal cone to the corresponding face \cite[Chapter~7]{GKZ}. We call a regular subdivision with one-dimensional lifting cone a \emph{facet subdivision}, or simply a facet. The one-cell subdivision has a zero-dimensional cone and is never a facet.

We associate to each forward edge $e$ a bounded finite-dimensional complex $E_e$, possibly zero. A polygon or a subdivision is \emph{supported} if the complexes of all its finite edges, including the internal edges, are nonzero. For the construction of this section we assume that
\begin{equation}\label{eq:surj}
              L_{\D}\ \text{is surjective for every supported regular subdivision}.
\end{equation}
We verify \eqref{eq:surj} for $A,B$ and $A+B$ in Section~\ref{sec:rank} and Appendix~\ref{app:rank}.

\subsection{The finite polygon algebra}
For a path $w=e_1\cdots e_r$, put $E_w=E_{e_1}\otimes\cdots\otimes E_{e_r}$, with the convention that the empty tensor is $\kk$. We use the complexes
\[
       H_P=\Hom_\kk(E_{u_P},E_{l_P}),\qquad H_{P_w}=E_w .
\]
This convention amounts to taking the dual complex on a reversed edge and using the evaluation pairing. The order of the tensor factors is the order in which the path is traversed.

Let $d_P=\dim V_P$. For a finite polygon take $U_P$ to be the marks off its upper path, and for a cap take all marks except the leftmost. Write $m_P=|U_P|$. Define the graded line
\begin{equation}\label{eq:or}
       O_P=\orline(V_P)\otimes \det(\kk^{U_P})^\vee ,
       \qquad \text{degrees of the two factors } d_P,\ -m_P .
\end{equation}
The line $\orline(V)$ is generated over $\kk$ by the two real orientations of $V$ with opposite signs. We take $sV=V[1]$, where $V[k]^i=V^{i+k}$, so that $s$ has degree $-1$. If $u_P$ has $r$ edges, then
\[
                 d_P-m_P=(|M_P|-3)-(|M_P|-r-1)=r-2 .
\]
For a rooted polygon the same difference is $-1$. Define
\[
 L_X=s\g_X=\bigoplus_{P\ {\rm finite}} O_P\otimes H_P,\qquad
 M_X=s\overline R_X=\bigoplus_{w\ {\rm increasing}}O_{P_w}\otimes E_w,
\]
where the second sum is over nonempty paths. The first equality gives a summand isomorphic as a graded space to $H_P[1-r]$ in $\g_X$. A degree-one element of $\g_X$ thus has an entry of internal degree $2-r$ on $P$.

Let us compare the grading with \cite[Propositions~10.8--10.9]{KKS}. With the coefficient complex held fixed, the secondary polytope orientation and the shift $[-d_P-1]$ there give a line of degree $d_P$ after suspension. In \eqref{eq:or} we tensor this line with the dual determinant of the content, of degree $-m_P$. For a finite polygon, with the upper path as positive boundary, $m_P$ is the content of \cite[Definition~5.3.3 and (5.3.5)]{KSS}. Its additivity under subdivision accounts for the unchanged degree of the incidence maps. For a cap we use the convention above, whose compatibility with subdivision is proved in Appendix~\ref{app:signs}. In particular, an unused interior mark raises both $d_P$ and $m_P$ by one.

For a regular subdivision of a finite polygon we start with the upper boundary and successively replace the upper boundary of a cell by its lower boundary. For a subdivision of a cap, we start with the concatenation of the lower paths of its caps, ordered from left to right. To see that such an order of replacements exists, choose a strict lifting. Across a nonvertical seam the vertical derivative on the upper side is strictly greater than the one on the lower side. Process the finite cells in decreasing order of this derivative. When a cell is reached all its upper edges have been exposed. We refer to this procedure as sweeping the subdivision.

The map on the coefficient complexes composes the chosen elements of $H_Q$ at the corresponding steps, with the identity on the other edges. Equivalently we contract the two copies of each internal edge by evaluation. Thus unrelated replacements commute with the Koszul sign and the contraction is compatible with refinement.

For a supported facet the restriction sequence \eqref{eq:res} and the partition of the content sets give a degree-one map on the lines $O_Q$. Tensoring with the contraction described above gives
\[
                \bigotimes_{Q\in\D}(O_Q\otimes H_Q)
                      \longrightarrow O_P\otimes H_P .
\]
For finite $P$ these maps are graded symmetric in the suspended variables. Summing over facets with $k$ finite cells gives maps $q_{X,k}:S^k(L_X)\to L_X$ for $k\geq2$. For both finite and rooted operations, each facet contributes the sum over all bijections from its labelled finite inputs to its finite cells, projecting each input to the corresponding summand and using the Koszul rule. There is no averaging in this sum. Thus substitution of a repeated degree-zero element with the factor $1/k!$ counts each decoration once. The unary map is minus the tensor differential on $O_P\otimes H_P$.

\subsection{The directed algebra and the polygonal action}
We write $\overline R_X=\bigoplus_{i<j}R_{ij}$ according to the initial and terminal vertices of the paths. We adjoin $R_{ii}=\kk 1_i$ and write $R_X$ for the resulting graded space with its object decomposition. We use normalized operations throughout, so that the diagonal elements are strict units. Put
\[
       \BarC R_X=T^c_{\rm ob}(M_X).
\]
This is the coalgebra of composable strings, with deconcatenation and with a length-zero term at each object. The tensor products of strings are taken over the object idempotents. A whole path in $X$ gives one letter in this bar construction.

A facet of a rooted polygon with $k$ finite cells and $n$ caps gives a component of a map
\[
        Q_{X;k,n}:S^k(L_X)\otimes M_X^{\otimes_{\rm ob} n}\longrightarrow M_X,
           \qquad k\geq0,\quad n\geq1.
\]
The caps are taken in their order from left to right. We include minus the tensor differential in $Q_{X;0,1}$. With the degree of the cap line this gives $b_1(sx)=s\,dx$. We extend the finite and rooted maps to an operator $\mathcal Q_X$ of degree one on
\[
                     S^c(L_X)\otimes\BarC R_X .
\]
Here $S^c$ is the coaugmented symmetric coalgebra. The extension uses unshuffles in the finite inputs and consecutive substrings in the rooted inputs, with the Koszul rule.

\begin{prop}\label{prop:d2}
Assume \eqref{eq:surj}. Then $\mathcal Q_X^2=0$. The finite maps define an $\Linf$-structure on $\g_X$. The operations with only rooted inputs give a directed differential graded algebra $R_X$. The remaining maps determine an $\Linf$-morphism
\[
         \Phi_X:\g_X\longrightarrow C^{\geq1}_{\rm dir}(R_X,R_X)[1].
\]
\end{prop}
\begin{proof}
The cellular cancellation proving $\mathcal Q_X^2=0$ is given in Appendix~\ref{app:signs}. Restriction to the finite part gives the first set of identities. With only caps, the lifting is piecewise affine in $x$ and a subdivision into $n$ caps has $n-1$ independent changes of slope. Hence a facet has two caps. This gives the binary join in addition to the coefficient differential.

We specify the signs in the last assertion. Let $q$ denote the finite coderivation and let $\mathfrak h$ be the graded Lie algebra of endpoint-preserving coderivations of $\BarC R_X$ vanishing on object terms. We identify $\mathfrak h$ with the shifted directed Hochschild complex in the statement. For $v=v_1\cdots v_k\in S^k L_X$, let $T(v)$ be the coderivation whose component of arity $n$ is $Q_{X;k,n}(v,-)$. Its degree is $1+|v|$. Write $b^{\rm und}=T(1)$ for the undeformed bar operator. The differential of $\mathfrak h$ is $[b^{\rm und},-]$. On $s\mathfrak h$ we use
\[
 q^{\mathfrak h}_1(sD)=-s[b^{\rm und},D],\qquad
 q^{\mathfrak h}_2(sD,sE)=(-1)^{|D|}s[D,E].
\]

For an ordered decomposition $I\sqcup J=\{1,\ldots,k\}$, retain the original order in each subset and denote by $\epsilon(I,J)$ the unshuffle sign. The rooted part of $\mathcal Q_X(v\otimes w)$ is
\[
       \sum_{I\sqcup J}\epsilon(I,J)(-1)^{|v_I|}v_I\otimes T(v_J)w,
       \qquad v_\varnothing=1.
\]
For $k>0$, projection of $\mathcal Q_X^2$ to symmetric degree zero gives
\[
 0=T(qv)+[b^{\rm und},T(v)]
     +\frac12\!\!\sum_{\substack{I\sqcup J\\ I,J\ne\varnothing}}
       \epsilon(I,J)(-1)^{|v_I|}[T(v_I),T(v_J)] .
\]
Here the empty parts give the commutator with $b^{\rm und}$ and we pair the two orders of each nonempty decomposition. These are precisely the morphism equations for the degree-zero suspended Taylor maps $\widehat\Phi_{X,k}(v)=sT(v)$.
\end{proof}

We write the unsuspended operations in the convention
\begin{equation}\label{eq:susp}
 b_n(sx_1,\ldots,sx_n)=
 (-1)^{\sum_{i=1}^n(n-i)|x_i|}\,s\,m_n(x_1,\ldots,x_n).
\end{equation}
In particular a binary operation is written in the order of the two composable arrows.

\subsection{The coefficient of a single polygon}\label{sec:coords}
Choose generators of the elementary cap lines. A binary join is supported on two adjacent paths whose concatenation is increasing. In this case its incidence is an isomorphism of lines. For any longer increasing path choose its cap generator so that the unsuspended join is concatenation. Associativity on three caps shows that this prescription is independent of the decomposition of the path.

\begin{defn}\label{def:coords}
For a finite polygon $P$ with $r$ upper edges, take these edges as $r$ elementary cap inputs and the path $l_P$ as output. The rooted operation with $P$ as its only finite cell identifies its suspended summand with the graded space
\[
           J_P:O_P\otimes H_P\xrightarrow{\ \sim\ } H_P[2-r].
\]
We use these coordinates to specify the coefficient of a finite polygon.
\end{defn}
The required facet has one copy of $P$ under the elementary caps. If $g(x)$ is the upper graph of $P$, a height is $\max(-y,-g(x))$ on the cap over $l_P$. It is convex and bends strictly on the indicated seams. An affine height on $P$ fixes the other pieces, leaving one free parameter modulo affine functions of $x$. The coefficient pasting is evaluation, so $J_P$ is an isomorphism. This is the scalar form of the one-polygon action in \cite[Section 11]{KKS}.

For clarity, let $\sigma_P(o)$ denote the scalar of the orientation map evaluated on $o\in O_P$ followed by the elementary cap generators. In the output cap frame the formula in all degrees is
\[
                   J_P(o\otimes f)=\sigma_P(o)(-1)^{r|f|} f .
\]
Indeed moving the $r$ cap lines to the front contributes the exponent $r|f|+\sum_i(r-i)|x_i|$ on upper inputs $x_i$. The last sum is the sign in \eqref{eq:susp}. A left scalar $t$ passes through $o$ with sign $(-1)^{(r-2)|t|}$, which cancels the change $(-1)^{r|t|}$ in the formula. The coordinates therefore extend over graded parameters.

We record how the normalization depends on the chosen elementary cap generators. If they are multiplied by $\lambda_e\in\kk^\times$, the join convention multiplies the generator for $w$ by $\lambda_w=\prod_{e\in w}\lambda_e$. For a fixed intrinsic finite input one has
\[
                         J'_P=\frac{\lambda_{u_P}}{\lambda_{l_P}}J_P .
\]
To keep the numerical $J_P$-coordinate fixed, the intrinsic input is therefore multiplied by the inverse ratio. In a rooted subdivision with inputs $w_1,\ldots,w_n$ and output $w$ the total change is
\[
       \frac{\prod_i\lambda_{w_i}}{\lambda_w}
         \prod_{P\ {\rm finite}}\frac{\lambda_{l_P}}{\lambda_{u_P}}=1 .
\]
Indeed, the intermediate paths cancel in the sweep. This observation lets us compare normalized rooted operations with independent choices of cap generators.

\subsection{Maurer--Cartan deformation}
We identify a degree-one element of $\g_X$ with its suspension $\xi\in L_X^0$ in the following formulas. Put
\begin{align}
 \mathcal K_X(\xi)&=\sum_{k\geq1}\frac1{k!}q_{X,k}(\xi^k),\label{eq:curvature}\\
 b_X(\xi)_n&=\sum_{k\geq0}\frac1{k!}Q_{X;k,n}(\xi^k,-).\label{eq:deformation}
\end{align}
We denote by $b_X(\xi)$ the corresponding bar coderivation. A finite input always uses a finite cell, so there are only finitely many terms in each component. The Maurer--Cartan equation is $\mathcal K_X(\xi)=0$. For a solution $\gamma$ we denote by $R_{X,\gamma}$ the directed $\Ainf$-algebra with bar operator $b_X(\gamma)$.

For an arbitrary homogeneous $v\in L_X$ the notation $b_X'(\xi)[v]$ means insertion of one distinguished finite input $v$. In terms of the projection to symmetric degree zero it is
\[
 b_X'(\xi)[v](w)=\operatorname{pr}_{S^0}\mathcal Q_X(e^\xi v\otimes w).
\]
It has degree $1+|v|$. We use the completed symmetric coalgebra in expressions involving $e^\xi$.

\begin{lem}\label{lem:curv}
For any $\xi\in L_X^0$, including over a graded commutative algebra of parameters with zero differential, one has
\begin{equation}\label{eq:curv}
         b_X(\xi)^2=-b_X'(\xi)[\mathcal K_X(\xi)] .
\end{equation}
\end{lem}
\begin{proof}
By the extension rule,
\[
  \mathcal Q_X(e^\xi\otimes w)
    =e^\xi\mathcal K_X(\xi)\otimes w+e^\xi\otimes b_X(\xi)w.
\]
Apply $\mathcal Q_X$ again and project to symmetric degree zero. The first term gives $b_X'(\xi)[\mathcal K_X(\xi)]w$ and the second gives $b_X(\xi)^2w$. Their sum is zero by Proposition~\ref{prop:d2}.
\end{proof}

\section{The geometry of the sum configuration}\label{sec:rank}

\subsection{The induced coefficient system}
Let $A=\{a_1,\ldots,a_m\}$ and $B=\{b_1,\ldots,b_n\}$ be ordered by increasing first coordinate. For $c_{ij}=a_i+b_j$ we have
\[
                  c_{kj}-c_{ij}=a_k-a_i,\qquad
                  c_{il}-c_{ij}=b_l-b_j .
\]
Thus a translation of a factor edge does not change its length or slope. We call an edge of the first type horizontal and one of the second type vertical. These names refer only to the indices. The coefficient system on $C$ is given by
\begin{equation}\label{eq:edges}
 E^C_{(i,j),(k,l)}=
 \begin{cases}
 E^A_{ik}& i<k,\ j=l,\\
 E^B_{jl}& i=k,\ j<l,\\
 0&\text{otherwise}
 \end{cases}
\end{equation}
on forward edges. We take the same differential on all copies of a given edge. Along a supported path both indices are nondecreasing and precisely one of them changes at each step.

Let $e=(a_i,a_k)$ and $f=(b_j,b_l)$ be two forward edges. For brevity we denote a copy of $e$ or $f$ by the same letter when the initial vertex is clear. The four points
\[
              c_{ij},\quad c_{kj},\quad c_{kl},\quad c_{il}
\]
are the vertices of a parallelogram $P(e,f)$ whenever the slopes are distinct. If the slope of $f$ is greater than the slope of $e$, then $u_{P(e,f)}=fe$ and $l_{P(e,f)}=ef$. Under the reverse inequality the two paths are interchanged. We call $P(e,f)$ an elementary parallelogram even when there are other marks in its interior.

\begin{figure}[htb]
\centering
\begin{tikzpicture}[scale=.92,>=Stealth]
\begin{scope}
\fill[teal!7] (0,0)--(2.64,.68)--(3.57,2.32)--(.93,1.64)--cycle;
\draw[very thick,teal,->] (0,0)--(.93,1.64);
\draw[very thick,teal,->] (.93,1.64)--(3.57,2.32);
\draw[thick,brick,->] (0,0)--(2.64,.68);
\draw[thick,brick,->] (2.64,.68)--(3.57,2.32);
\foreach \x/\y in {0/0,2.64/.68,.93/1.64,3.57/2.32}{\node[pt] at (\x,\y){};}
\node[above left] at (.56,.9) {$f$};
\node[above] at (2.18,2) {$e$};
\node[below] at (1.36,.35) {$e$};
\node[right] at (3.12,1.42) {$f$};
\node at (1.8,-.68){\small (a) The interchange};
\end{scope}
\begin{scope}[shift={(6,0)}]
\fill[teal!6] (0,0)--(1.5,1.42)--(3.16,.42)--(3.16,2.65)--(0,2.65)--cycle;
\fill[brick!10] (0,0)--(1.5,1.42)--(3.16,.42)--cycle;
\draw[thick,teal] (0,0)--(1.5,1.42)--(3.16,.42);
\draw[thick,brick] (0,0)--(3.16,.42);
\foreach \x/\y in {0/0,1.5/1.42,3.16/.42}{\draw[ink,->] (\x,\y)--(\x,2.8);\node[pt] at (\x,\y){};}
\node at (.73,1.86){$w_1$};\node at (2.38,1.91){$w_2$};
\node at (1.52,.67){$P$};
\node at (1.58,-.68){\small (b) A rooted facet};
\end{scope}
\end{tikzpicture}
\caption{Paths are read in increasing $x$. In (a) the upper path $fe$ is replaced by $ef$. In (b) the upper edges of a polygon are the inputs of its one-polygon operation.}
\label{fig:cells}
\end{figure}
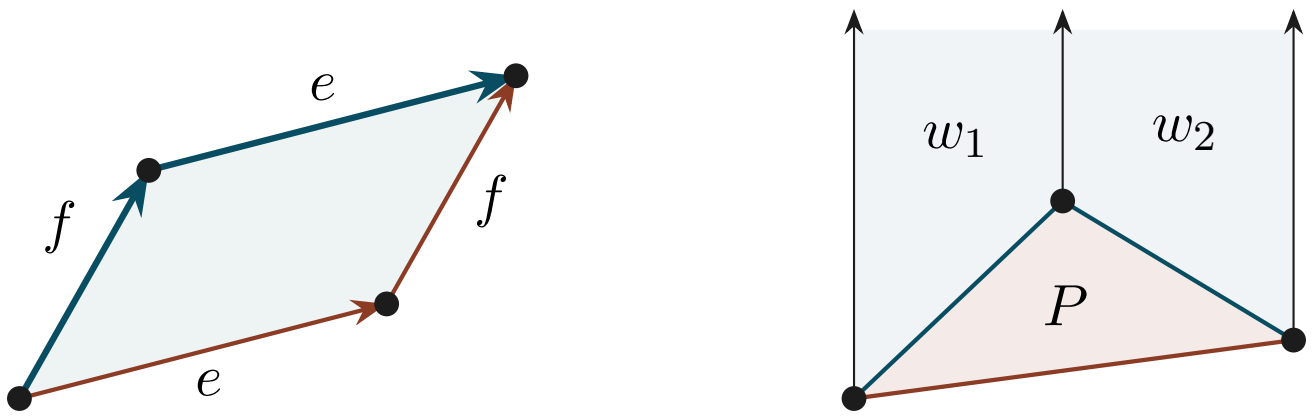

\subsection{Genericity and the restriction of heights}
We require distinct abscissas and no collinear triples in $A,B,C$. We also require distinct slopes between an edge of $A$ and an edge of $B$. These are open conditions given by finitely many nonzero polynomials in the factor coordinates. For example, among any three distinct grid labels the two formal differences from the first are independent in the direct sum of the two spaces of label differences. This follows by regarding the grid labels as vertices of a product of simplices. Their images by a generic linear map to the plane are therefore noncollinear.

The condition on triples does not by itself imply \eqref{eq:surj}. Since all translates of an edge have the same slope, one cannot simply apply a genericity assertion for $mn$ independent points. We describe the extra rank condition using coordinates on the two factors.

For instance, take a triangle and its image under a homothety of ratio $1/2$ about its barycenter, with all six edges of the two triangles and the three segments joining corresponding vertices supported. No three of the six vertices are collinear. Assign height zero to the outer vertices and $-1$ to the inner vertices. If $t_1,t_2,t_3$ are the barycentric coordinates of the outer triangle, the function $\max(-1,-6t_1,-6t_2,-6t_3)$ realizes the subdivision into the inner triangle and three trapezoids. Both the source and the target of $L_{\D}$ have dimension three. This nonaffine lifting gives a nonzero kernel, so restriction fails to be surjective.

Call the vertices actually used by the cells of a subdivision its active vertices. An interior mark of a cell is not active. For a finite label set $I$ put $\R^I_0=\ker(\sum:\R^I\to\R)$. For any proposed collection of active grid vertices use the spaces
\[
     W=\R^{\{\text{active vertices}\}}_0,\qquad
     \mathcal U=\R^{I}_0\oplus\R^{J}_0
\]
on the row and column labels that occur. The map $\pi:W\to \mathcal U$ sends a difference of vertices to the pair of differences of its two labels. The two coordinate functionals of the sum factor through $x,y\in \mathcal U^*$. They vary independently as the factor coordinates vary. For a cell $Q$ write $W_Q,\mathcal U_Q$ for the corresponding subspaces on its own active labels.

\begin{defn}\label{def:generic}
For every possible labelled collection of cells and every subfamily $\mathcal I$, consider the system
\begin{equation}\label{eq:relations}
 v_Q\in \mathcal U_Q,\qquad \sum_{Q\in\mathcal I}v_Q=0,\qquad
 x(v_Q)=0,\qquad y(v_Q)=0\quad\text{for bounded }Q,
\end{equation}
where $x(v_Q)=0$ is imposed on \emph{all} cells. Require the coefficient matrix of each system to have its maximal rank as a function of the two factor configurations. Impose the same test on the individual factors, omitting the other label set. Together with the order and slope conditions above, this is our meaning of \emph{generic}.
\end{defn}

The number of tests is finite, including all possible choices of active subsets, since a drawing has no repeated full-dimensional cell. The maximal-rank condition for a given matrix is a nonempty Zariski open condition. Their intersection is dense and meets every nonempty Euclidean open chamber of strict inequalities in the factor coordinates.

\begin{thm}\label{thm:rank}
For generic $A,B$ the restriction map \eqref{eq:surj} is surjective for each supported regular subdivision of a finite or rooted polygon on $A,B$ or $C$. Moreover, every strict lifting $h$ of a supported regular subdivision on $C$ has the form
\begin{equation}\label{eq:splitheight}
                  h(c_{ij})=h_A(a_i)+h_B(b_j)
\end{equation}
on its active vertices.
\end{thm}

We prove the theorem in Appendix~\ref{app:rank}. The decomposition \eqref{eq:splitheight} is a statement about a lifting of a fixed drawing. The functions $h_A$ and $h_B$ are defined on the labels occurring in that drawing. In general one must interpolate at the unused marks after prescribing the heights at the active vertices. The difference between these two sets of marks is also relevant when we compare a row with its factor.

\subsection{Convex paths and the graded tensor product}
Let $w$ be a supported path from $c_{ij}$ to $c_{kl}$. Projection to the two indices and deletion of stationary steps give paths $w_A$ and $w_B$. Thus $w$ is a shuffle of the two projected edge lists, with the initial pair $(i,j)$ determining all the translates.

\begin{prop}\label{prop:sort}
The assignment $w\mapsto(w_A,w_B)$ induces an isomorphism of graded spaces
\begin{equation}\label{eq:sort}
       R_C((i,j),(k,l))\ \cong\ R_A(i,k)\otimes R_B(j,l)
\end{equation}
including the diagonal summands. It intertwines the coefficient differentials.
\end{prop}
\begin{proof}
Every subsequence of a strictly increasing list of slopes is increasing. In the other direction two increasing paths in the factors have a unique merge in increasing order, since the slopes in the two lists are disjoint. The successive edge vectors in this merge give a path in $C$ by \eqref{eq:edges}. These assignments are inverse to each other. On a homogeneous tensor of edge elements the sign is
\[
 (-1)^{\sum_{f\ {\rm before}\ e}|x_f||x_e|},
\]
where $e$ is horizontal and $f$ is vertical. This is the Koszul permutation taking all horizontal factors to the front, and hence is a chain map. Empty projected lists give the identity elements at the corresponding objects.
\end{proof}

We use \eqref{eq:sort} as coordinates throughout. A nonidentity bar letter is of type $\HH$ if only the first projection moves, of type $\VV$ if only the second moves, and of type $\DD$ if both move. In the last case its underlying path has at least two steps. There is no elementary edge complex of type $\DD$.

\begin{ex}\label{ex:two}
Suppose $A$ and $B$ each consist of two points. Let the complexes of their edges be $E$ and $F$ and suppose that the slope of the first edge is smaller. The only increasing path across the parallelogram is $ef$. Before deformation we have, for $a\in E$, $v\in F$,
\[
                   m_2(a,v)=a\otimes v,\qquad m_2(v,a)=0.
\]
In particular \eqref{eq:sort} does not preserve the two binary products in general. A finite polygon with upper input $fe$ and output $ef$ can change precisely the second product.
\end{ex}

\subsection{Restrictions of the polygonal action}
A finite polygon is called pure if its vertices lie in one row or one column. In the remainder of this section the finite inputs are pure polygons and elementary parallelograms. This restricts the \emph{inputs} of the operations. Their finite outputs need not be polygons of these types.

\begin{lem}\label{lem:local}
The restriction of the rooted operation to a row, respectively a column, agrees with the corresponding factor operation when the finite entries in that slice are identified by Definition~\ref{def:coords}. No Maurer--Cartan equation is required for this assertion.
\end{lem}
\begin{proof}
If the second index has the same initial and terminal values, a supported path cannot change this index. This holds for each successive boundary in a sweep. Thus all active vertices belong to the row. Conversely every factor subdivision translates to a subdivision of the row, with the same cone of strict liftings. Extra marks can only be in the interiors of cells, by the conditions on abscissas and triples. They take the interpolated heights. Lemma~\ref{lem:marks} cancels their height and content factors. The frame calculation in Section~\ref{sec:coords} then identifies the normalized operations for arbitrary elementary cap generators in the two drawings. The proof for a column is the same.
\end{proof}

Consider now a rooted subdivision in which both indices change. Denote by $p$ and $q$ the numbers of input caps with a nonempty first and second projection, respectively, and by $d$ the number of caps of type $\DD$. Thus the number of rooted inputs is $p+q-d$. These numbers count caps and not the elementary edges of their paths.

\begin{lem}\label{lem:facet}
Assume the subdivision is a facet.
\begin{enumerate}[label=\textup{(\roman*)}]
\item If $d=0$, then $p=q=1$ and every finite cell is an elementary parallelogram.
\item If $d=1$, then $p=1$ or $q=1$.
\end{enumerate}
\end{lem}
\begin{proof}
Let $h$ be a strict lifting. Every finite cell has strictly negative vertical derivative. Indeed, a generic vertical segment going upwards from that cell crosses nonvertical seams, where the derivative strictly increases, and ends in a cap, where it is zero. Also, the slopes in $x$ of the successive caps strictly increase from left to right, as one sees by restricting $h$ to a sufficiently high horizontal line.

(i) Define $k(c_{ij})=x(a_i)$ at the active vertices. On a horizontal polygon it is $x$ plus a constant and on a vertical polygon it is constant. On each parallelogram it is affine, since the increments on opposite edges agree. On a pure cap it is affine in $x$. Interpolating on the remaining marks gives a class in $\ker L_{\D}$. It is nonzero modulo $\langle1,x\rangle$, since the cap slopes include both $1$ and $0$.

The kernel is one-dimensional. Thus $h$ is a nonzero multiple of $k$ modulo $\langle1,x\rangle$. Its vertical derivative on any pure finite polygon would be zero, which is impossible. Furthermore there are at most two distinct cap slopes. Since both indices move and the caps are pure, there are exactly two caps, one of each type.

(ii) Write $h=h_A+h_B$ on the active vertices by Theorem~\ref{thm:rank}. Subtract a multiple of $x$ from $h$, distributing it over the two factors, so that the unique mixed cap has slope zero. Along each edge of this cap only one index changes. Consequently both summands are constant there.

Each summand separately defines a class in $\ker L_{\D}$. On a pure finite cell one is constant and the other differs from $h$ by a constant. On a parallelogram the two corresponding increments on opposite edges agree. On a pure cap the moving summand has the slope of $h$ and the other one is constant. We again use interpolation at all unused marks.

If $p,q\geq2$, there is a further pure cap of each type. The slope of $h$ on each of them is nonzero by the strict ordering of the cap slopes. A linear combination of the two summands which is affine in $x$ has slope zero on the mixed cap and therefore everywhere. Testing the combination on the two pure caps makes both coefficients zero. This contradicts $\dim\ker L_{\D}=1$.
\end{proof}

Part (i) controls the terms used to construct the Maurer--Cartan element. Part (ii) will be used to compute mixed operations in Section~\ref{sec:mixed}.

\section{The Maurer--Cartan element on the sum configuration}\label{sec:mc}

In this section we prove Theorem~\ref{main:mc}. We first construct the coefficient on the elementary parallelograms. We then compare the rooted operations on the two factors and on the sum. The comparison holds before imposing any equation on the finite elements. This will allow us to prove the Maurer--Cartan equation on every finite polygon of $C$.

\subsection{The copies of finite polygons}
If $P$ is a finite polygon of $A$, let $P+b_j$ denote its translate with the full marking induced by $C$. Its upper and lower paths identify with $u_P$ and $l_P$. In the coordinates of Definition~\ref{def:coords} we define
\[
   \iota_j\big|_P=J_{P+b_j}^{-1}J_P,\qquad
   \iota'_i\big|_{Q}=J_{a_i+Q}^{-1}J_Q
\]
for $P$ in $A$ and $Q$ in $B$. The maps between the Hom spaces on the right are the identifications of the edge complexes of \eqref{eq:edges}. In general the translated markings have additional points. This is why the definition is given in terms of the coefficient maps.

For $\xi\in L_A^0$ and $\eta\in L_B^0$ we put
\[
       J(\xi,\eta)=\sum_j\iota_j\xi+\sum_i\iota'_i\eta .
\]
We use the same letter for the degree-zero map on the entire suspended spaces and its desuspension. A finite polygon cannot be both a row polygon and a column polygon. Hence $J$ is injective.

\subsection{The interchange coefficient}
Put $P=P(e,f)$. Suppose first that the slope of $e$ is greater than that of $f$. The coefficient $\tau_{ef}$ is determined by
\[
 J_P(\tau_{ef}):E_e\otimes E_f\longrightarrow E_f\otimes E_e,\qquad
                   a\otimes v\longmapsto (-1)^{|a||v|}v\otimes a .
\]
When the slope of $f$ is greater, we take the same graded transposition with the two spaces interchanged. In either case the upper length is two and the map has degree zero. Thus $\tau=\sum_{e,f}\tau_{ef}$ has degree one in $\g_C$.

\begin{lem}\label{lem:sorting}
The element $\tau$ satisfies the Maurer--Cartan equation. Under \eqref{eq:sort} we have an isomorphism of differential graded algebras
\[
                   R_{C,\tau}\cong R_A\otimes R_B .
\]
\end{lem}
\begin{proof}
First consider a contribution to a finite bracket with all inputs in $\tau$. Each replacement $ef\leftrightarrow fe$ preserves the two projected edge lists. Thus on the exterior finite polygon the projections of the upper and lower paths coincide. Each such projected list is both decreasing and increasing, and has at most one edge. Since a parallelogram occurs, both projections have one edge. The only possible exterior polygon is then $P(e,f)$ itself. A single replacement takes its upper path to its lower path and exhausts the region. In particular no facet with two or more such inputs occurs. The remaining term of $\mathcal K_C(\tau)$ is zero since the graded transposition is a chain map.

For a rooted facet with $n$ caps, the degree of the map on the lines gives
\begin{equation}\label{eq:linecount}
                   2-n=\sum_{Q\ {\rm finite}}(2-|u_Q|),
\end{equation}
where $|u_Q|$ denotes the number of edges. Indeed the line degree of the output is $-1$, the input degrees add to $\sum_Q(|u_Q|-2)-n$, and the incidence has degree one. All finite cells under consideration have upper length two. Hence the only subdivision operations are binary, and the unary operation is the coefficient differential. Associativity follows from Lemma~\ref{lem:curv}.

The product of elementary arrows in increasing slope order is their concatenation. The product of two unlike steps in decreasing slope order is the prescribed graded transposition, by Definition~\ref{def:coords}. Every increasing path is the product of its elementary steps. If the two projected concatenations are increasing, we can order the concatenation by successively interchanging adjacent steps in the wrong order. All such interchanges are between different factors. Associativity shows that the result is the increasing merge with the Koszul sign. If a projected concatenation is not increasing, no output path can have the required two projections and the product vanishes. In the coordinates \eqref{eq:sort} this gives
\[
 (a\otimes v)(a'\otimes v')
               =(-1)^{|v||a'|}\,(aa')\otimes(vv').
\]
The assertion concerning the differential follows from Proposition~\ref{prop:sort}.
\end{proof}

\begin{rem}\label{rem:diag}
If all elementary differentials are zero, the argument proving the Maurer--Cartan equation still applies when each basis pair is interchanged with an additional nonzero scalar. The binary operation is then computed by the same successive interchanges with their prescribed weights. We will use this observation in Section~\ref{sec:cross}.
\end{rem}

\subsection{The rooted operations on pure inputs}
Let
\begin{equation}\label{eq:z}
                z=\tau+J(\xi,\eta),\qquad
          D_{\xi,\eta}=b_A(\xi)\otimes 1+1\otimes b_B(\eta).
\end{equation}
At this point $\xi$ and $\eta$ are arbitrary degree-zero elements of the suspended spaces. The operators $b_C(z)$ and $D_{\xi,\eta}$ are not assumed to be differentials.

For strings $\mathbf a=sa_1|\cdots|sa_p$ and $\mathbf v=sv_1|\cdots|sv_q$ let
\begin{equation}\label{eq:I}
 I(\mathbf a\otimes\mathbf v)
  =\sum_{\sigma\in\operatorname{Sh}(p,q)}
     \epsilon(\sigma;\mathbf a,\mathbf v)\,
                 \sigma(\mathbf a|\mathbf v).
\end{equation}
The $a_i$ and $v_j$ here are arrows in the two directed algebras. Their lifts are successively determined by the initial pair of objects. The sign is that of the permutation of the suspended letters. This shuffle gives an injective coalgebra map
\[
                   I:\BarC R_A\otimes\BarC R_B\longrightarrow\BarC R_C.
\]
In fact a cut of a shuffled string is the same as cuts of both strings and shuffles of the two pairs of pieces. Projection to the term with all the horizontal letters first is a left inverse.

\begin{prop}\label{prop:shuffle}
For every pair $(\xi,\eta)$ as above one has
\begin{equation}\label{eq:shuffle}
 b_C(z) I=I\big(b_A(\xi)\otimes1+1\otimes b_B(\eta)\big).
\end{equation}
\end{prop}
\begin{proof}
Both sides are coderivations along $I$. It suffices to compare their projections to strings of length one, since deconcatenation detects every longer string. When one of $\mathbf a,\mathbf v$ is empty this is Lemma~\ref{lem:local}.

Suppose both strings are nonempty. The projection on the right is zero since neither factor has a nullary operation. Each summand on the left has only pure letters as inputs. Lemma~\ref{lem:facet}(i) implies that the projection is zero unless $p=q=1$ and only parallelograms occur. In this case the two unsuspended products, by Lemma~\ref{lem:sorting}, are
\[
       m_2(a,v)=a\otimes v,\qquad
       m_2(v,a)=(-1)^{|a||v|}a\otimes v .
\]
After applying \eqref{eq:susp} and \eqref{eq:I} their signs have exponents
\[
           |a|,\qquad (|a|-1)(|v|-1)+|v|+|a||v| .
\]
They have opposite parity. This proves the assertion.
\end{proof}

\subsection{Recovering a finite coefficient from the rooted action}
We need the converse implication to the vanishing in \eqref{eq:curv}, with the rooted action tested only on the image of $I$. For a path $w$ put
\[
                         \mathcal A(w)=\int_w y\,dx .
\]
The endpoints will always be fixed when we compare these integrals. A replacement of an upper path by the corresponding lower path decreases $\mathcal A$ by the area of the finite cell. In particular, in any rooted contribution from $w_1,\ldots,w_n$ to $w$ we have
\begin{equation}\label{eq:area}
 \mathcal A(w_1\cdots w_n)-\mathcal A(w)
                   =\sum_{Q\ {\rm finite}}\operatorname{area}(Q).
\end{equation}

\begin{lem}\label{lem:detect}
For any $z\in L_C^0$ the map
\begin{equation}\label{eq:detect}
        L_C\longrightarrow\Hom(\BarC R_A\otimes\BarC R_B,\BarC R_C),
           \qquad v\longmapsto b_C'(z)[v]I
\end{equation}
is injective. It suffices to use elementary letters and project to outputs of length one.
\end{lem}
\begin{proof}
Suppose $v\ne0$ and choose a polygon $P$ of least area such that $v_P\ne0$. Both projections of $u_P$ are decreasing lists of elementary steps, possibly empty in one factor. Take these lists as the two bar inputs, each step giving a separate letter. We project the output to the path $l_P$.

Among the shuffles of these two lists, $u_P$ uniquely maximizes $\mathcal A$. Indeed, if adjacent steps $e,f$ have slopes $s_e<s_f$, exchanging them increases the integral by
\[
                \Delta x_e\,\Delta x_f(s_f-s_e)>0.
\]
Both projected orders are fixed and all the required exchanges are between different factors. It follows that for every such shuffle $w'$
\[
          \mathcal A(w')-\mathcal A(l_P)
                    \leq\operatorname{area}(P)
\]
with equality only for $w'=u_P$.

Every term under consideration contains a distinguished finite cell from $v$, whose area is at least $\operatorname{area}(P)$. By \eqref{eq:area} the only possibility is equality, with no further finite cell. The two exterior paths have no common edge. The distinguished cell consequently has the whole upper path $u_P$ and lower path $l_P$, and its full marking is determined by $C$. This is precisely the facet of Definition~\ref{def:coords}. Its evaluation is $J_P(v_P)$ up to the invertible signs of suspension and of the shuffle. Some elementary basis tensor has nonzero image. This proves injectivity.
\end{proof}

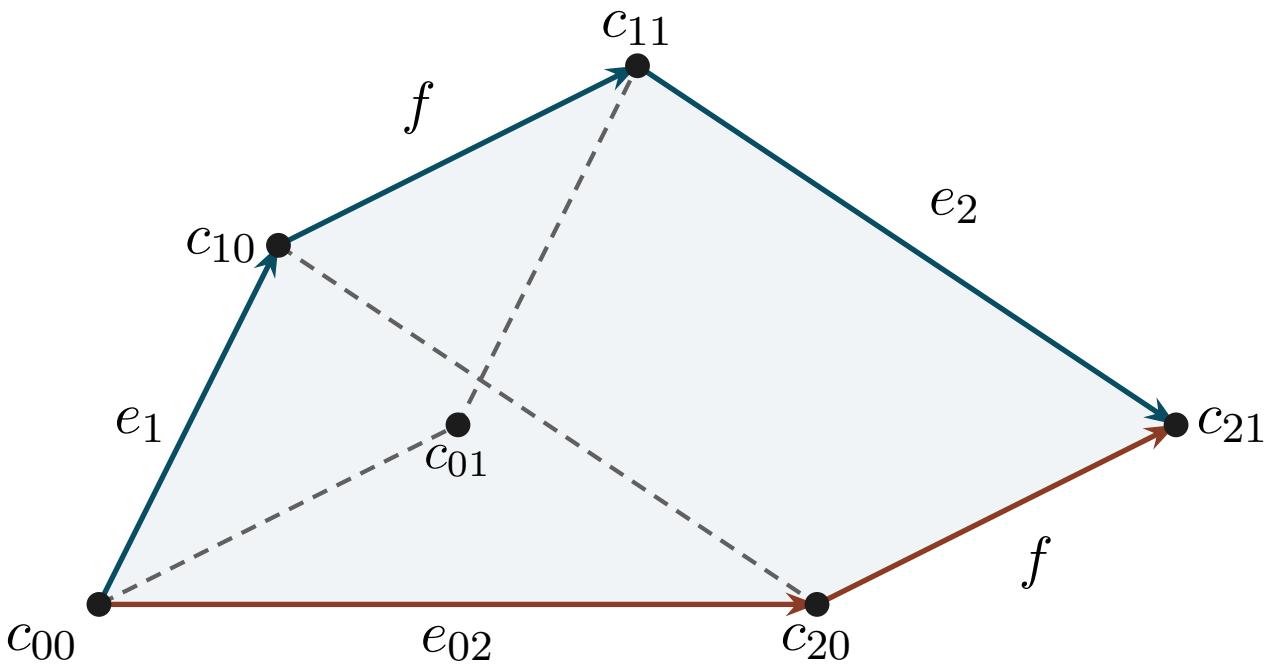
\begin{figure}[htb]
\centering
\begin{tikzpicture}[scale=1.06]
\coordinate (O) at (0,0);
\coordinate (P) at (1.12,2.24);
\coordinate (Q) at (3.36,3.36);
\coordinate (T) at (6.72,1.12);
\coordinate (L) at (4.48,0);
\coordinate (M) at (2.24,1.12);
\fill[teal!6] (O)--(P)--(Q)--(T)--(L)--cycle;
\draw[thick,densely dashed,ink!70] (O)--(M)--(Q) (P)--(L);
\draw[arrow,teal] (O)--node[left,black] {$e_1$} (P);
\draw[arrow,teal] (P)--node[above left,black] {$f$} (Q);
\draw[arrow,teal] (Q)--node[above right,black] {$e_2$} (T);
\draw[arrow,brick] (O)--node[below,black] {$e_{02}$} (L);
\draw[arrow,brick] (L)--node[below right,black] {$f$} (T);
\foreach \v in {O,P,Q,T,L,M}{\node[pt] at (\v) {};}
\node[below left] at (O) {$c_{00}$};
\node[left] at (P) {$c_{10}$};
\node[above] at (Q) {$c_{11}$};
\node[below] at (L) {$c_{20}$};
\node[right] at (T) {$c_{21}$};
\node[below] at (M) {\small $c_{01}$};
\end{tikzpicture}
\caption{Detection on a pentagon. The decreasing shuffle is $e_1 f e_2$. The other two shuffles use the dashed segments and give strictly smaller integrals. The interior mark $c_{01}$ belongs to the full marking of the pentagon.}
\label{fig:area}
\end{figure}

For instance, take the two lists $(e_1,e_2)$ and $(f)$ in Figure~\ref{fig:area}. The other shuffles $fe_1e_2$ and $e_1e_2f$ differ from the upper path by one adjacent exchange each. A term with the pentagon as distinguished input must use the upper path itself. This example also illustrates why we test on elementary letters. The decreasing pair $(e_1,e_2)$ is a composable string, although it does not define a single increasing path in the first factor.

The proof of Lemma~\ref{lem:detect} works on either factor with the identity in place of $I$. It also works over a graded commutative algebra of parameters, since a nonzero matrix entry in a free module is detected by evaluation on a basis vector. There is no restriction on the polygon support of $v$ in Lemma~\ref{lem:detect}.

\subsection{The Maurer--Cartan equation}
We first prove the assertion of Theorem~\ref{main:mc} about solutions. Assume that $\xi=\gamma_A$ and $\eta=\gamma_B$ satisfy their respective Maurer--Cartan equations. By Lemma~\ref{lem:curv} we have $D_{\xi,\eta}^2=0$, where the two cross terms cancel by the graded tensor rule. Proposition~\ref{prop:shuffle} gives
\[
      b_C'(z)[\mathcal K_C(z)]I=-b_C(z)^2 I
                              =-I D_{\xi,\eta}^2=0.
\]
Lemma~\ref{lem:detect} gives $\mathcal K_C(z)=0$. This proves the full equation, including its components on mixed polygons of arbitrary size. In Appendix~\ref{app:pentagon} we compute the two cancelling incidences on the pentagon of Figure~\ref{fig:area} directly from the orientation lines.

To prove strictness we need the corresponding identity for arbitrary $\xi,\eta$. We use left scalars and extend a homogeneous map $T$ by
$T(t x)=(-1)^{|T||t|}tT(x)$.

\begin{prop}\label{cor:strict}
Over every graded commutative parameter algebra with zero differential we have
\begin{equation}\label{eq:strict}
     \mathcal K_C\big(\tau+J(\xi,\eta)\big)
        =J\big(\mathcal K_A(\xi),\mathcal K_B(\eta)\big).
\end{equation}
\end{prop}
\begin{proof}
Write $v_A=\mathcal K_A(\xi)$ and $v_B=\mathcal K_B(\eta)$. Squaring \eqref{eq:shuffle} and using \eqref{eq:curv} gives
\begin{equation}\label{eq:square}
 b_C'(z)[\mathcal K_C(z)]I
     =I\big(b_A'(\xi)[v_A]\otimes1+1\otimes b_B'(\eta)[v_B]\big).
\end{equation}
Adjoin a parameter $\epsilon$ of degree $-1$ with $\epsilon^2=0$. For an element $v$ of degree one the definition of the distinguished insertion gives
\[
            b_X(\xi+\epsilon v)=b_X(\xi)-\epsilon b_X'(\xi)[v].
\]
The minus sign comes from passing $\epsilon$ through the degree-one operator $\mathcal Q_X$. Apply \eqref{eq:shuffle} to $\xi+\epsilon v_A$ and $\eta+\epsilon v_B$ and compare the coefficients of $-\epsilon$. In the second tensor factor, moving $\epsilon$ past the first bar word cancels the sign for the odd operator on the second factor. Thus
\[
 b_C'(z)[J(v_A,v_B)]I
     =I\big(b_A'(\xi)[v_A]\otimes1+1\otimes b_B'(\eta)[v_B]\big).
\]
Subtracting this equality from \eqref{eq:square} and applying Lemma~\ref{lem:detect} proves \eqref{eq:strict}.
\end{proof}

\begin{proof}[Proof of the strict morphism assertion of Theorem~\ref{main:mc}]
The curvature of the twist $\g_C^\tau$ at $w$ is $\mathcal K_C(\tau+w)$, since $\mathcal K_C(\tau)=0$. For arbitrary homogeneous $u_1,\ldots,u_k$ in $L_A\oplus L_B$ introduce independent graded commutative parameters $t_i$ with $|t_i|=-|u_i|$ and $t_i^2=0$. Substitute $\sum_i t_i u_i$ for $(\xi,\eta)$ in \eqref{eq:strict}. The coefficient of $t_1\cdots t_k$ gives
\[
      q_{C,k}^\tau(Ju_1,\ldots,Ju_k)
          =J\big(q_{A\oplus B,k}(u_1,\ldots,u_k)\big).
\]
The Koszul signs of the extraction agree on the two sides, and the $k!$ permutations cancel the factorial by graded symmetry. These are all the identities for a strict $\Linf$-morphism. Injectivity was checked at the beginning of the section.
\end{proof}

\subsection{Dependence on the factor amplitudes}
We first consider changes of the factors by Maurer--Cartan homotopies. Section~\ref{sec:cross} treats a different equivalence given by changes of elementary bases.

\begin{cor}\label{cor:gauge}
The assignment \eqref{eq:Gamma} respects Maurer--Cartan homotopies of the factors. Homotopic factor amplitudes yield strictly unital isomorphic deformed grid categories. The resulting map on the reduced bar is the identity plus terms strictly decreasing the graph integral.
\end{cor}
\begin{proof}
Use the polynomial de Rham algebra $\Omega=\kk[t,dt]$ with $d(t)=dt$ and $(dt)^2=0$. A homotopy is a Maurer--Cartan element over $\Omega$ with the given evaluations at $0,1$, including the coefficient differential in its equation. The strict morphism of Proposition~\ref{cor:strict} extends over $\Omega$, since the copy maps commute with the coefficient differential and $\tau$ is constant. This proves the first assertion.

On the bar complex of the sum the resulting total operator has the form
\[
                  d_\Omega+b(t)+dt\,h(t)
\]
with $h(t)$ a degree-zero coderivation and the differential form on the left. The cellular identities apply after adding $d_\Omega$ by the graded Leibniz rule. Squaring gives $\dot b=b h-h b$. Every coefficient of $h$ uses at least one finite cell, coming from the $dt$ part of the amplitude. The graph integral of the concatenated underlying path strictly decreases in every term, and only finitely many integral values occur on a fixed pair of endpoints. The differential equation
\[
                    \dot F=-hF,\qquad F(0)=\id
\]
therefore has a polynomial solution by finite iterated integration in characteristic zero. It is a coalgebra map by the coderivation identity and uniqueness of the initial value problem. The difference $b(t)F(t)-F(t)b(0)$ has zero initial value and derivative equal to $-h$ times itself. Hence $F(1)$ intertwines the two structures and is invertible by triangularity. Extend by strict units. The argument with a path in one factor alone proves the corresponding assertion for its directed algebra.
\end{proof}

\section{The tensor product of the deformed algebras}\label{sec:bar}

Put $\catA=R_{A,\gamma_A}$ and $\catB=R_{B,\gamma_B}$. We have identified the underlying graded space of $R_{C,\gamma_A\boxplus\gamma_B}$ with that of $\catA\otimes\catB$. In general the isomorphism of Theorem~\ref{main:ts} has higher components. To construct them we use the part of the bar operator already determined in Section~\ref{sec:mc}.

\subsection{The bar construction of the tensor product}
For the next two subsections, $\catA$ and $\catB$ may be any two uncurved strictly unital directed $\Ainf$-categories on finite ordered sets, with endomorphism algebras $\kk$. Denote by $R$ the graded quiver with objects $(i,j)$ and morphism spaces
\[
          R((i,j),(k,l))=\catA(i,k)\otimes\catB(j,l).
\]
We use $\BarC R$ for the reduced bar coalgebra with the length-zero object terms as in Section~\ref{sec:model}. Its pure letters are $s(a\otimes1)$ and $s(1\otimes v)$, and its mixed letters are $s(a\otimes v)$ with $a,v$ strictly forward. Write $I$ for the shuffle of \eqref{eq:I}.

All bar coderivations in this section preserve object endpoints and vanish on the length-zero terms. Consider a square-zero bar coderivation $b$ of degree one on $\BarC R$. We impose the conditions
\begin{equation}\label{eq:abstract}
 b I=I(b_\catA\otimes1+1\otimes b_\catB),\qquad
 m_2(a\otimes1,1\otimes v)=a\otimes v ,
\end{equation}
where the second equality is required for strictly forward homogeneous arrows. We first check the two structures which will be compared.

\begin{prop}\label{prop:both}
The bar operators of $R_{C,\gamma_A\boxplus\gamma_B}$ in \eqref{eq:sort} and of $\catA\tens\catB$ both satisfy \eqref{eq:abstract}.
\end{prop}
\begin{proof}
For the polygonal structure, the first assertion is Proposition~\ref{prop:shuffle}. For the second, apply Lemma~\ref{lem:facet}(i) and Lemma~\ref{lem:sorting} to the two letters. Square-zero follows from Theorem~\ref{main:mc}.

For the tensor product we use the diagonal on the cellular chains of the associahedra as in \cite[Proposition~4.15, Definition~4.20 and Proposition~4.22]{LM}. After reversing the homological grading, the sign for an insertion of arity $q$ with $p$ preceding and $r$ following inputs is $(-1)^{p+qr}$ apart from the tensor Koszul rule, in agreement with \eqref{eq:susp}. Its binary vertex is sent to the tensor of the two binary vertices. Composing with the augmentation to the associative operad in either component gives the identity. Indeed the composite fixes the binary generator. In each arity $n\geq3$ it sends the top generator to a scalar multiple of itself. Its boundary is nonzero and involves only compositions of smaller generators. Induction on $n$ forces this scalar to be one. Thus the restrictions to the two pure factors are the given structures, since evaluation on units in one factor applies the augmentation.

Now let the input consist of $p>0$ horizontal and $q>0$ vertical letters, with $n=p+q>2$. A term in the diagonal of the top cell is a pair of trees whose dimensions add to $n-2$. In a nonzero evaluation every unit leaf must be removable at a binary vertex by strict unitality. Removing such a leaf and contracting that vertex preserves the dimension
\[
                     \sum_{\nu}(\operatorname{arity}(\nu)-2).
\]
After all removals the two trees have $p,q$ leaves, respectively, allowing a single edge when one number equals one. Their dimensions add to at most
\[
                  \max(p-2,0)+\max(q-2,0)<n-2,
\]
a contradiction. The two mixed binary operations are the usual tensor products with their Koszul signs. Thus the length-one projection of the shuffle identity agrees on pure inputs and vanishes on mixed lists by the sign computation in Proposition~\ref{prop:shuffle}. This proves both conditions.
\end{proof}

\subsection{A quotient of the bar complex}
Let $Z$ be the subspace of $\BarC R$ spanned by the image of $I$, the single mixed letters, and all strings of the two types $\HH\VV$ and $\VV\HH$. Thus $Z$ contains every single letter. Deconcatenation makes $Z$ a subcoalgebra.

\begin{lem}\label{lem:Z}
If $b$ satisfies \eqref{eq:abstract}, it preserves $Z$ and its restriction to $Z$ is uniquely determined. In particular the differential on $R$ is the tensor differential.
\end{lem}
\begin{proof}
The restriction to $\im I$ is given. The length-one part of the shuffle identity in bidegree $(1,1)$ determines the reverse product
\[
          m_2(1\otimes v,a\otimes1)=(-1)^{|a||v|}a\otimes v .
\]
The arity-two identity for $(a\otimes1,1\otimes v)$ then gives
\[
                m_1(a\otimes v)=m_1^\catA(a)\otimes v
                                  +(-1)^{|a|}a\otimes m_1^\catB(v).
\]
These tensors span the mixed summands. This determines all the remaining terms of $b|_Z$.
\end{proof}

\begin{lem}\label{lem:acyclic}
For each pair of endpoints the complex $(\BarC R/Z,b)$ is acyclic.
\end{lem}
\begin{proof}
Give the letters $\HH,\VV$ weight one and $\DD$ weight two. Filter by total weight at most $w$. The differential cannot increase weight. By Lemma~\ref{lem:Z}, on the associated graded the only terms are the internal differentials and the two compositions
\[
                  \HH\VV\longrightarrow\DD,\qquad
                  \VV\HH\longrightarrow\DD .
\]
In particular all the unspecified higher products have disappeared. The subspace $Z$ is homogeneous in weight.

Fix the two projected object chains of lengths $p,q$ and retain the full coefficient complexes along them. Each resulting summand has a pattern of $\HH,\VV,\DD$ consuming the entries of the two chains in order. When $pq=0$ or $p=q=1$ this part of the quotient is zero. For all other chains the only relations from $Z$ are the shuffles of the two lists.

In this proof expand each $\DD$ as $\VV\HH$. Define the inversion number of the pattern to be the number of vertical letters preceding horizontal letters, counted in pairs in the expansion. For example, the three patterns
\[
         \HH\VV\HH,\qquad\HH\DD,\qquad\DD\HH
\]
have inversion numbers $1,1,2$, respectively. The unique pattern of inversion zero is $\HH^p\VV^q$. Its projection from the shuffle summand is an isomorphism of underlying graded spaces. Therefore the quotient identifies with the sum of the patterns of positive inversion. This sum is a subcomplex. Joining $\VV\HH$ preserves the inversion number and joining $\HH\VV$ raises it by one.

Filter this subcomplex by inversion number at least $k$. In the new associated graded we can fix the expanded word. It has at least one consecutive pair $\VV\HH$, since the inversion number is positive. All such consecutive pairs are disjoint. The terms over this word are indexed by subsets of these pairs, indicating those replaced by $\DD$. For each pair the map joining it is an isomorphism of the corresponding coefficient spaces of degree one, including the sign of the preceding suspended inputs.

Choose the first such pair. Write the two halves of this complex, according to whether the pair is unjoined or joined, as $U$ and $V$. With this order the differential is
\[
            \begin{pmatrix}d_U&0\\ T&d_V\end{pmatrix},
        \qquad T:U\longrightarrow V\ \text{invertible},\qquad
                 d_V T+T d_U=0 .
\]
Consequently $T^{-1}$ from $V$ to $U$, extended by zero on $U$, is a contracting homotopy. Both filtrations are finite by directedness. This proves the assertion.
\end{proof}

\begin{cor}\label{cor:shufflequasi}
Under \eqref{eq:abstract} the shuffle $I$ is a quasi-isomorphism of dg coalgebras on every pair of endpoints.
\end{cor}
\begin{proof}
In $Z/\im I$ take representatives of type $\HH\VV$ for the two-letter part using the shuffle relation. The remaining part consists of the single mixed letters. The off-diagonal map is the invertible join $\HH\VV\to\DD$, so the last contraction in Lemma~\ref{lem:acyclic} applies again. The assertion follows from the two successive quotients.
\end{proof}

\subsection{An isomorphism criterion for directed algebras}
\begin{thm}\label{thm:rigid}
Let $b,b'$ be two square-zero bar operators on the same tensor quiver $R$ satisfying \eqref{eq:abstract}. Then there is a strictly unital $\Ainf$-isomorphism $F$ between them whose bar map restricts to the identity on $Z$. In particular $F_1=\id$. Any two such maps are homotopic by a bar homotopy vanishing on $Z$.
\end{thm}
\begin{proof}
For a string going from $(i,j)$ to $(k,l)$ put $w=k-i+l-j$, using the positions in the ordered sets. A nonempty proper substring has strictly smaller $w$. We construct the length-one projection $f$ of $F$ by induction on $w$. We use the same letter $F$ for the bar map. On $Z$ prescribe $f$ to be the projection of the identity. The coalgebra map determined by $f$ then fixes $Z$, since all cuts of $Z$ are in $Z\otimes Z$.

Begin with the identity coalgebra map. Suppose we have made
\[
                            E=b'F-Fb
\]
zero at all widths less than $w$. The map $E$ is a coderivation along $F$. Its reduced coproduct on a string of width $w$ vanishes, since each proper cut involves only smaller widths. Hence at width $w$ the error takes values in length one. Write this component as $e$. By Lemma~\ref{lem:Z}, $e$ vanishes on $Z$. The identity $b'E+Eb=0$ gives $b_1e+eb=0$, where the unary operators agree.

For each pair of endpoints of this width choose a contraction $H$ of the corresponding quotient in Lemma~\ref{lem:acyclic}, possible over a field. The map $h=eH$ has degree zero and satisfies
\[
                 b_1h-hb=-e(bH+Hb)=-e.
\]
Regard $h$ as a map on the original bar complex by projection to the quotient. Replacing $f$ by $f+h$ on this width does not affect a proper cut. Thus the new error differs from the old one on this width by exactly $b_1h-hb$, as desired. The induction is finite. The resulting coalgebra map is invertible because its linear part is the identity and its other terms decrease bar length.

For uniqueness, let $F,G$ be two such maps. The complex of $(F,G)$-coderivations vanishing on $Z$ has differential $K\mapsto b'K-(-1)^{|K|}Kb$. Filter this complex by the smallest width on which the corestriction may be nonzero. A coderivation is determined by its length-one projection, and vanishing on $Z$ is equivalent to vanishing of this projection there. In the associated graded the complex at each width is the Hom complex from the quotient of Lemma~\ref{lem:acyclic} to the suspended output with its unary differential. It is acyclic. The filtration is finite, and $F-G$ is a closed $(F,G)$-coderivation by the coalgebra identities. Hence $F-G=b'K+Kb$ with $K|_Z=0$ and $|K|=-1$. All constructions are on the reduced bar and extend by strict units.
\end{proof}

\subsection{Proof of the algebraic Thom--Sebastiani formula}
\begin{proof}[Proof of Theorem~\ref{main:ts}]
Use Proposition~\ref{prop:sort} to transport the bar operator of $R_{C,\gamma_A\boxplus\gamma_B}$ to the tensor quiver. By Proposition~\ref{prop:both} this operator and the one defined by $\Delta$ satisfy the assumptions of Theorem~\ref{thm:rigid}. Composing the identification of the quivers with the resulting isomorphism gives \eqref{eq:TS}. The linear component is exactly the graded permutation of Proposition~\ref{prop:sort}.
\end{proof}

We give one consequence which also permits us to construct examples directly from directed $\Ainf$-algebras.

\begin{cor}[Concave presentation]\label{cor:concave}
Any two finite directed strictly unital $\Ainf$-categories with scalar endomorphisms and bounded finite-dimensional morphisms have a presentation to which Theorem~\ref{main:ts} applies.
\end{cor}
\begin{proof}
Place each ordered set on a strictly concave chain, chosen generically in the corresponding open chamber. Every nonempty increasing-slope path is a single edge. Every composable sequence of $r\ge2$ forward edges forms the upper path of a polygon with lower path the chord. Use the morphism complexes on edges and put $m_r$ in the coordinates of Definition~\ref{def:coords} on these polygons.

For subdivision terms, excluding the coefficient differential, a rooted facet with $n$ caps and $t$ finite cells of upper lengths $r_i$ satisfies
\[
              n-1=\sum_i(r_i-1),\qquad
              2-n=\sum_i(2-r_i).
\]
The first equality counts edges in the sweep and the second is \eqref{eq:linecount}. Thus $t=1$, so the assigned operations are exactly the resulting operations on the reduced bar. Their square-zero identity, \eqref{eq:curv} and the one-factor version of \eqref{eq:detect} prove the finite Maurer--Cartan equation. Apply Theorem~\ref{main:ts}.
\end{proof}

\section{Mixed higher compositions and examples}\label{sec:mixed}

We compute operations of the polygonal algebra $R_{C,\gamma_A\boxplus\gamma_B}$ in the coordinates \eqref{eq:sort}, before applying the higher components of the isomorphism of Theorem~\ref{main:ts}. This distinction is important since an $\Ainf$-isomorphism with identity linear term can change the individual higher operations. We write $av$ for $a\otimes v$ and leave out the identity factor from a pure arrow. In the following examples the letters $a_i,b_j$ denote arrows.

\subsection{Two associative factors}
Suppose first that $\catA$ and $\catB$ are directed dg algebras. Take their concave presentations of Corollary~\ref{cor:concave}. Every nonzero finite coefficient on the sum is either a binary multiplication or an interchange. Formula~\eqref{eq:linecount} gives $n=2$ for every contributing rooted facet. Thus the deformed algebra is itself a dg algebra. Its binary multiplication is the ordinary tensor multiplication, as follows also by expressing each mixed arrow as a product of two pure arrows and applying associativity. For example, if
\[
                 m_2(a_1,a_2)=u,\qquad m_2(b_1,b_2)=v,
\]
then $m_2(a_1b_1,a_2b_2)=(-1)^{|b_1||a_2|}u\otimes v$.

\subsection{One factor with higher operations}
We first compute the effect of one additional arrow in the other factor. The computation will also be used when both factors have higher operations. The following formulas concern the bar operator. We suppress the suspension on each argument and on the output.

\begin{lem}\label{lem:spectator}
Let $a_1,\ldots,a_p$ and $b_1,\ldots,b_q$ be composable strictly forward arrows of degree zero with $p,q\geq2$. Put
\[
                U=m_p^\catA(a_1,\ldots,a_p),\qquad
                V=m_q^\catB(b_1,\ldots,b_q).
\]
For homogeneous strictly forward arrows $v$ and $u$ of the second and first factors, respectively, one has
\begin{align*}
 b_p(a_1,\ldots,a_i v,\ldots,a_p)&=(-1)^{(p-i)|v|}\,U\otimes v,\\
 b_q(b_1,\ldots,u b_j,\ldots,b_q)&=(-1)^{j|u|}\,u\otimes V.
\end{align*}
Each formula requires only its own list and the indicated additional arrow from the other factor.
\end{lem}
\begin{proof}
In the first case apply $b^2=0$ to $(a_1,\ldots,a_p,v)$. The full horizontal collapse followed by the cross product and the last cross product followed by $b_p$ have signs $(-1)^{|U|}$ and $(-1)^{p-1}$, respectively. These give the first formula at $i=p$ since $|U|=2-p$. With $v$ between consecutive entries the two neighboring cross products give a factor $(-1)^{|v|}$ per move. In the second case begin with $(u,b_1,\ldots,b_q)$. The full vertical collapse contributes $-u\otimes V$, and the first join has sign $(-1)^{|u|}$. The two neighboring joins again give $(-1)^{|u|}$ per move. All other terms vanish by the pure-input restriction of Lemma~\ref{lem:facet}, including terms involving the differential.
\end{proof}

For instance let the first factor have arrows $a_1,a_2,a_3$ of degree zero with $m_3(a_1,a_2,a_3)=u$ and let the second factor have a single forward arrow $v$ of degree zero. Then
\[
 m_3(a_1v,a_2,a_3)=m_3(a_1,a_2v,a_3)
                 =m_3(a_1,a_2,a_3v)=u\otimes v .
\]
These are three different composable strings of objects of the sum.

\subsection{Two factors with nontrivial higher operations}\label{sec:twohigher}
Give each factor four objects $0,1,2,3$. In the first take three successive arrows $a_1,a_2,a_3$ of degree zero and a chord $u:0\to3$ of degree $-1$, all spanning one-dimensional spaces. Besides the units the only nonzero operation is
\[
                       m_3(a_1,a_2,a_3)=\lambda u
\]
for $\lambda\in\kk^\times$. Use $b_1,b_2,b_3,v,\mu$ in the second factor. No two ternary operations compose, so the reduced identities hold. The ternary products are essential. In the arity-three morphism equation to a formal minimal category, all reduced binary products and differentials would vanish. This would force the invertible linear term to annihilate the ternary product.

Present both factors by Corollary~\ref{cor:concave}. The finite input of the sum consists of four copies of each pure quadrilateral and sixteen elementary parallelograms, including the ones involving the chords. The mixed operations include
\begin{equation}\label{eq:m4}
                m_4(a_1b_1,\ a_2,\ a_3b_2,\ b_3)=\lambda\mu\,u\otimes v .
\end{equation}
The diagram records the objects of this operation. Each diagonal arrow denotes a tensor represented by a sorted two-step path.

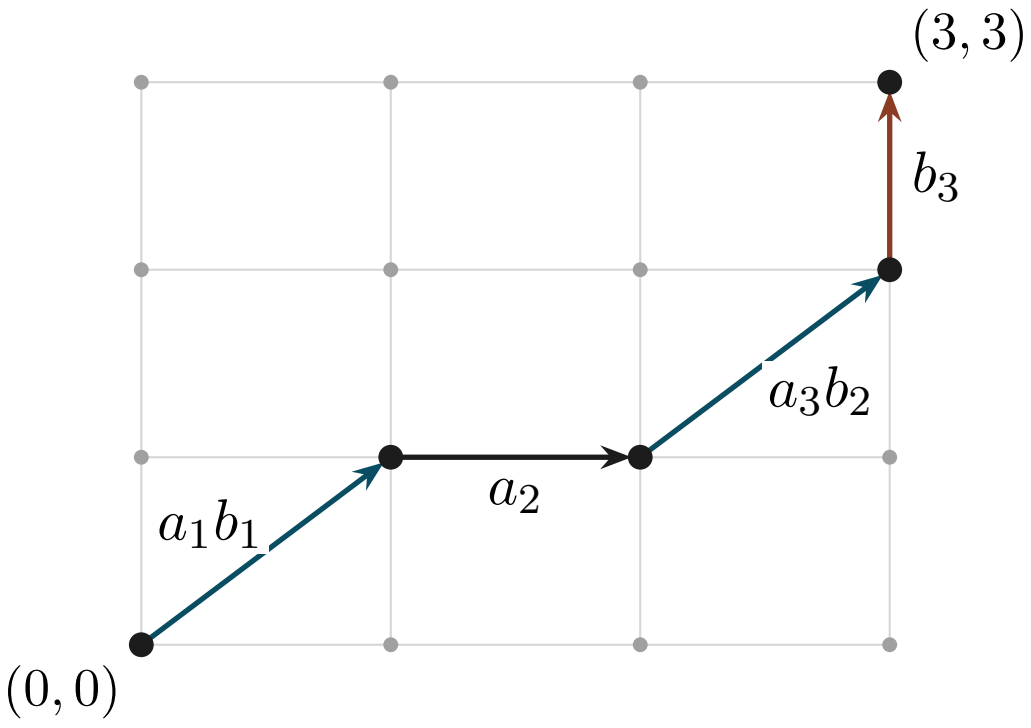
\begin{figure}[htb]
\centering
\begin{tikzpicture}[x=1.65cm,y=1.24cm,arrow/.append style={shorten >=1.6pt}]
\foreach \i in {0,1,2,3} {
    \draw[ink!18] (\i,0)--(\i,3) (0,\i)--(3,\i);
}
\foreach \x in {0,1,2,3} \foreach \y in {0,1,2,3} {\fill[ink!42] (\x,\y) circle (1.4pt);}
\draw[arrow,teal] (0,0)--node[midway,above left=-1pt,fill=white,inner sep=1pt,text=black] {$a_1b_1$} (1,1);
\draw[arrow,ink] (1,1)--node[below,black] {$a_2$} (2,1);
\draw[arrow,teal] (2,1)--node[midway,below right=-1pt,fill=white,inner sep=1pt,text=black] {$a_3b_2$} (3,2);
\draw[arrow,brick] (3,2)--node[right,black] {$b_3$} (3,3);
\foreach \x/\y in {0/0,1/1,2/1,3/2,3/3} {\node[pt] at (\x,\y) {};}
\node[below left] at (0,0) {\small $(0,0)$};
\node[above right] at (3,3) {\small $(3,3)$};
\end{tikzpicture}
\caption{The word $\DD\HH\DD\VV$ in \eqref{eq:m4}. The picture is in the object lattice. Its axes do not prescribe the slopes in the plane of critical values.}
\label{fig:grid}
\end{figure}

We prove this equality below. In fact there are at least nine nonzero fourth compositions on strings formed from these six arrows. The lower bound refers to patterns of inputs, and does not imply linear independence of the outputs.

\subsection{The formula for two mixed arguments}
Fix two composable lists as in Lemma~\ref{lem:spectator}, first of degree zero. A word $W$ in the letters $\HH,\VV,\DD$ reads the next $a_i$, the next $b_j$, or both as $a_i\otimes b_j$, respectively. With $d$ mixed letters the word has length $p+q-d$. Denote by $s_1,\ldots,s_d$ the positions of the mixed letters, starting at one.

For the signs in this section we expand each $\DD$ to $\HH\VV$, in the order of the two tensor factors. Let $N(W)$ count the pairs in this expansion with a vertical step preceding a horizontal step. Define
\[
       \eps_d(W)=(-1)^{N(W)+\sum_r s_r+\binom d2}.
\]
When $d=2$ write $C(W)$ for the unsuspended $m_{p+q-2}$ on the word.

Let $\mathcal W_{ij,kl}$ be the set of words whose two mixed letters are $(a_i,b_j)$ and $(a_k,b_l)$, in that order.

\begin{prop}\label{prop:mixed}
For $1\leq i<k\leq p$ and $1\leq j<l\leq q$ one has
\begin{equation}\label{eq:mixed}
                \sum_{W\in\mathcal W_{ij,kl}}\eps_2(W) C(W)=-U\otimes V .
\end{equation}
In particular
\begin{equation}\label{eq:single}
                C(\DD\HH^{p-2}\DD\VV^{q-2})=U\otimes V .
\end{equation}
If $U$ and $V$ are nonzero, at least $\binom p2\binom q2$ distinct words have nonzero values.
\end{prop}
\begin{proof}
We apply the length-one projection of $b^2=0$ to words $F$ having exactly one mixed letter. We describe the possibly nonzero compositions.

\smallskip
\noindent\emph{(i) The inner operation is unary or the outer operation is unary.}
A unary operation preserves the two endpoints and hence the type of a letter. Terms with an inner differential therefore have an outer operation with one mixed letter and both projected counts at least two. This outer operation vanishes by Lemma~\ref{lem:facet}(ii). The same lemma rules out applying an outer differential to the operation on the whole word. In particular we have not assumed that the arrows are cycles.

\smallskip
\noindent\emph{(ii) The inner operation has arity at least two and misses the mixed letter.}
If all its letters have the same type, it can use at most $p-1$ of the first arrows or $q-1$ of the second arrows. After contraction both projected counts are still at least two, so the outer operation vanishes. In the remaining case Lemma~\ref{lem:facet}(i) allows only an adjacent $\HH\VV$ or $\VV\HH$ join. This produces a word with two mixed letters and the outer operation is $C(W)$. All entries of that word have degree zero.

\smallskip
\noindent\emph{(iii) The inner operation contains the mixed letter and has arity at least two.}
By Lemma~\ref{lem:facet}(ii) its counts are $(r,1)$ or $(1,r)$ for $r\ge2$. In the first case the outer counts are $(p-r+1,q)$, with one mixed letter. Thus $r=p$. Similarly $r=q$ in the second case. These contributions are indexed by the following two formal sums of words, over $1\le i\le p$, $1\le j\le q$,
\[
 \begin{aligned}
  P_V&=\sum_{i,j}\VV^{j-1}\HH^{i-1}\DD\HH^{p-i}\VV^{q-j},\\
  P_H&=\sum_{i,j}\HH^{i-1}\VV^{j-1}\DD\VV^{q-j}\HH^{p-i}.
 \end{aligned}
\]
The two nested products are counted separately when a word occurs in both sums. By Lemma~\ref{lem:spectator} the inner horizontal operation in $P_V$ gives $U b_j$, and the outer vertical operation contributes $(-1)^{j|U|}$. There are $j-1$ preceding suspended letters. Similarly the vertical operation in $P_H$ gives $a_i V$ and the outer operation contributes $(-1)^{(p-i)|V|}$. The two total signs on $U\otimes V$ are therefore
\[
                (-1)^{j-1+j(2-p)},\qquad
                (-1)^{i-1+(p-i)(2-q)}.
\]

We next collect the signs from (ii) and (iii). On words with two mixed letters define
\[
 \partial W=\sum_{r=1}^2(-1)^{r-1}
       (W_{r\to\VV\HH}-W_{r\to\HH\VV}),
\]
where the $r$th mixed letter is replaced by the indicated pair. Multiply the identity for $F$ by $\eps_1(F)$ and sum, retaining each $F$ as a formal basis word. We claim that this gives the vector-valued identity
\begin{equation}\label{eq:boundary}
       \partial\Big(\sum_{W}\eps_2(W) C(W)\,W\Big)
                   =(U\otimes V)(P_H-P_V).
\end{equation}
For the join corresponding to the $r$th mixed letter of $W$ the prefix sign is $(-1)^{s_r-1}$. Expanding that letter to $\VV\HH$ adds one inversion. Expanding the first mixed letter moves the second position one step to the right. Consequently
\[
 \frac{\eps_1(F)(-1)^{s_r-1}}{\eps_2(W)}
            =\begin{cases}
              (-1)^{r-1} & F=W_{r\to\VV\HH},\\
              (-1)^r & F=W_{r\to\HH\VV}.
             \end{cases}
\]
For the displayed terms of $P_V$ and $P_H$ the inversion numbers are $(j-1)p+p-i$ and $j-1+q(p-i)$, respectively. In both cases $s_1=i+j-1$. Substituting these numbers into $\eps_1$ and multiplying by the two signs of (iii) gives $+1$ on $P_V$ and $-1$ on $P_H$. This proves \eqref{eq:boundary}.

Finally fix $i<k$ and $j<l$. Define a linear functional on words with one mixed letter by assigning the value one if that letter is $(a_k,b_l)$ and $b_j$ precedes $a_i$, and zero otherwise. Its value on $\partial W$ is one precisely when $W\in\mathcal W_{ij,kl}$. Indeed, only expanding the letter $(a_i,b_j)$ can change the relative order of $b_j$ and $a_i$ while retaining $(a_k,b_l)$. In this case it is the first mixed letter. The functional vanishes on $P_H$ and has value one on $P_V$. Applying it to \eqref{eq:boundary} gives \eqref{eq:mixed}.

For $(i,j)=(1,1)$ and $(k,l)=(p,2)$ there is exactly one word, with $\eps_2=-1$. This proves \eqref{eq:single} and, for $p=q=3$, \eqref{eq:m4}. The sets $\mathcal W_{ij,kl}$ are disjoint as the two pairs vary. This proves the lower bound.
\end{proof}

\subsection{Homogeneous inputs}
For homogeneous arrows write $\alpha_i=|a_i|$, $\beta_j=|b_j|$, $a=\sum_i\alpha_i$ and $b=\sum_j\beta_j$. Let
\[
        N_{\rm gr}(W)=\sum_{b_j\ {\rm before}\ a_i}\alpha_i\beta_j
\]
in the expansion $\DD\mapsto\HH\VV$. As before $U=m_p^\catA(a_1,\ldots,a_p)$ and $V=m_q^\catB(b_1,\ldots,b_q)$.

\begin{cor}\label{cor:graded}
With the suspension convention \eqref{eq:susp} one has
\begin{equation}\label{eq:graded}
   \sum_{W\in\mathcal W_{ij,kl}}\eps_2(W)(-1)^{N_{\rm gr}(W)}C(W)
                         =-(-1)^{qa}\,U\otimes V .
\end{equation}
In particular the value in \eqref{eq:single} acquires the sign
$(-1)^{qa+\beta_1\sum_{i=2}^p\alpha_i}$.
\end{cor}
\begin{proof}
Extend scalars to the free graded commutative algebra on distinct variables $t_i,u_j$ of degrees $-\alpha_i,-\beta_j$, with zero differential. Apply Proposition~\ref{prop:mixed} to $t_i a_i$ and $u_j b_j$. Each input has total degree zero. The proof of that proposition works over this base, since it uses only the bar identities and the indicated vanishing of operations.

For left scalars the sign in extending $m_r$ on arguments $\lambda_h x_h$ is
\[
                \sum_{h<k}|x_h||\lambda_k|+(2-r)\sum_h|\lambda_h|.
\]
This follows by moving the scalars to the left and applying a map of degree $2-r$. In the suspended convention $s(\lambda x)=(-1)^{|\lambda|}\lambda sx$, which gives the same extension by \eqref{eq:susp}. Compare the coefficient of $t_1\cdots t_p u_1\cdots u_q$. Put
\[
       Q=\sum_{i<k}\alpha_i\alpha_k+\sum_{j<l}\beta_j\beta_l+ab.
\]
For a word $W$ the sign exponent is
\[
             Q+(p+q-2)(a+b)+N_{\rm gr}(W).
\]
Indeed $Q$ counts all passages of arrow factors through later scalars, including those within the mixed letters. The last term is the permutation of the scalars into the stated order. On the right the exponent, apart from the displayed minus sign of \eqref{eq:mixed}, is
\[
 \sum_{i<k}\alpha_i\alpha_k+pa+
 \sum_{j<l}\beta_j\beta_l+qb+|U|b
              \equiv Q+pa+(p+q)b\pmod 2,
\]
since $|U|=a+2-p$. Cancelling the common sign proves \eqref{eq:graded}. The coefficient being compared is well defined even when some degrees are odd, because the variables are distinct.
\end{proof}

\begin{rem}
When $p=q=2$ the sole word is $\DD\DD$ and \eqref{eq:graded} gives the sign $(-1)^{\alpha_2\beta_1}$ of the graded tensor product. The argument in this section applies to paths of arbitrary length representing individual arrows. Concave presentations were used only to specify the examples.
\end{rem}

\begin{cor}\label{cor:bothmodels}
The identities of Lemma~\ref{lem:spectator}, Proposition~\ref{prop:mixed} and Corollary~\ref{cor:graded} hold also in the associahedral tensor product of two strictly unital directed $\Ainf$-categories.
\end{cor}
\begin{proof}
For lists of pure letters Proposition~\ref{prop:both} gives the two binary joins and the vanishing in higher arity when both factors move. For a list with one mixed letter and projected counts $p,q\ge2$ its length is $n=p+q-1$. In a nonzero summand of the associahedral diagonal, removing all unit leaves as in that proposition preserves the sum of the tree dimensions. After removal the sum is at most
\[
                  (p-2)+(q-2)=n-3,
\]
whereas the diagonal of the top cell has degree $n-2$. This gives precisely the vanishing in Lemma~\ref{lem:facet}\textup{(ii)}. The stated formulas now follow from the same bar identities. The argument establishes the signed sums and the single-word values specified there. It does not identify the two models term by term on general mixed words.
\end{proof}

\smallskip
\noindent\emph{The arity-four calculation in the associahedral model.}
There is a direct check of \eqref{eq:m4} in this model. Write a pair of parentheses for a vertex, with its immediate arguments as inputs. On the word $\DD\HH\DD\VV$ the projected lists are $(a_1,a_2,a_3,1)$ and $(b_1,1,b_2,b_3)$. Since the only nonzero reduced products are ternary, a contributing pair of trees must have one binary and one ternary vertex in each factor. The binary vertex must remove the unit. Among the four terms of bidegree $(1,1)$ in the arity-four diagonal of \cite[the example following Proposition~4.15]{LM}, only
\[
                        ((123)4)\ \otimes\ (1(23)4)
\]
has both required properties. Its coefficient is $+1$. The two evaluations give $\lambda u$ and $\mu v$, with no input permutation sign. This computes the same fourth product by a second argument.

For clarity, the full list for these two factors in the associahedral model is given below. The entry is the coefficient of $\lambda\mu\,u\otimes v$. In each of the four terms just described, a word contributes precisely when both unit leaves meet binary vertices.
\[
\begin{array}{c|l}
\text{coefficient}&\text{words}\\ \hline
+1 & \mathsf{HVDD},\ \mathsf{HDVD},\ \mathsf{HDDV},\ \mathsf{DHDV},\ \mathsf{DDHV}\\
-1 & \mathsf{VDHD},\ \mathsf{DVHD},\ \mathsf{VDDH},\ \mathsf{DVDH}\\
 0 & \mathsf{VHDD},\ \mathsf{DHVD},\ \mathsf{DDVH}
\end{array}
\]
Each pair of mixed positions in \eqref{eq:mixed} contributes a signed sum of $-1$ in this table. The polygonal calculation proves those same sums and the singleton formula. The table itself uses the chosen diagonal.

\section{Diagonal interchanges and their periods}\label{sec:cross}

\subsection{The diagonal crossing condition}
In Theorem~\ref{main:mc} the interchange is prescribed by the graded transposition. We now consider the effect of multiplying it by a different scalar on each pair of basis arrows. We use the same graded spaces and zero spaces as in \eqref{eq:edges}. Choose homogeneous bases at each copy of an elementary edge. Across copies we identify the basis labels, including the cohomological degree of each label. Work on one pair of connected components of the two underlying undirected graphs of elementary arrows. Choose a reference row $j_*$ and column $i_*$. All other differentials and pure polygon maps may vary from copy to copy.

\begin{defn}\label{def:diagonal}
A Maurer--Cartan system on $C$ satisfies the \emph{diagonal crossing condition} if its only mixed finite coefficients occur on the elementary parallelograms and send each homogeneous basis pair to the graded transposed pair times a nonzero scalar. There is no diagonality requirement on the pure maps.
\end{defn}

Here the word \emph{system} includes the differentials of the edge complexes. Once these are chosen, we denote the Maurer--Cartan element by $\beta$. Its restrictions to the reference slices are Maurer--Cartan elements. Indeed the rooted operators restrict by Lemma~\ref{lem:local}, so the assertion follows from \eqref{eq:curv} and the one-factor version of Lemma~\ref{lem:detect}.

We write $\gamma_A,\gamma_B$ for the actual reference amplitudes and $\Gamma=\gamma_A\boxplus\gamma_B$ for the ordinary product of these data. All comparisons in the following statement use fixed reference data. Part \textup{(i)} concerns changes of frames on elementary complexes, under which the nonreference differentials are allowed to vary. This is a different equivalence relation from Maurer--Cartan homotopy. Part \textup{(ii)} concerns the resulting directed categories.
\begin{thm}[Crossing parameters and recognition]\label{main:period}
For $X=A,B$ let $K_X$ be the graph of basis arrows filled along the boundaries of nonzero decorated polygon and differential entries of the reference data. Put $G_X=H_1(K_X;\Z)$. Then the following statements hold.
\begin{enumerate}[label=\textup{(\roman*)}]
\item With the reference bases fixed, the Maurer--Cartan systems modulo diagonal rescaling of the remaining elementary generators are classified by
\[
                     \Hom_{\Z}(G_A\otimes_{\Z}G_B,\kk^\times).
\]
\item The associated category is isomorphic to a scalar twist of $R_{C,\Gamma}$. It is $\Ainf$-isomorphic by an object-preserving map to the ordinary tensor product in \eqref{eq:TS} if and only if its graded cohomology category is isomorphic by an object-preserving map to the ordinary graded tensor product of the two cohomology categories.
\end{enumerate}
\end{thm}

\subsection{Transport of coefficients}
Take elementary homogeneous basis arrows $e:i_0\to i_1$ and $f:j_0\to j_1$, with copies $e_j,f_i$. Define $\rho_{ef}\in\kk^\times$ in travel order by
\begin{equation}\label{eq:rho}
 m_2(f_{i_0},e_{j_1})
    =(-1)^{|e||f|}\rho_{ef}\,m_2(e_{j_0},f_{i_1}).
\end{equation}
The two products here are elementary. One is an increasing join and the other uses a single switch. If the upper path is $fe$, the multiplier of the finite switch relative to the graded transposition is $\rho_{ef}$. If the upper path is $ef$, that multiplier is $\rho_{ef}^{-1}$. Formula~\eqref{eq:rho} fixes one convention for both slope orders.

For a decorated polygon $P$ write $\partial P=u_P-l_P$ as a chain of basis arrows, including the specified input and output labels. For a matrix entry $x\mapsto y$ of an elementary differential set $\partial P=x-y$. Write $\lambda_{P,j}$ for a horizontal entry and $\mu_{i,Q}$ for a vertical one. Extend an assignment of nonzero scalars to edges multiplicatively to integral chains, and $\rho$ multiplicatively in each argument.

Under the frame change $e_j\mapsto s_{e,j}e_j$, $f_i\mapsto t_{i,f}f_i$, the coefficients become
\begin{align}
 \rho'_{ef}&=\rho_{ef}
             \frac{t_{i_0,f}s_{e,j_1}}{s_{e,j_0}t_{i_1,f}},\label{eq:frame}\\
 \lambda'_{P,j}&=s_j(\partial P)\lambda_{P,j},\qquad
 \mu'_{i,Q}=t_i(\partial Q)\mu_{i,Q}.\label{eq:framepure}
\end{align}
Here $s_j(e)=s_{e,j}$ and $t_i(f)=t_{i,f}$. The second formula is the ratio of the input and output frame scalars. This includes entries of the differential.

\begin{prop}[Transport]\label{prop:transport}
For every entry, including zero entries, the Maurer--Cartan equation implies
\begin{equation}\label{eq:transport}
 \lambda_{P,j_1}=\rho(\partial P,f)\lambda_{P,j_0},
 \qquad
 \mu_{i_1,Q}=\rho(e,\partial Q)^{-1}\mu_{i_0,Q}.
\end{equation}
\end{prop}
\begin{proof}
\emph{Standardizing one family of squares.}
Fix $f$ and temporarily set $s_{e,j_1}=\rho_{ef}^{-1}$ for every $e$, with all other frame scalars equal to one. This calculation may change the reference frames. We will restore them at the end. By \eqref{eq:frame} all crossings with this $f$ are now standard. In these bases, for every increasing horizontal basis word $a$ the two products with $f$ are $a\otimes f$ and $(-1)^{|a||f|}a\otimes f$ in the coordinates of \eqref{eq:sort}. Indeed Lemma~\ref{lem:facet}\textup{(i)} leaves only switches on mixed lists of pure inputs. The binary calculation thus depends only on the chosen switches. We may compute it with zero differentials and zero pure finite inputs by Remark~\ref{rem:diag}. This argument uses no associativity assumption on the deformed binary operation.

\emph{Comparing the two rooted operations.}
For $n\geq1$ take composable homogeneous horizontal words $a_1,\ldots,a_n$ and shuffle their suspended letters with $sf$ as in \eqref{eq:I}. Use \eqref{eq:sort} as an identification of graded spaces at this stage. The full bar operator $b$ satisfies $b^2=0$. We describe the length-one part of its square on this shuffle.

In the first application of $b$ the two unlike adjacent joins cancel in pairs, by the suspension signs of Proposition~\ref{prop:shuffle}. The other letters in each such pair have the same translations after the join. No longer mixed list of pure letters contributes. After a proper horizontal collapse the second operation would have to consume a mixed list of pure letters of length greater than two, which is impossible by Lemma~\ref{lem:facet}\textup{(i)}. A unary operation on $f$ leaves such a list when $n>1$. If $n=1$, project the final output to vertical cohomological degree $|f|$. The unary operation on $f$ has vertical degree $|f|+1$, even when its output path has more than one edge. The ensuing binary join preserves this degree because every switch is diagonal. It is therefore removed by this projection. In particular $f$ need not be closed.

Only the two full horizontal collapses, with $f$ last or first, remain. They use rows $j_0$ and $j_1$, respectively. Put $D=\sum_i(|a_i|-1)$, $u=D+2$ and $d=|f|$. Removing the common suspension sign of the horizontal operation, the exponents are
\[
      u,\qquad (d-1)D+(d-1)+d+ud .
\]
The terms in the second exponent come from the shuffle, the preceding letter, the binary suspension and the graded switch, respectively. The exponents differ by one modulo two. Tensoring with the nonzero vector $f$ is injective. Hence the two horizontal operations agree in the temporary frames.

\emph{Recovering the finite entries.}
On one elementary input project the unary operation back to that edge. Any finite replacement would strictly decrease the graph integral of \eqref{eq:area}, so this projection gives the elementary differential. For a polygon $P$ evaluate on its elementary upper steps and project to its lower word. The single-tile contribution is the coordinate of Definition~\ref{def:coords}. Indeed the two boundary paths have no common edge, so a single tile occupies the whole difference. Every other contribution involves only polygons of strictly smaller area. By Lemma~\ref{lem:local} their incidences are the same in both rows. Induction on area therefore identifies every decorated entry. Applying \eqref{eq:framepure} to the temporary frames gives
\[
              \lambda_{P,j_0}=\rho(\partial P,f)^{-1}\lambda_{P,j_1}.
\]

For the columns fix $e$ and use instead $t_{i_1,f}=\rho_{ef}$ for every $f$. This time shuffle a vertical list with $se$. Taking $D$ from the vertical list, $u=D+2$ and $d=|e|$, the two exponents with $e$ last and first are
\[
                   u+ud,\qquad (d-1)D+(d-1)+d .
\]
They again differ by one. The unary exception is removed by projecting to horizontal degree $d$. The same recovery argument gives $\mu_{i_0,Q}=\rho(e,\partial Q)\mu_{i_1,Q}$, proving the second formula.
\end{proof}

\subsection{The two integral groups}
Let $\mathcal G_A$ be the graph with one vertex for each object and one oriented edge for each elementary basis arrow, including parallel arrows. It is an undirected graph with a chosen orientation used for taking chains. Attach a two-cell along $u_P$ followed by the reverse of $l_P$ for each nonzero decorated reference entry. For a differential entry this attaches a disk along the two parallel edges. Write $K_A$ for the resulting complex and define $K_B$ similarly. Thus
\[
 G=H_1(K_A;\Z)=
 \frac{Z_1(\mathcal G_A;\Z)}
      {\langle\partial P:\lambda_{P,j_*}\ne0\rangle},
 \qquad H=H_1(K_B;\Z).
\]
For integral cycles $z,w$ in the two graphs consider the period
\begin{equation}\label{eq:period}
                      \chi([z],[w])=\prod_{e,f}\rho_{ef}^{z_e w_f}.
\end{equation}

\begin{lem}\label{lem:trees}
The period is a well-defined bicharacter $G\times H\to\kk^\times$ invariant under diagonal rescalings. Fix spanning trees in the two graphs. There are frames fixing both reference slices in which all pure data are the unchanged copies of the reference data and
\begin{equation}\label{eq:normal}
                    \rho_{ef}=\chi(g_e,h_f).
\end{equation}
Here $g_e$ is the class of $e$ followed by the return path in the first tree and $h_f$ is defined using the second tree.
\end{lem}
\begin{proof}
The extra factors of \eqref{eq:frame} involving $s$ telescope along $w$ and those involving $t$ telescope along $z$. By \eqref{eq:transport} a pure entry is zero on all copies or on none. For a nonzero entry traverse a closed walk in the other graph, using inverse transport for backward steps. The entry returns to its initial value. This gives $\rho(\partial P,w)=1$ and, in the other direction, $\rho(z,\partial Q)=1$. Every integral cycle is a sum of closed walks. The periods therefore descend to the stated quotients without passing to a saturation of the relation subgroups.

Root the two trees at $i_*$ and $j_*$. With $s=1$, set $t_{i_*,f}=1$ and solve
\[
               t_{i_1,f}/t_{i_0,f}=\rho_{ef}
\]
along the first tree for each $f$. The values are uniquely determined on a tree. Now every crossing involving an edge of this tree has weight one. For the resulting coefficients $\rho^{(1)}$ set $s_{e,j_*}=1$ and solve
\[
             s_{e,j_1}/s_{e,j_0}=(\rho^{(1)}_{ef})^{-1}
\]
along the second tree. If $e$ belongs to the first tree all these $s_{e,j}$ are one, so both normalizations hold simultaneously. Both reference slices are fixed.

For a pair of non-tree edges the period on their fundamental cycles is now just the single remaining coefficient. This proves \eqref{eq:normal}, also when either edge is a tree edge. For a cycle $z$ we have $\sum_e z_eg_e=[z]$, since the difference of the cycle and the sum of its fundamental cycles is a cycle supported on a tree. In particular $\sum_e(\partial P)_e g_e=0$ for every nonzero pure entry, and similarly in the other factor. Equation~\eqref{eq:transport} then makes all pure coefficients constant across copies.
\end{proof}

\subsection{Realizing every character}
Give an elementary horizontal arrow auxiliary degree $(g_e,0)$ and a vertical one degree $(0,h_f)$, and add degrees along paths. These degrees carry no Koszul signs. Every nonzero entry of the untwisted action preserves total auxiliary degree, since pure attaching chains vanish in homology and ordinary switches preserve both labels. With $x=(g,h)$ and $y=(g',h')$ define
\[
               \alpha(x,y)=\chi(g',h).
\]
It is a normalized two-cocycle by bilinearity. For a homogeneous $\Ainf$-category graded by $G\oplus H$ denote by a superscript $\alpha$ the twist
\begin{equation}\label{eq:twist}
 m_n^\alpha(v_1,\ldots,v_n)
     =\prod_{r<s}\alpha(x_r,x_s)\,m_n(v_1,\ldots,v_n),
                 \qquad x_r=\deg_{\rm aux}v_r .
\end{equation}
For the insertion of a consecutive block the inner multiplier accounts for pairs within the block. The outer multiplier accounts for pairs outside it and for all pairs having exactly one index in it, by additivity of the output degree and bilinearity of $\alpha$. Each pair is thus counted once, independently of the insertion. The same proof, using consecutive blocks of inputs, shows that applying \eqref{eq:twist} to Taylor components twists auxiliary-degree-preserving functors and their composition. The linear term and strict units are unchanged.

\begin{prop}\label{prop:twist}
Every bicharacter occurs in \eqref{eq:period}. In the frames of Lemma~\ref{lem:trees} the associated category is strictly isomorphic to $R_{C,\Gamma}^\alpha$.
\end{prop}
\begin{proof}
Copy the pure data and choose each finite switch by \eqref{eq:rho} and \eqref{eq:normal}. For a path $w$ decorated by elementary labels put
\[
            L(w)=\prod_{\substack{f\text{ before }e\text{ in }w\\
                              f\text{ vertical},\ e\text{ horizontal}}}
                            \chi(g_e,h_f).
\]
This definition applies also to paths without a slope condition. Each elementary switch differs from the ordinary switch by $L(\text{upper})/L(\text{lower})$, with the inverse required when the vertical step has smaller slope. A pure replacement or a nonzero elementary differential leaves $L$ unchanged inside any surrounding path, by preservation of its total degree.

Consequently each summand in a bounded curvature coefficient from $u$ to $l$ acquires the same multiplier $L(u)/L(l)$, including the terms of the internal Hom differential. The ratios telescope in the sweep, independent of intermediate labels. Curvature therefore vanishes by Theorem~\ref{main:mc}. The periods have the prescribed values because the tree retraction fixes cycles.

For a rooted operation from $w_1,\ldots,w_n$ to $w$ the multiplier is
\[
          \frac{L(w_1\cdots w_n)}{L(w)}
           =\frac{\prod_i L(w_i)}{L(w)}
                          \prod_{r<s}\alpha(x_r,x_s).
\]
Thus multiplication of each basis word by $L(w)$ gives the asserted strict isomorphism.
\end{proof}

Two systems with the same periods give identical normalized data by Lemma~\ref{lem:trees}. Conversely the periods are invariant under the allowed rescalings, and Proposition~\ref{prop:twist} realizes every character. This proves Theorem~\ref{main:period}\textup{(i)} and its twist assertion. In particular triviality of all periods is necessary and sufficient for identification in rescaled elementary frames. If all crossings are signs, the tree normalizations use only signs.

\subsection{Recognition on cohomology}\label{sec:coho}
The frame criterion can be stronger than necessary for the category. We now identify the precise part of $\chi$ detected by an object-preserving isomorphism. Set
\[
          \catA=R_{A,\gamma_A},\qquad
          \catB=R_{B,\gamma_B},\qquad
          \catT=R_{C,\Gamma}.
\]
For each nonidentity cohomology space of $\catA$ take a basis homogeneous in both cohomological and auxiliary degrees. Draw a graph with one edge per such basis member and label the edge by its degree in $G$. Define
\[
  G_0=\im\big(H_1(\text{cohomology graph of }\catA;\Z)
                           \longrightarrow G\big)
\]
by adding degrees with signs along walks, and similarly define $H_0\subset H$ for $\catB$. For fixed auxiliary gradings these subgroups depend only on the dimensions of the homogeneous Hom components. They are defined even when the cohomology graphs are disconnected.

They are also independent of the elementary spanning trees. With one root fixed, let $p_i,p'_i$ be the chains from the root to $i$ in two trees. The degrees of $e:i\to k$ are represented by $p_i+e-p_k$ and $p'_i+e-p'_k$. The second degree minus the first is $u_i-u_k$ for $u_i=[p'_i-p_i]$. This holds also on every path and every homogeneous cohomology class with these endpoints. The change telescopes around closed walks. The same argument applies to the second factor.

\begin{thm}\label{thm:recognize}
The following three conditions are equivalent.
\begin{enumerate}[label=\textup{(\roman*)}]
\item The restriction of $\chi$ to $G_0\times H_0$ is identically one.
\item There is an object-preserving graded category isomorphism
$H^*(\catT^\alpha)\cong H^*(\catA)\otimes H^*(\catB)$.
\item There is an object-preserving strictly unital $\Ainf$-isomorphism $\catT^\alpha\simeq\catT$.
\end{enumerate}
In (ii) the grading required of the isomorphism is only the cohomological grading.
\end{thm}

\begin{proof}
The cohomology of $\catT$ is the ordinary tensor product by Theorem~\ref{main:ts} and the Künneth isomorphism over $\kk$. Its identification is the unshuffle, which respects auxiliary degrees because the unary map is the tensor differential under \eqref{eq:sort}. The twist preserves this differential. In particular (iii) implies (ii).

\emph{Necessity of the cycle test.}
Suppose (ii) and let $\phi_j$ and $\psi_i$ be the restrictions of the isomorphism to the pure cohomology rows and columns. For homogeneous basis arrows $x:i\to k$ and $y:j\to l$ with auxiliary degrees $g_x,h_y$, comparison of the two cross products gives
\begin{equation}\label{eq:simple}
           \phi_l(x)\otimes\psi_i(y)
            =\chi(g_x,h_y)\,\phi_j(x)\otimes\psi_k(y).
\end{equation}
The ordinary Koszul signs cancel. Each tensor is nonzero. Hence along a component of the second graph, all the $\phi_j(x)$ for a fixed $x$ are scalar multiples $r_{x,j}$ of a single vector. Likewise write the multiples of $\psi_i(y)$ as $t_{i,y}$ on a component of the first graph. Then
\[
             \chi(g_x,h_y)
                   =\frac{r_{x,l}\,t_{i,y}}{r_{x,j}\,t_{k,y}}.
\]
Products over a pair of integral cycles telescope. All cycles split as sums over connected components, proving (i). This reasoning permits arbitrary linear changes of basis inside the cohomological Hom spaces.

\emph{Splitting the contractible summands.}
Choose a splitting $M\oplus T$ of each reduced morphism complex of $\catT$ into homogeneous representatives of cohomology and a contractible subcomplex, respecting the auxiliary grading. In these coordinates there is an auxiliary-degree-preserving $\Ainf$-isomorphism to a structure in which the only operations on $T$ are unary and all higher reduced maps are $M^{\otimes n}\to M$.

For completeness, suppose the splitting has been achieved below arity $n\ge2$. In arity $n$ project the square-zero relation to the sum of Hom spaces with at least one $T$ input or with output in $T$. The terms composed of smaller nonlinear maps vanish in this projection. Thus the projected component of $b_n$ is closed for $[b_1,-]$. Each such Hom complex is contractible by a contraction of the output or of a $T$ input, using the graded tensor rule. Write $r_n$ for the projection in question and choose a degree-zero map $h_n$ on those summands, zero on the remaining one, such that $[b_1,h_n]=r_n$. Let $F$ have corestrictions $\id,h_n$ in arities $1,n$ and zero otherwise. It is invertible by the length filtration. The component of $FbF^{-1}$ in arity $n$ is $b_n-[b_1,h_n]$ and lower components are unchanged. The process is finite by directedness. The contractions and primitives can all be chosen homogeneous of auxiliary degree zero. By \eqref{eq:twist} the same splitting is available on the twisted side, with the minimal operations twisted.

\emph{Removing the twist on the minimal summand.}
Assume (i). In each component of the two cohomology graphs choose a rooted spanning tree. Write $a_i\in G,b_j\in H$ for sums of edge degrees with signs from the respective roots to the vertices. A homogeneous cohomology arrow of the product,
\[
                x:(i,j)\longrightarrow(k,l),\qquad
                \deg_{\rm aux}x=(g_x,h_x),
\]
has residual degrees
\[
       g'_x=g_x-a_k+a_i\in G_0,\qquad
       h'_x=h_x-b_l+b_j\in H_0.
\]
Indeed a nonzero homogeneous Künneth component contains a nonzero simple tensor. It supplies a cohomology edge or an identity in each projection, and returning along the tree closes a cycle. This applies to every nonzero homogeneous component of $M$ by Künneth.

We now construct the rescaling from the twisted minimal structure to the ordinary one. For the above degree and endpoint data put
\begin{equation}\label{eq:c}
                c(x)=\chi(g_x,b_j)\,\chi(a_k,h'_x)^{-1}.
\end{equation}
Let $y:(k,l)\to(m,n)$ be a second homogeneous arrow. Use $xy$ to denote the combined endpoints and sum degree, even when the binary product vanishes. Put $\Delta b_x=b_l-b_j$ and $\Delta a_y=a_m-a_k$. Since $h'_{xy}=h'_x+h'_y$, we obtain
\begin{align*}
 \frac{c(x)c(y)}{c(xy)}
 &=\frac{\chi(g_x,b_j)\chi(g_y,b_l)}{\chi(g_x+g_y,b_j)}
   \frac{\chi(a_m,h'_x+h'_y)}{\chi(a_k,h'_x)\chi(a_m,h'_y)}\\
 &=\chi(g_y,\Delta b_x)\chi(\Delta a_y,h'_x)
  =\frac{\chi(g_y,h_x)}{\chi(g'_y,h'_x)} .
\end{align*}
The denominator in the last expression is one by \textup{(i)}. For any composable sequence of homogeneous arrows, the residual degrees of a consecutive block are the sums of the residual degrees of its entries. Thus they too belong to $G_0$ and $H_0$. Iterating the identity gives
\[
 c(x_1\cdots x_n)\prod_{r<s}\alpha(\deg_{\rm aux}x_r,\deg_{\rm aux}x_s)
                       =\prod_{r=1}^n c(x_r).
\]
Every nonzero higher product has the combined auxiliary degree. Consequently multiplication by $c$ on $M$, extended by the identity on $T$, intertwines all the twisted operations with the ordinary ones by \eqref{eq:twist}. It fixes the units. Composing this strict isomorphism with the two splittings proves \textup{(iii)}.
\end{proof}

This completes the proof of Theorem~\ref{main:period}. The recognition result is specific to the indicated family of diagonal twists. It makes no assertion that the cohomology category determines a general directed $\Ainf$-category.

\subsection{When all sign choices give the labelled tensor product}\label{sec:signs}
In this subsection the elementary graphs, the homogeneous basis labels and the reference data are fixed. Define
\[
       \overline G_0=\im(G_0\to G/2G),\qquad
       \overline H_0=\im(H_0\to H/2H).
\]
The coefficient field of the categories is still $\kk$.

\begin{cor}\label{cor:sharp}
All diagonal systems with the prescribed reference data and elementary crossing multipliers in $\{1,-1\}$ give the ordinary tensor product up to object-preserving $\Ainf$-isomorphism if and only if
\[
                        \overline G_0=0\quad\text{or}\quad
                        \overline H_0=0 .
\]
In particular it is sufficient that $H_1(K_A;\mathbb F_2)=0$ or $H_1(K_B;\mathbb F_2)=0$.
\end{cor}
\begin{proof}
A bicharacter with values in $\{\pm1\}$ on the whole of $G\times H$ factors through a bilinear form over $\mathbb F_2$ on the two quotients by doubles. If either indicated image is zero, its restriction to $G_0\times H_0$ is trivial. Apply Theorem~\ref{thm:recognize}.

If both images are nonzero, take linear functionals $\ell:G/2G\to\mathbb F_2$ and $m:H/2H\to\mathbb F_2$ each taking value one on some element of the respective image. The character
\[
                    \chi(g,h)=(-1)^{\ell(\bar g)m(\bar h)}
\]
is nontrivial on $G_0\times H_0$. Proposition~\ref{prop:twist} realizes it with sign coefficients. By Theorem~\ref{thm:recognize} this system fails the labelled tensor formula. Finally the universal coefficient theorem gives $H_1(K_A;\mathbb F_2)\cong G/2G$ since $H_0(K_A;\Z)$ is free, and similarly for $K_B$.
\end{proof}

Two distinctions are useful here. The image $\overline G_0$ may vanish even if $G_0/2G_0$ does not, as the inclusion $2\Z\subset\Z$ illustrates. Also the sufficiency argument applies to any $\chi$ which is sign-valued on the full groups. If only its restriction takes values in $\{\pm1\}$, that restriction need not factor through the indicated images. The converse constructs a possible algebraic system. It makes no assertion about its realization by a potential.

\section{Testing the periods by binary compositions}\label{sec:tests}

The description of $\chi$ in Section~\ref{sec:cross} used bases of elementary complexes and all nonzero pure polygon entries. For applications we would like to test its restriction to $G_0\times H_0$ without choosing identifications of the different copies of a Hom space. We give such a test under the diagonal crossing condition. Throughout this section
\[
                    \mathcal H=H^*(R_{C,\beta}).
\]
We retain the labels of the objects. All products in this section are products in $\mathcal H$.

\subsection{One square}
For $i<k$ and $j<l$ denote the four side spaces by
\[
 \begin{aligned}
 U_t&=\mathcal H((i,t),(k,t)) &&(t=j,l),\\
 V_s&=\mathcal H((s,j),(s,l)) &&(s=i,k).
 \end{aligned}
\]
Assume they are nonzero. Let $M=\mathcal H((i,j),(k,l))$. The two compositions
\[
  p:U_j\otimes V_k\longrightarrow M,\qquad
  q:V_i\otimes U_l\longrightarrow M
\]
are isomorphisms. Indeed in the presentation of Proposition~\ref{prop:twist} the first is the Künneth identification and the second differs from it by a graded switch and nonzero scalars. Let $\sigma$ be the Koszul flip. Form the degree-zero map
\begin{equation}\label{eq:R}
 \mathcal R=p^{-1}q\sigma:U_l\otimes V_i\longrightarrow U_j\otimes V_k .
\end{equation}
In the bases given by the twist presentation, for homogeneous cohomology arrows $x,y$ of auxiliary degrees $g_x,h_y$ it satisfies
\begin{equation}\label{eq:Rdiag}
            \mathcal R(x_l\otimes y_i)
                   =\chi(g_x,h_y)\,x_j\otimes y_k .
\end{equation}
In particular the ordinary cohomological sign has already been included in \eqref{eq:R}.

\begin{figure}[htb]
\centering
\begin{tikzpicture}[>=Stealth]
\begin{scope}
\node (a) at (0,0) {$(i,j)$};
\node (b) at (3.35,0) {$(k,j)$};
\node (c) at (0,1.96) {$(i,l)$};
\node (d) at (3.35,1.96) {$(k,l)$};
\draw[arrow,teal] (a)--node[below,black]{$U_j$}(b);
\draw[arrow,teal] (c)--node[above,black]{$U_l$}(d);
\draw[arrow,brick] (a)--node[left,black]{$V_i$}(c);
\draw[arrow,brick] (b)--node[right,black]{$V_k$}(d);
\draw[->,densely dashed,ink!75] (a)--node[below right,black]{$M$}(d);
\end{scope}
\begin{scope}[shift={(7.5,0.98)}]
\node[draw=ink!70,fill=teal!5,inner sep=5pt] (R) at (0,0){$\mathcal R$};
\draw[arrow,teal] (0,1.03)--(R.north);
\draw[arrow,teal] (R.south)--(0,-1.03);
\draw[arrow,brick] (-1.15,0)--(R.west);
\draw[arrow,brick] (R.east)--(1.15,0);
\node[above] at (0,1.03){$U_l$};
\node[below] at (0,-1.03){$U_j$};
\node[left] at (-1.15,0){$V_i$};
\node[right] at (1.15,0){$V_k$};
\end{scope}
\end{tikzpicture}
\caption{The two paths in a cohomology square and the map obtained by comparing their products. The arrows on the right record the inputs and outputs of \eqref{eq:R}.}
\label{fig:square}
\end{figure}
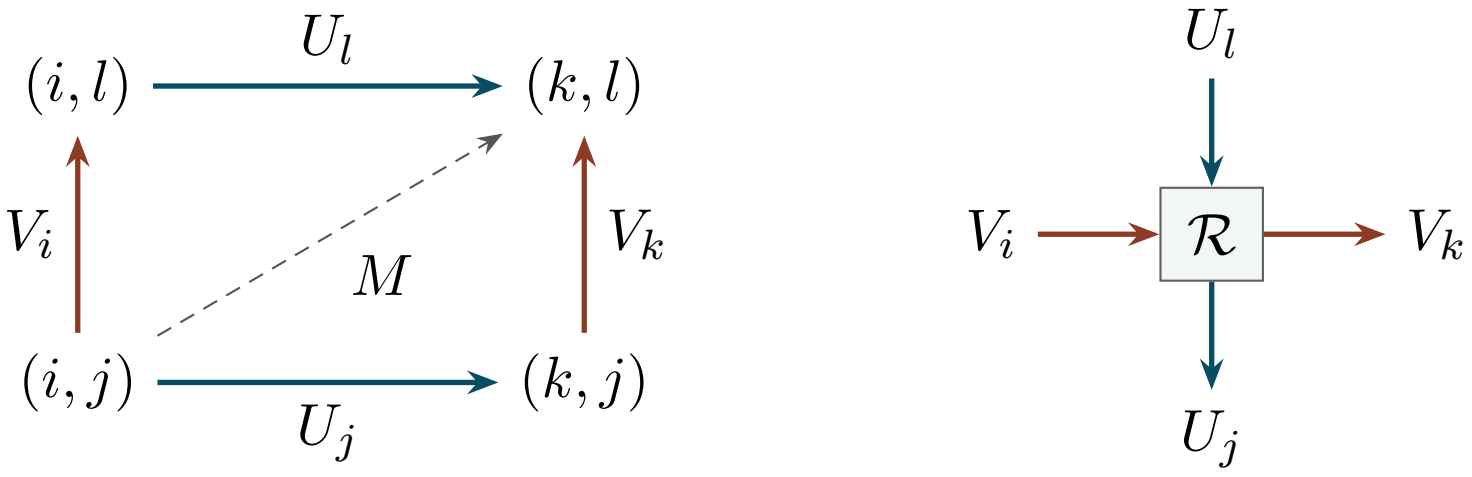

\subsection{Pairs of closed walks}\label{sec:walks}
Form a graph on the labels of each factor, with \emph{one} oriented edge for each nonzero strictly forward cohomology space, regardless of its dimension. Equivalently use the nonzero side spaces in a reference row and column. These graphs are obtained from the cohomology graphs of Section~\ref{sec:coho} by identifying parallel edges. We allow walks to traverse edges in either direction. A backward step uses the same forward Hom space.

Take two nonempty closed walks
\[
 z=(i_0,\ldots,i_r=i_0),\qquad
 w=(j_0,\ldots,j_s=j_0).
\]
Write $\epsilon_a,\delta_b\in\{1,-1\}$ for the directions of their successive steps relative to the forward edges. For the $a$th step of $z$ let $U_{a,j}$ be its forward space at level $j$. Define $V_{i,b}$ similarly. Set
\[
       E(z,w)=\bigotimes_{a=1}^r U_{a,j_0}\ \otimes\
                        \bigotimes_{b=1}^s V_{i_0,b}.
\]

We define an endomorphism $T(z,w)$ of $E(z,w)$. All tensor contractions in this definition are on the underlying vector spaces with ordinary permutations. For the pair of occurrences $(a,b)$ take the square \eqref{eq:R} in the forward order of its endpoints and use the tensor
\[
                     \mathcal R_{ab}^{\,\epsilon_a\delta_b}.
\]
Here exponent $-1$ means the inverse map. For fixed $a$, contract the $U$ indices of consecutive squares in the $b$ direction at $j_1,\ldots,j_{s-1}$. For fixed $b$, contract the $V$ indices in the $a$ direction at $i_1,\ldots,i_{r-1}$. We treat repeated occurrences separately. The contractions are well defined. Along the walk $w$ the $U$ index travels in direction $-\epsilon_a$, and along $z$ the $V$ index travels in direction $\delta_b$, as one sees from Figure~\ref{fig:square}. Thus each contracted pair consists of an output and an input in the same space. The uncontracted ends give one input and one output for each factor of $E(z,w)$. This simultaneous tensor contraction needs no ordering of the squares. When a basis is changed, each internal index is paired with its dual and the two changes cancel. The resulting endomorphism is conjugated by the induced change on $E(z,w)$. In particular its trace can be computed by contracting also the remaining pairs of input and output indices.

\begin{thm}[A finite test by squares]\label{thm:walk}
Choose a spanning forest in each of the two graphs with parallel edges identified. In each graph take the fundamental closed walk for every edge outside the forest and the walk along each forest edge and back. Then
\[
     \chi|_{G_0\times H_0}=1
       \quad\Longleftrightarrow\quad T(z,w)=\id_{E(z,w)}
                \quad\text{for every pair of listed walks}.
\]
If $\chi|_{G_0\times H_0}$ takes values in $\{\pm1\}$, the identity test can be replaced by
\begin{equation}\label{eq:trace}
                  \operatorname{tr} T(z,w)=\dim_\kk E(z,w).
\end{equation}
\end{thm}
\begin{proof}
Compute in the bases of \eqref{eq:Rdiag}. Each square preserves the basis labels on the two spaces. A choice of a homogeneous label $x_a$ on each occurrence of a horizontal edge and $y_b$ on each occurrence of a vertical edge therefore determines the entire summand in the contraction. The repeated visits of a walk to the same edge have independent labels. In particular $T(z,w)$ is diagonal with corresponding entry
\begin{align*}
  \prod_{a,b}\chi(g_{x_a},h_{y_b})^{\epsilon_a\delta_b}
    &=\chi\left(\sum_a\epsilon_a g_{x_a},
                      \sum_b\delta_b h_{y_b}\right).
\end{align*}
Both sums are cycle degrees. This proves necessity.

Choose one homogeneous basis arrow over each forest edge. These arrows form a spanning forest in the graph with one edge per homogeneous basis arrow. A fundamental cycle of this larger graph projects either to a fundamental walk in our list or to an edge traversed out and back. The latter possibility occurs when the extra arrow is parallel to a chosen forest arrow. All such label choices occur in the displayed formula. Their degrees generate $G_0$ and $H_0$, so sufficiency follows by bilinearity. For signs every entry is $1$ or $-1$, and the trace deficit is twice the number of negative entries. The field has characteristic zero.
\end{proof}

\begin{proof}[Proof of Theorem~\ref{main:recognition}]
In the normalized frames, Proposition~\ref{prop:twist} identifies the given category with $\catT^\alpha$. Theorem~\ref{thm:recognize} and Theorem~\ref{main:ts} give the three equivalences. Theorem~\ref{thm:walk} proves the last assertion.
\end{proof}

\subsection{Reduction to irreducible arrows}\label{sec:irreducible}
In applying the test one may discard arrows obtained by binary composition. We first give a graph observation which will also be useful for higher operations.

\begin{lem}\label{lem:pathreplace}
On a homogeneous cohomology graph of one factor, retain a subset of its edges and all its vertices. Suppose every omitted edge can be replaced by a forward path of retained edges with the same endpoints and the same total auxiliary degree. Then the subgroup of cycle degrees is unchanged.
\end{lem}
\begin{proof}
Choose one replacement for each omitted edge and extend linearly to integral chains, using a minus sign for backward traversal. The map preserves boundary and degree. It sends each cycle to a cycle of the same degree on the smaller graph. Inclusion gives the reverse containment.
\end{proof}

For a directed graded category $\mathcal U$ with scalar endomorphisms let $I_{\mathcal U}$ be the ideal of all strictly forward arrows. Its $d$th power is the span of composites of $d$ such arrows. We call $I_{\mathcal U}/I_{\mathcal U}^2$ the space of irreducible arrows. Here all categories used to take these powers are cohomology categories with their associative binary compositions.

\begin{prop}\label{prop:irr}
Theorem~\ref{thm:walk} remains valid if each side of a square is taken in $I_{\mathcal H}/I_{\mathcal H}^2$ and the common target in $I_{\mathcal H}^2/I_{\mathcal H}^3$, using the walks for the resulting nonzero side spaces. In particular, if the multigraph with one edge for each basis vector of the irreducible arrows in either factor is a forest, then the period test holds.
\end{prop}
\begin{proof}
Put $\mathcal U=H^*(\catA)$ and $\mathcal V=H^*(\catB)$. Work in normalized coordinates. A factorization of a pure arrow stays in its slice by directedness. For the mixed endpoints of Figure~\ref{fig:square}, the whole space $M$ is in $I_{\mathcal H}^2$. Under $p$ the inverse image of $I_{\mathcal H}^3$ at those endpoints is
\[
  I_{\mathcal U}^2(i,k)\otimes\mathcal V(j,l)
  \;+\; \mathcal U(i,k)\otimes I_{\mathcal V}^2(j,l).
\]
Indeed, among three strictly forward steps at least one coordinate moves twice. On homogeneous simple inputs a twisted composition is the ordinary one times a nonzero scalar. Conversely, a decomposable side followed or preceded by a step in the other direction is a sum of triple products. The reversed product gives the same description with the factors exchanged. The two induced compositions are thus isomorphisms, and their ratio is again \eqref{eq:Rdiag} on homogeneous quotient bases.

In each factor choose homogeneous representatives of a basis of $I/I^2$ and complete them by a homogeneous basis of $I^2$. An arrow in this last basis is a sum of homogeneous binary products of its degree, after projection to that degree. Choose a nonzero term. Each input has smaller endpoint difference than the output. Expanding in homogeneous basis vectors and inducting on that difference gives a path of representatives with the required degree. This replacement records only endpoints and degrees. It makes no assertion that a chosen path evaluates to the omitted basis vector. Lemma~\ref{lem:pathreplace} and the proof of Theorem~\ref{thm:walk} now apply.
\end{proof}

\subsection{A sufficient condition using a module}
One can sometimes avoid inverting the composition maps. Return to the cohomology graphs with all basis arrows, using the homogeneous presentation of \eqref{eq:Rdiag}. Let $z=\sum_x z_x x$ and $w=\sum_y w_y y$ be closed walks in these graphs, with signed multiplicities. Write $g(z)=\sum_x z_xg_x$ and $h(w)=\sum_y w_yh_y$.

\begin{prop}\label{prop:det}
Suppose a graded covariant module over $\mathcal H$ has finite positive total dimension $d$ at each vertex of the product of the two walks. Assume all copies of the indicated arrows there act by homogeneous isomorphisms of the underlying spaces. Then $\chi(g(z),h(w))^d=1$.
\end{prop}
\begin{proof}
Choose bases and let $A_{x,j},B_{i,y}$ be ordinary determinants of the actions of $x_j,y_i$. For $x:i\to k$ and $y:j\to l$ we have
\[
        \big((-1)^{|x||y|}\chi(g_x,h_y)\big)^d
                     =\frac{A_{x,l}B_{i,y}}{A_{x,j}B_{k,y}} .
\]
Raise each equality to $z_xw_y$ and multiply. All determinants cancel since the two chains have zero boundary. Traversing either walk, using inverses for backward steps, gives an invertible homogeneous map of a nonzero finite-dimensional $\Z$-graded space to itself. Its degree must be zero. Thus $\sum_xz_x|x|=\sum_yw_y|y|=0$, which removes the Koszul contribution.
\end{proof}

For sign coefficients an odd dimension suffices for each pair of generating walks. Different pairs may use different modules. For arbitrary scalars it suffices to have dimensions of greatest common divisor one for each pair. In a geometric application one may try the module $\Hom^*(P,L_{ij})$ with action by postcomposition. Its required invertibility is an additional condition.

\section{The obstruction in the derived category}\label{sec:derived}

Theorem~\ref{main:recognition} uses the given objects. Passing to $D^\pi$ allows us to replace them by any collection of split-generators. We show that this freedom does not always remove the obstruction. Equivalences in this section are $\kk$-linear triangulated equivalences.

\subsection{The two Kronecker factors}
Let $K_m$ have two objects $0,1$, scalar endomorphisms and $m$ independent degree-zero arrows $0\to1$. All differentials and all reduced compositions are zero. Consider two copies of $K_2$, with arrows $e_1,e_2$ and $f_1,f_2$. On the four objects $(i,j)$ write $e_{r,j}$ for a horizontal copy and $f_{i,s}$ for a vertical copy. We write compositions in travel order. Let $T_\rho$ be the algebra of this quiver with relations
\begin{equation}\label{eq:ksquare}
       f_{0,s}e_{r,1}=\rho_{rs}\,e_{r,0}f_{1,s},
        \qquad r,s=1,2,\qquad \rho_{rs}\in\kk^\times .
\end{equation}
There are no paths of length three. The four horizontal-then-vertical paths form a basis from $(0,0)$ to $(1,1)$. In particular the relations produce an associative algebra for every choice of the four scalars.

These are examples of the polygon construction itself. Place two points in each factor with the horizontal slope smaller than the vertical slope. There is just one parallelogram, with a matrix coefficient on the four basis pairs. The finite differentials vanish, and the replacement across this parallelogram exhausts the region, so no composite of two such finite inputs occurs. The Maurer--Cartan equation holds for every $\rho$. The resulting directed algebra is \eqref{eq:ksquare}.

\begin{thm}\label{thm:counter}
Put $q=\rho_{11}\rho_{22}/(\rho_{12}\rho_{21})$. Then
\[
 \dim_\kk\operatorname{HH}^1(T_\rho)=
      \begin{cases}6&q=1,\\2&q\ne1.\end{cases}
\]
Consequently
\[
       D^\pi(T_\rho)\simeq D^\pi(K_2\otimes K_2)
                       \quad\Longleftrightarrow\quad q=1.
\]
No condition on the images of the four objects is imposed.
\end{thm}
\begin{proof}
Rescaling the copies of the arrows multiplies the matrix $(\rho_{rs})$ by row and column factors. We may arrange that its first row and first column consist of ones, leaving $\rho_{22}=q$. If $q=1$ the algebra is the ordinary tensor product.

For the dimension assertion we use derivations modulo inner derivations. We can take derivations vanishing on the four vertex idempotents, since their span is a separable subalgebra. Equivalently, for any derivation $\delta$ and primitive vertex idempotents $p$, subtract the commutator with $\sum_p\delta(p)p$. Such a normalized derivation preserves endpoints. Write
\[
 \delta(e_{r,j})=\sum_t a^j_{tr}e_{t,j},\qquad
 \delta(f_{i,s})=\sum_u b^i_{us}f_{i,u}.
\]
The mixed basis paths are products of these arrows, so there are no further choices. Applying $\delta$ to \eqref{eq:ksquare} and comparing the coefficients of the four normal paths gives
\begin{align}
 \rho_{ts}a^1_{tr}&=\rho_{rs}a^0_{tr} &&(t\ne r),\label{eq:offA}\\
 \rho_{ru}b^0_{us}&=\rho_{rs}b^1_{us} &&(u\ne s),\label{eq:offB}\\
 a^1_{rr}-a^0_{rr}&=b^1_{ss}-b^0_{ss} &&(\text{all }r,s).\label{eq:diag}
\end{align}
The diagonal solutions have dimension five. They are determined by four initial diagonal entries and a common difference. For the off-diagonal entries the normalized first row and column identify the two copies. The equation at the other row or column multiplies each of the four remaining parameters by $q-1$ and sets it equal to zero. Conversely these equations suffice, since they preserve all defining relations.

A normalized inner derivation is induced by an element commuting with every vertex idempotent. Such an element is a linear combination of the vertices. The graph is connected, so the space of these derivations has dimension $4-1=3$. The two dimensions are thus $5+4-3=6$ and $5-3=2$.

These finite-dimensional directed algebras have finite global dimension, by resolving simples successively in the object order. Their perfect categories are their bounded derived categories of finite-dimensional modules. A triangulated equivalence would give a tilting equivalence by Rickard's theorem \cite{Ric}, and therefore equal Hochschild cohomology by derived invariance \cite{Ke}. This proves the necessity.
\end{proof}

\subsection{A sign and its detection}\label{sec:signexample}
For the matrix
\begin{equation}\label{eq:signmat}
                  \rho=\begin{pmatrix}1&1\\1&-1\end{pmatrix}
\end{equation}
the fundamental cycles in the two basis graphs are $e_2-e_1$ and $f_2-f_1$. Their period is $-1$. In the test of Theorem~\ref{thm:walk} each graph with parallel edges identified has only one edge. The walk in each graph traverses that edge and returns. The sixteen diagonal entries of $T(z,w)$ are
\[
           \frac{\rho_{rs}\rho_{tu}}{\rho_{ru}\rho_{ts}},
                        \qquad r,s,t,u\in\{1,2\}.
\]
Exactly four are negative, namely those with $r\ne t$ and $s\ne u$. The trace is eight, whereas the ordinary tensor product gives sixteen. This calculation explains the need for the return walks in Theorem~\ref{thm:walk}.

\begin{ex}\label{ex:hidden}
For comparison take three objects in the first factor, arrows $a:0\to1$, $b:1\to2$ of degree zero and the two-term complex $u\mapsto v$ in degrees zero and one from $0$ to $2$. All reduced products of arity at least two vanish. Use a concave presentation. The differential imposes the relation $u-v=0$, so $G=\Z$ is generated by $a+b-u$. The cohomology graph is a tree and $G_0=0$. Take $K_2$ as second factor. The character taking the pair of generators to $-1$ cannot be removed by diagonal rescaling of elementary arrows. Theorem~\ref{main:recognition} nevertheless gives an object-preserving $\Ainf$-isomorphism to the ordinary product.

We can also see the direction of the rescaling in \eqref{eq:c} using a scalar of infinite order. Take the same three-object category for both factors, using two independently chosen generic concave configurations. In each factor choose the elementary tree $\{a,u\}$ and identify $[a+b-u]$ with $1\in\Z$. The arrow $b$ has auxiliary degree one and cohomological degree zero. The cohomology tree $\{a,b\}$ rooted at $0$ gives
\[
              a_1=b_1=0,\qquad a_2=b_2=1
\]
in the notation of Section~\ref{sec:coho}. Here $G_0=H_0=0$. Let $\chi(g,h)=2^{gh}$. For the arrows
\[
 (1,1)\xrightarrow{x=1_1\otimes b}(1,2)
        \xrightarrow{y=b\otimes1_2}(2,2)
\]
the ordinary cohomology product is $b\otimes b$, whereas $m_2^\alpha(x,y)=2(b\otimes b)$. Formula~\eqref{eq:c} gives $c(x)=1$, $c(y)=2$ and $c(xy)=1$. Hence $c(xy)m_2^\alpha(x,y)=m_2(c(x)x,c(y)y)$, as required for the map from the twisted product to the ordinary one.
\end{ex}

\subsection{Two nonformal factors}
We give a second example in which the two factors have essential higher multiplications. An explicit dg presentation will let us use ordinary Hochschild cohomology again.

Let $\mathcal E$ be the minimal directed category with five objects and the following strictly forward basis arrows
\[
   0\xrightarrow{\ e_1,e_2\ }1\xrightarrow{\ a\ }2
    \xrightarrow{\ b\ }3\xrightarrow{\ c\ }4,\qquad u:1\longrightarrow4.
\]
All arrows have degree zero except $|u|=-1$. The only nonzero reduced multiplication is $m_3(a,b,c)=u$. This category is nonformal by the arity-three argument of Section~\ref{sec:twohigher}. Give $e_2$ auxiliary degree one and every other arrow auxiliary degree zero. In the concave presentation the polygon relation kills the cycle $a+b+c-u$, leaving the generator $e_2-e_1$.

\begin{prop}\label{prop:nonformal}
Use $\mathcal E$ for both factors and take $\chi(g,h)=q^{gh}$ for any $q\in\kk^\times$ with $q\ne1$. The resulting diagonal polygon product and the ordinary product have inequivalent split-closed derived categories.
\end{prop}
\begin{proof}
\emph{A dg model.}
Let $\mathcal D$ have the same objects and strictly forward basis
\[
      e_1,e_2,a,b,c,\quad z:1\to3,\quad ab:1\to3,\quad zc:1\to4 .
\]
Here $|z|=|zc|=-1$, all other arrows have degree zero, and the only nonzero reduced products are $a\cdot b=ab$ and $z\cdot c=zc$. Put $dz=ab$ with all other differentials zero. This is a dg category since $(ab)c=0$. Give only $e_2$ nonzero auxiliary degree, as above. The linear map fixing the common arrows and taking $u$ to $zc$ extends to an $\Ainf$ quasi-isomorphism $\mathcal E\to\mathcal D$. Its sole additional reduced bar component is
\[
                            F_2(sa,sb)=-sz .
\]
Indeed the differential of this component cancels $s(ab)$ in arity two. In arity three $b_2(-sz,sc)=s(zc)$ by \eqref{eq:susp}. All other nonlinear reduced identities vanish by the list of products.

The isomorphism of Theorem~\ref{main:ts} can be chosen homogeneous in the auxiliary degrees. Both bar differentials preserve these degrees and the contractions in Theorem~\ref{thm:rigid} can be chosen separately in each degree. Tensoring the preceding functors by \cite[Section~4.3]{LM} likewise preserves the degrees. Their linear terms tensor over the field, so the resulting functor is a quasi-isomorphism. By Proposition~\ref{prop:twist} and \eqref{eq:twist}, we may therefore work with the dg product $\mathcal D\otimes\mathcal D$ and its $\alpha$-twist. The associahedral product of dg categories is the dg tensor product, since any positive-dimensional tree has a vertex of arity greater than two.

\emph{Tilting objects.}
Write $X_i$ for the representables of $\mathcal D$ and $Y=\operatorname{Cone}(b:X_2\to X_3)$. Consider the five summands of
\[
          P=X_0[1]\oplus X_1[1]\oplus X_3\oplus Y\oplus X_4 .
\]
The cone triangle recovers $X_2$. Before shifting $X_0,X_1$ the nonzero off-diagonal spaces involving $Y$ among these objects are
\[
 \Hom^*(X_1,Y)=\kk[1],\quad
 \Hom^*(X_3,Y)=\kk,\quad \Hom^*(Y,X_4)=\kk .
\]
The first space is in degree $-1$ since $\Hom^*(X_1,X_3)=0$ and $\Hom^*(X_1,X_2)$ lies in degree zero. Also $\Hom^*(Y,X_3)=0$ since precomposition with $b$ identifies $\Hom^*(X_3,X_3)$ with $\Hom^*(X_2,X_3)$. The triangle gives $\Hom^*(Y,X_2)=\kk[-1]$ and $\Hom^*(Y,Y)=\kk$. The other assertions follow from the list of morphisms. After the shifts all Hom spaces between summands of $P$ are concentrated in degree zero.

Put $B'=\operatorname{End}^0(P)$. Its quiver in travel order is
\[
 R\xrightarrow{\ e_1,e_2\ } S\xrightarrow{\ x\ } V
                 \xleftarrow{\ y\ } U,\qquad V\xrightarrow{\ t\ } W,
 \qquad e_1x=e_2x=0,
\]
where $R,S,U,V,W$ are the five summands in the displayed order. Indeed $x$ is represented in $X_2[1]\oplus X_3$ by $(a,\pm z)$, with the sign determined by the cone differential, $y$ is the inclusion and $t=(0,c)$. Hence $xt$ and $yt$ are represented by $\pm zc$ and $c$ and span the remaining spaces. Only $e_2$ has nonzero auxiliary degree.

In either dg product form the exterior pairs of these summands, using total complexes of the cones. All cone differentials have auxiliary degree zero. Thus the Hom complex between two exterior pairs is the tensor product of the corresponding Hom complexes with the usual sign for totalization. This follows entry by entry since any product involving a cone differential has multiplier one. Künneth gives concentration in degree zero, and the induced compositions carry exactly the multiplier $\alpha$ in the twisted case. Applying the cone triangle in each variable recovers every pair of original representables. The two sums of exterior pairs are therefore tilting objects with endomorphism algebras
\[
                           B'\otimes B',\qquad (B'\otimes B')^\alpha .
\]
By dg Morita theory \cite[Theorem~3.8(b)]{DG}, a tilting object identifies the perfect category with that of its ordinary endomorphism algebra. Indeed its dg endomorphism algebra is quasi-isomorphic to its degree-zero cohomology via the nonpositive good truncation.

It is therefore enough to compare two ordinary endomorphism algebras. This reduction allows us to use Rickard's theorem without assuming in advance that a triangulated equivalence lifts to the given enhancements.

\emph{Derivations.}
Normalize at the vertex idempotents as in Theorem~\ref{thm:counter}. Each algebra is presented by the relations in the pure copies and the crossing squares of the generators. Indeed moving vertical arrows to the right spans the normal tensors of basis paths, which are independent in the tensor model. A derivation is therefore determined by its values on the pure generators. The only possible off-diagonal coefficients mix $e_1,e_2$. In the twist their four-vertex square has crossing matrix $\left(\begin{smallmatrix}1&1\\1&q\end{smallmatrix}\right)$. Restriction kills all such coefficients by \eqref{eq:offA} and \eqref{eq:offB}. Along every other arrow of the opposite factor the square has coefficient one, so it identifies the off-diagonal coefficients at its ends. Connectivity propagates the vanishing to every copy. In the ordinary product there are exactly four independent off-diagonal parameters. They are constant across copies, and arbitrary off-diagonal maps on $\langle e_1,e_2\rangle$ extend in each factor because $e_1x=e_2x=0$.

For either algebra the diagonal solutions have dimension $26$. The five arrow scalings on each of two reference slices extend constantly. Subtract these extensions. The remaining scalings vanish on both reference slices and satisfy the additive square equations \eqref{eq:diag}. They are differences of a vertex function vanishing on those slices. Indeed, define the function in each column by integrating the vertical scalings from the reference row along a fixed spanning tree. The square equations give the correct horizontal differences by telescoping. For any vertical arrow the discrepancy is then constant across columns and zero on the reference column. Conversely such functions give solutions, with $4\cdot4$ free values. Thus there are $5+5+16$ diagonal parameters.

Normalized inner derivations have dimension $25-1=24$ by connectivity. The two dimensions of $\operatorname{HH}^1$ are therefore six and two. Both algebras are directed in a linear extension of the product order. Derived invariance as in Theorem~\ref{thm:counter} finishes the proof.
\end{proof}

The two derived obstructions concern solutions of the algebraic Maurer--Cartan equation. In particular they do not supply potentials whose geometric counts realize \eqref{eq:signmat}.

\subsection{A nontrivial sign invisible on cohomology}\label{sec:mobius}
We give an example in which the distinction between $G_0/2G_0$ and its image in $G/2G$ is needed. The two factors will again be nonformal.

Let $X$ be a finite simplicial triangulation of a Möbius band and $Y$ its boundary subcomplex. Use the nonempty faces as objects, ordered by any linear extension of inclusion. Put
\[
 D=\kk\,1\oplus\kk\,\epsilon,\qquad
        |\epsilon|=-1,\quad d\epsilon=1,\quad\epsilon^2=0 .
\]
This unital dg algebra is contractible as a complex. Endomorphisms in our category are $\kk$. For strict inclusions set
\[
 \Hom(\sigma,\tau)=
       \begin{cases}\kk&\tau\in Y,\\ D&\tau\notin Y.\end{cases}
\]
All other forward spaces are zero. Along $\sigma<\tau<\upsilon$ multiply in the algebra attached to $\upsilon$, using $\kk\to D$ if necessary. Since $Y$ is closed under taking faces, no map from $D$ to $\kk$ is required. Functoriality of these inclusions and the Leibniz rule give a dg category.

Use its concave presentation and the indicated bases. A differential disk identifies the edges labelled $\epsilon$ and $1$ for each nonboundary target. The products of two $1$-labels impose the triangle relation for every three-element chain. All other nonzero products impose the same relations after those identifications. The resulting presentation of $H_1$ is precisely that of the order complex of nonempty faces, the barycentric subdivision of $X$. Hence $G=\Z$. On cohomology only the strict inclusions of boundary faces survive. Up to isolated vertices the cohomology graph is the subdivision of the boundary circle. The cycle-degree map is the inclusion on first homology, since the tree corrections telescope. The boundary covers the central circle twice under retraction of the band. Thus
\[
                      G_0=2\Z\ \subset\ G=\Z .
\]

To make the first factor nonformal, choose a boundary vertex as a source and add a new branch of three successive arrows and its ternary chord as in Section~\ref{sec:twohigher}. There are no mixed composable lists between the two branches, since they meet only at the source. In the elementary graph the branch adds one cycle filled by its ternary coefficient. Its cohomology cycle has zero auxiliary degree. Thus $G$ and $G_0$ are unchanged. The ternary product survives in a minimal model by restriction to the branch.

Take $\mathcal E$ of Proposition~\ref{prop:nonformal} as the second factor. Then $H_0=H=\Z$. The character $\chi(g,h)=(-1)^{gh}$ is nontrivial on $G\times H$ and trivial on $G_0\times H_0$. In the system of Proposition~\ref{prop:twist} the crossing signs cannot all be removed by elementary rescalings. Nevertheless Theorem~\ref{main:recognition} gives the ordinary tensor product up to labelled $\Ainf$-isomorphism. This example already agrees with the ordinary product before passage to $D^\pi$.

\section{A conditional Thom--Sebastiani theorem for Lefschetz fibrations}\label{sec:ako}

\subsection{Compatibility on the reference slices}
Let $(X_1,W_1)$ and $(X_2,W_2)$ be as in Theorem~\ref{main:ako}. The directed categories $\mathcal F_1,\mathcal F_2,\mathcal F$ are taken for fixed distinguished paths, with the chosen gradings. The sum has object labels $(i,j)$. In a polygonal realization we use the fully marked conventions of Section~\ref{sec:model}, including the differentials of the elementary complexes. Compare \cite[Conjecture~14.10 and Remarks~14.11]{KKS}.

A model of the sum supplies a Maurer--Cartan element $\beta$. To apply Theorem~\ref{main:recognition}, we first extract the two reference categories from this model. Write $I$ and $J$ for connected components of the horizontal and vertical elementary graphs of $\beta$, respectively. Isolated vertices are allowed. The notation $\mathcal F_1|_I$ denotes the full subcategory on the indicated labels.

\begin{defn}\label{def:slices}
The reference slices of $R_{C,\beta}$ are \emph{compatible} with the factors if the following hold.
\begin{enumerate}[label=\textup{(\roman*)}]
\item The cohomology of $\mathcal F_1$ between different $I$-components vanishes in both directions. The analogous condition holds for $\mathcal F_2$ and the $J$-components.
\item For each $I\times J$ there exist $j_*\in J$ and $i_*\in I$ such that the row on $I\times\{j_*\}$ admits a labelled comparison with $\mathcal F_1|_I$ and the column on $\{i_*\}\times J$ admits one with $\mathcal F_2|_J$.
\end{enumerate}
\end{defn}

For example, suppose the factors have labelled polygon models with the prescribed edge complexes, and the critical configurations and phases are compatible with these labels. Suppose also that on each reference slice the actual amplitude of $\beta$ is Maurer--Cartan homotopic to the corresponding factor amplitude on that component. Then Definition~\ref{def:slices} follows from directedness of supported paths and Corollary~\ref{cor:gauge}. Definition~\ref{def:slices} also allows a comparison given directly by $\Ainf$-functors.

\subsection{Proof of Theorem~\ref{main:ako}}
\begin{proof}
Fix a block $I\times J$. By Lemma~\ref{lem:local} and the one-factor curvature test of Section~\ref{sec:mc}, the two reference slices are deformations by actual Maurer--Cartan elements, say $\xi$ and $\eta$. Write $\catA_*$ and $\catB_*$ for these directed categories. We use the elementary complexes and the nonzero decorated entries of these particular slices to form $G,H,G_0,H_0$. This order of construction matters. An arbitrary labelled comparison need not identify two filled graphs.

Construct the ordinary element $\Gamma_*=\xi\boxplus\eta$ on the block by Theorem~\ref{main:mc}. One may keep the ambient configurations and set to zero the elementary spaces outside $I$ and $J$ in the two factors. Every supported path with endpoints in the block stays there. Marks at the remaining labels are retained with their full markings, so this procedure does not change the incidences. Theorem~\ref{main:recognition} and assumption \textup{(3)} give an object-preserving isomorphism
\[
           R_{C,\beta}\big|_{I\times J}
                  \simeq \catA_*\tens\catB_* .
\]
In particular this step requires no computation of higher geometric compositions after the model in \textup{(1)} has been provided.

By \textup{(2)} we may replace the two categories on the right by $\mathcal F_1|_I$ and $\mathcal F_2|_J$ up to labelled comparison. We spell out the unital convention in this step. First pass to strictly unital minimal models over the object idempotents \cite[Sections~3.3 and~3.5]{KIntro}. A labelled comparison gives an isomorphism on minimal models. Indeed the induced functor between the minimal models of each adjacent pair has invertible linear term and is invertible by the bar length filtration. The minimal models are directed with scalar endomorphisms because their cohomology is. The tensor of the functors of \cite[Section~4.3]{LM} has linear term the tensor of the linear terms, which preserves quasi-isomorphisms over $\kk$. On each comparison between directed models, restrict this tensor functor to strictly forward strings and extend by strict units. All intermediate substrings of a strictly forward string remain strictly forward, so the reduced equations are preserved. This gives the required strictly unital zigzag, including the maps between the factors and their minimal models. The inclusions of the disjoint unions of the factor restrictions into $\mathcal F_1$ and $\mathcal F_2$ are labelled quasi-isomorphisms by Definition~\ref{def:slices}\textup{(i)}. The model of the sum is the disjoint union of its blocks. Putting the comparisons together gives a labelled comparison
\[
              \mathcal L \simeq \mathcal F_1\tens\mathcal F_2,
\]
where $\mathcal L$ denotes the full enhanced subcategory of the $L_{ij}$. This already proves the assertion for the original collection of vanishing cycles by the Yoneda embedding.

Finally the morphism complexes between finite twisted complexes have the finite filtrations induced by their triangular presentations. On the associated graded, a comparison acts by its linear terms on the underlying Hom complexes. It follows that a labelled comparison induces a fully faithful functor on homotopy categories of twisted complexes, and hence on their idempotent completions. Its image contains the labelled generators and is closed under shifts, cones and summands. This gives equivalences along the zigzag. The same argument applied to the inclusion of the full subcategory $\mathcal L$ into perfect modules over $\mathcal F$ gives
\[
         D^\pi(\mathcal F)\simeq D^\pi(\mathcal L)
                    \simeq D^\pi(\mathcal F_1\tens\mathcal F_2),
\]
using the split-generation hypothesis for essential surjectivity of the first comparison.
\end{proof}

\subsection{Ways to verify the last hypothesis}
The next consequences all retain assumptions \textup{(1)} and \textup{(2)} of Theorem~\ref{main:ako}.

\begin{cor}\label{cor:ways}
It suffices that on each pair of components any one of the following conditions hold.
\begin{enumerate}[label=\textup{(\roman*)}]
\item One reference complex $K_A$ or $K_B$ has zero integral first homology.
\item The full period pairing takes values in $\{\pm1\}$ and the image of $G_0$ in $G/2G$ or of $H_0$ in $H/2H$ vanishes. In particular it suffices in this sign case that $H_1(K_A;\mathbb F_2)=0$ or $H_1(K_B;\mathbb F_2)=0$.
\item The square operators $T(z,w)$ computed on $H^*\mathcal L$ are identities for the walks of Theorem~\ref{thm:walk}. The test may use the quotients in Proposition~\ref{prop:irr}. If the restricted periods are signs one can use \eqref{eq:trace}.
\item The restricted periods are signs and for each pair of generating walks there is an odd-dimensional module as in Proposition~\ref{prop:det}, with the degree labels taken from the reference slices.
\end{enumerate}
\end{cor}
\begin{proof}
The first condition kills one argument of the bicharacter. The second follows from Corollary~\ref{cor:sharp}. A labelled comparison transports each square by graded isomorphisms of the side and target spaces. The contractions of Section~\ref{sec:walks} are therefore conjugated by the isomorphism on the uncontracted ends. This proves \textup{(iii)} by Theorem~\ref{thm:walk} and Proposition~\ref{prop:irr}. In \textup{(iv)} a sign whose odd power is one is one. Apply bilinearity to the generating pairs.
\end{proof}

In particular, a labelled isomorphism of graded categories $H^*\mathcal L\cong H^*\mathcal F_1\otimes H^*\mathcal F_2$ suffices. An isomorphism of graded morphism spaces alone leaves the example of Theorem~\ref{thm:counter} possible.

\subsection{A criterion using the first nonzero product}\label{sec:firstproduct}
The filled graphs use the chosen elementary presentation. We give a sufficient condition which can be read from the labelled minimal category of just one factor. It allows arbitrary acyclic summands in the reference model.

Let $\mathcal M$ be a minimal directed category with scalar endomorphisms and let $I$ be its strictly forward part. Fix $r\geq2$. Suppose that on reduced inputs
\[
                 m_2=\cdots=m_{r-1}=0
\]
with an empty list of equations if $r=2$. For each pair of objects put
\begin{equation}\label{eq:Qr}
    Q_r(i,k)=I(i,k)\Big/
       \sum_{i=i_0<\cdots<i_r=k}
        \im\left(m_r:\bigotimes_{\nu=1}^r I(i_{\nu-1},i_\nu)
                          \longrightarrow I(i,k)\right).
\end{equation}
Let $\mathcal G_r$ be the multigraph with $\dim_\kk Q_r(i,k)$ edges between $i$ and $k$, counted in total degree. A pair of parallel edges is a cycle of length two.

\begin{prop}\label{prop:firstforest}
The vanishing hypothesis and, under it, the graph $\mathcal G_r$ are invariants of the labelled quasi-isomorphism type. If $\mathcal G_r$ is a forest, then the subgroup of cohomology cycle degrees is zero in every labelled polygon realization of $\mathcal M$.
\end{prop}
\begin{proof}
Labelled quasi-isomorphic categories have isomorphic minimal models over the field. We use minimal models relative to the object idempotents, as in \cite[Sections~3.3 and~3.5]{KIntro}. To see the invariance directly on minimal models, compare two of them by an $\Ainf$-isomorphism $F$. In arity two the linear term intertwines the products. Proceeding by increasing arity up to $r$, the only surviving terms in arity $s$ when the lower products vanish give
\[
                   F_1 m_s=m'_s(F_1,\ldots,F_1).
\]
This proves the lower vanishings on the second model and identifies the images in \eqref{eq:Qr} for $s=r$.

Now choose the actual reference realization and take its minimal model using the splitting in Section~\ref{sec:coho}. Its operations preserve auxiliary degree. Choose homogeneous lifts of bases of the quotients \eqref{eq:Qr} and complete them by homogeneous bases of the indicated images. A basis arrow of an image can be expanded in values of $m_r$ on homogeneous basis inputs. Project to its auxiliary degree and choose a nonzero term. Those inputs give a path between the same endpoints and their total degree in the auxiliary group equals the degree of the output. Each input has strictly smaller endpoint difference. Repetition replaces every omitted arrow by a path of the chosen lifts. Lemma~\ref{lem:pathreplace} implies that the subgroup of cycle degrees is generated by cycles of $\mathcal G_r$. A forest has none.
\end{proof}

\begin{cor}\label{cor:firstforest}
Under \textup{(1)} and \textup{(2)} of Theorem~\ref{main:ako}, its conclusion holds if on each pair of components one of the two labelled factor categories admits a minimal model as in Proposition~\ref{prop:firstforest} with $\mathcal G_r$ a forest. The other factor can have arbitrary higher products.
\end{cor}
\begin{proof}
The reference comparison in \textup{(2)} lets us apply Proposition~\ref{prop:firstforest} to the reference row or column itself. Thus $G_0=0$ or $H_0=0$ and \textup{(3)} follows.
\end{proof}

For $r=2$ this recovers the forest assertion of Proposition~\ref{prop:irr}. For $r>2$ the ordinary binary composition may vanish identically. In this case the relations supplied by the higher product alone can force the period test.

\subsection{Nonformal special cases}\label{sec:chords}
On the ordered objects $0,\ldots,N$ take arrows $x_i:i-1\to i$ of degree zero. Choose a nonempty set $\mathcal I$ of intervals $[s,t]$ with $r=t-s\geq3$. Add one arrow $u_{st}:s\to t$ of degree $2-r$ for each chosen interval. All displayed arrows span one-dimensional spaces, and there are no other strictly forward arrows. Prescribe
\begin{equation}\label{eq:chords}
       m_{t-s}(x_{s+1},\ldots,x_t)=\lambda_{st}u_{st},
          \qquad \lambda_{st}\in\kk^\times ,
\end{equation}
with zero differential and no other reduced products. Any composite of two displayed operations is zero since no chord occurs as an input. This proves the reduced $\Ainf$-identities. On a shortest chosen interval the first nonzero reduced multiplication cannot be annihilated by an isomorphism of minimal models, by the arity identity in Proposition~\ref{prop:firstforest}. The category is therefore nonformal.

\begin{cor}[Chains with higher products]\label{cor:chord}
Assume \textup{(1)} and \textup{(2)} of Theorem~\ref{main:ako}. Suppose one factor admits the labelled minimal model \eqref{eq:chords} and no chosen interval properly contains another. Then
\[
                D^\pi\FS^\to(W_1\boxplus W_2)
                   \simeq D^\pi(\mathcal F_1\tens\mathcal F_2).
\]
There is no additional test on the crossing scalars. In particular this applies to two such nonformal factors.
\end{cor}
\begin{proof}
Suppose the first factor has this model. Its chain connects all its objects, so Definition~\ref{def:slices} places them in one elementary component. When all intervals have length $r$, the images in \eqref{eq:Qr} span exactly the chords. The remaining graph is the line, so Corollary~\ref{cor:firstforest} applies.

For unequal lengths compare \eqref{eq:chords} with a homogeneous minimal model of the actual reference row by a labelled $\Ainf$-isomorphism $F$. Each forward Hom space is zero or one-dimensional. Thus the images of all the displayed arrows under $F_1$ are auxiliary homogeneous. For a fixed interval $[s,t]$, each proper consecutive block of its inputs of length between two and $t-s-1$ has zero Hom space between its endpoints, by non-containment. Every higher functor component or inner product on such a block is zero. Minimality eliminates the unary terms. The functor equation reduces to
\[
   m'_{t-s}(F_1x_{s+1},\ldots,F_1x_t)
                =\lambda_{st} F_1u_{st}\ne0 .
\]
Writing $g$ for the auxiliary degrees in the target, this implies
\[
                      g(F_1u_{st})=\sum_{i=s+1}^t g(F_1x_i).
\]
The chain arrows form a spanning tree of the full cohomology graph. The displayed relations say exactly that each fundamental cycle has degree zero. This proves $G_0=0$ in every compatible reference row.
\end{proof}

\begin{ex}\label{ex:bothnonformal}
For the two factors in Section~\ref{sec:twohigher} the cycle $a_1+a_2+a_3-u$ in the cohomology graph is killed by the degree relation of the ternary product, and similarly for $b_1+b_2+b_3-v$. Both binary products on strictly forward inputs vanish in the factors. In the canonical polygon product the mixed operation is nevertheless
\[
           m_4(a_1b_1,a_2,a_3b_2,b_3)=\lambda\mu\,u\otimes v\ne0 .
\]
More generally two single intervals of lengths $p,q\geq3$ give the nonzero operation of arity $p+q-2$ in \eqref{eq:single}. Intervals may also overlap. For example $[0,3]$ and $[2,6]$ in one factor give an $m_3$ and an $m_4$ to which the second part of the proof applies.
\end{ex}

We explain the role of the condition on intervals. In the concave presentation with exactly the coefficients \eqref{eq:chords}, every chord contributes the boundary of a two-cell, so $G_0=G=0$ even for nested intervals. A change of minimal model can remove some of these coefficients.

\begin{prop}\label{prop:intervals}
Let $d$ be the number of intervals in $\mathcal I$ which properly contain another member of $\mathcal I$. In every labelled polygon realization of the category \eqref{eq:chords}, the subgroup $G_0$ of cohomology cycle degrees can be generated by at most $d$ elements. There is a labelled concave realization with $G_0=G\cong\Z^d$. In particular, $G_0$ vanishes in every labelled polygon realization if and only if no chosen interval properly contains another.
\end{prop}
\begin{proof}
In a homogeneous minimal model each strictly forward space has dimension at most one. The chain of the $x_i$ gives a spanning tree of the cohomology graph, and each chord gives one fundamental cycle. For every inclusion-minimal interval the proper-block argument in the proof of Corollary~\ref{cor:chord} applies, regardless of the other intervals. The corresponding cycle has degree zero. This leaves at most $d$ generators.

For the converse, keep all the arrows and keep only the products of inclusion-minimal intervals. This still defines a minimal $\Ainf$-category, since the surviving products have no chord inputs. Write $b$ and $\widetilde b$ for the original and new bar operators. We construct a labelled isomorphism from the first structure to the second.

For every nonminimal $[i,j]$ choose an inclusion-minimal $[a,c]$ properly contained in it. Set $F_1=\id$ and prescribe one further corestriction for each $[i,j]$, with $k=(a-i)+1+(j-c)\ge2$, by
\[
 F_k(sx_{i+1},\ldots,sx_a,su_{ac},sx_{c+1},\ldots,sx_j)
       =(-1)^{a-i+1}\frac{\lambda_{ij}}{\lambda_{ac}}\,su_{ij}.
\]
A list on either side of the chord may be empty. These entries have degree zero, since the suspended input and output degrees both equal $1-(j-i)$. The endpoints specify the outer interval uniquely. Set all other nonlinear corestrictions to zero and let $F$ be the induced bar map.

Compare the length-one components of $Fb$ and $\widetilde bF$. On a chain word for a nonminimal interval $[i,j]$, the term $F_1b_{j-i}$ gives $\lambda_{ij}su_{ij}$. The only further term contracts the chosen subinterval first. The prefix of $a-i$ suspended chain arrows contributes $(-1)^{a-i}$, so this term equals $-\lambda_{ij}su_{ij}$. On the other side every nonlinear component of $F$ outputs a chord and no product of $\widetilde b$ accepts a chord. The direct product of the full interval was deleted. Both sides therefore vanish. On a minimal interval the direct products agree. An input word already containing a chord cannot contribute to a nonlinear corestriction after a nonzero contraction, since the contraction would introduce a second chord. These cases exhaust the length-one identities. The bar length filtration makes $F$ invertible.

Take the concave presentation of the second model. The relations in $G$ kill precisely the fundamental cycles of the minimal intervals. The remaining $d$ chord cycles freely generate $G$, and every arrow survives in cohomology. Thus $G_0=G\cong\Z^d$.
\end{proof}

For example take $[0,3]\subsetneq[0,4]$, with both coefficients one and chords $u=u_{03}$ and $v=u_{04}$. The change of model has the single nonlinear entry $F_2(su,sx_4)=-sv$. It retains $v$ as an arrow and removes the fourth product. In the new concave presentation $x_1+x_2+x_3+x_4-v$ generates $G_0=\Z$. With $K_2$ in the second factor, Proposition~\ref{prop:twist} realizes the character taking this generator and $e_2-e_1$ to $-1$. Hence the labelled type of the first factor alone no longer forces condition \textup{(3)}. This example concerns labelled recognition. It makes no assertion about arbitrary derived equivalences or the geometric realization of this sign.

The assertion of Corollary~\ref{cor:chord} is about categories. A general $\Ainf$ comparison need not preserve the displayed chain-level $m_4$ term by term. The examples specify algebraic classes of factors, and geometric realization of a given member is a separate question.

\subsection{The mirror of $\mathbb P^1\times\mathbb P^1$}\label{sec:mirrorcheck}
We illustrate Theorem~\ref{main:ako} using the vanishing cycles and triangle products computed in \cite[Proposition~5.1]{AKO}. We take these products as geometric input.

On the two copies of $\C^\times$ take
\[
       W_1(x)=x+\frac{a}{x},\qquad
       W_2(y)=y+\frac{b\,e^{2\mathrm i\theta}}{y},
       \qquad a>b>0
\]
with $0<|\theta|$ sufficiently small. Make the exact symplectic choices of \cite[Section~5.1]{AKO} and work over $\C$. The two critical value sets are $\{\pm 2\sqrt a\}$ and $\{\pm 2\sqrt b\,e^{\mathrm i\theta}\}$. Their sum is a nondegenerate parallelogram with distinct real parts. The nonzero phase avoids collinearity.

To check Definition~\ref{def:generic}, observe that $x,y$ are independent on the two-dimensional space $\mathcal U$ of the full grid. Thus $v_Q=0$ in \eqref{eq:relations} for a bounded cell. The same holds for a cell using only one factor, since $x$ is injective on each factor line. Each cap using both factors contributes the same line $\ker x$. With $r$ such caps, the sum constraint leaves a kernel of dimension $\max(r-1,0)$. This holds on the open set of independent directions with nonzero abscissas, proving maximal rank.

Each factor is a double cover with a two-point regular fiber. Its two vanishing cycles meet in both points. The arrows have equal degree and the differential vanishes, as in \cite[Lemmas~3.5--3.7]{AKO} for weights $(1,1)$ after rescaling the variable and the potential. Shift the grading of the second object to put both arrows in degree zero. Each factor is then $K_2$.

For the sum start at $\theta=0$ with the ordered collection and gradings of \cite[Proposition~5.1]{AKO}. Transport the distinguished paths along the small deformation from $0$ to $\theta$. The four critical values remain distinct and their real parts keep the order $(0,0),(0,1),(1,0),(1,1)$. By the exact deformation argument in that proof we may compute the category at $\theta=0$. The two middle objects are orthogonal. Each side of the square has two basis arrows of degree zero. In their bases, the two compositions around the square agree on each pair of corresponding basis arrows and the four products form a basis of the diagonal space. There are no composable triples of strictly forward arrows in this graded category.

Now put a two-dimensional degree-zero space on each side of the parallelogram and use the ordinary transposition on the sole mixed tile. This is a Maurer--Cartan system by Lemma~\ref{lem:sorting}. Match the side arrows with the bases above and the four basis tensors on the increasing path with their triangle products. The equality of the two products gives a labelled isomorphism on the minimal categories. The chosen collection generates, so \textup{(1)} holds. Its reference row and column are $K_2$, giving \textup{(2)}. Finally all four entries of $\rho$ in \eqref{eq:ksquare} are one, hence the period is one and \textup{(3)} holds.

The triangle calculation is essential to this argument. The hypothesis of \cite[Lemma~6.4]{AKO} requires both indices to increase strictly at both steps. It does not cover the two paths in Figure~\ref{fig:square}, where one index stays fixed at each step.

\subsection{Support of isolated split solutions}
We now return to the diagonal condition of Theorem~\ref{main:ako}. For a geometric study of vanishing cycles of a sum from a different viewpoint see also the seminar abstract \cite{SL}.

Let $W_\nu=H_\nu+\mathrm i G_\nu$ be holomorphic potentials on Kähler manifolds, with finitely many Morse critical points and distinct critical values. Absorb a common phase in the potentials. For the split metric consider the equation on the plane
\begin{equation}\label{eq:witten}
         (u_\nu)_x+J_\nu(u_\nu)_y=\nabla H_\nu(u_\nu),
                         \qquad \nu=1,2 .
\end{equation}
Use value coordinates $(H_\nu,-G_\nu)$ and assume a critical difference of one factor is never parallel to a critical difference of the other. A line profile has the form $\phi(n\cdot z-c)$, where $n=(\cos\theta,\sin\theta)$ and $\phi$ limits to critical points at the two ends. We consider solutions with sectorial critical limits and these asymptotic profiles, allowing free end shifts. Require independent translations of the two components to preserve the space of solutions under consideration and to act continuously. Suppose a component invariant under a line of translations has the indicated critical limits in the two normal directions.

\begin{prop}\label{prop:split}
Every nonconstant elementary product profile moves in exactly one factor. If a solution with both components nonconstant is isolated modulo common plane translations, it is a pair of line profiles with independent normals. For a fixed such pair the two shifts determine a single common translation orbit. The four sector labels give an elementary interchange.
\end{prop}
\begin{proof}
Substitution of a line profile into \eqref{eq:witten} gives
\[
               \phi'=\nabla\Re(e^{\mathrm i\theta}W_\nu)(\phi).
\]
Along a nonconstant profile the rotated real part strictly increases and the rotated imaginary part is constant. Two moving factors would thus give parallel differences. This proves the first assertion.

Let $S_\nu\subset\R^2$ be the closed subgroup of translations stabilizing $u_\nu$. The preimage of the isolated orbit under independent translations is the open subgroup
\[
                  \operatorname{diag}\R^2+(S_1\times S_2)
                                  \ \subset\ \R^2\times\R^2 .
\]
By connectedness it is the whole group, so $S_1+S_2=\R^2$. The identity components of the two closed subgroups must span the plane. Otherwise a countable union of translates of a proper subspace would cover it, since a closed subgroup of the plane has countably many components. Neither stabilizer contains the plane. Their identity components are therefore two distinct lines. Each map factors through the normal coordinate of its line and solves the profile equation. The two normals are independent, so common translations absorb both shifts. The sector limits are exactly the four combinations of the two pairs of critical endpoints, with the same profile on opposite sides up to reversal.
\end{proof}

For example, if a component with no active ends converges to one critical point with vanishing boundary flux on large circles, then it is constant. Indeed holomorphicity and \eqref{eq:witten} give
\[
      \partial_x H_\nu(u_\nu)-\partial_y G_\nu(u_\nu)
                              =|\nabla H_\nu(u_\nu)|^2 .
\]
Integration on disks forces the right hand side to vanish. The critical points are isolated.

Proposition~\ref{prop:split} is a statement about actual isolated solutions. Suppose the mixed count uses only these solutions, in a basis of profiles matched on opposite sides. If each specified pair is admitted, regular and counted with unit weight up to orientation, its contribution is a single crossing with coefficient $\pm1$. The proposition gives no orientation of an orbit. It also does not imply that a perturbation or a virtual count preserves this support.

\subsection{The remaining geometric problem}
Under \textup{(1)} and \textup{(2)} of Theorem~\ref{main:ako}, the only further input to this criterion is the period test on cohomology. For the families of Corollaries~\ref{cor:firstforest} and~\ref{cor:chord}, this last input is automatic. The comparison concerns products of crossing coefficients around cycles. There is no requirement that each coefficient be positive in the original bases. In particular a change of sign of a single basis vector does not change this test.

Constructing the geometric models requires regularity, compactification, coherent orientations and a comparison with the chosen vanishing cycles. The split equation by itself does not give these statements. Theorem~\ref{main:ts} determines the higher operations up to isomorphism for the product element, and Theorem~\ref{main:recognition} explains when a diagonal geometric model has the same property. Establishing these geometric hypotheses for a general sum is left open.

\appendix
\section{Supported subdivisions and restriction of heights}\label{app:rank}

We prove Theorem~\ref{thm:rank}. The point is to use the freedom to move the two sets of factor points separately. The argument takes place on the active vertices. We restore the unused marks at the end.

\subsection{The projection to the factor labels}
Recall the spaces $W,\mathcal U$ and the map $\pi$ from Section~\ref{sec:rank}. If $\delta_{ij}$ denotes the coordinate vector indexed by an active vertex, then
\[
 \pi(\delta_{ij}-\delta_{kl})=(\delta_i-\delta_k,\delta_j-\delta_l).
\]
The finite edges of a cell connect its finite vertices, including for caps. Since every edge changes one label, the restriction $W_Q\to \mathcal U_Q$ is onto. This applies to the entire drawing as well.

\begin{lem}\label{lem:kernel}
For a supported regular subdivision $\D$ we have
\[
                      \ker\pi=\bigoplus_{Q\in\D}\ker(\pi|_{W_Q}).
\]
\end{lem}
\begin{proof}
A bounded cell moving in both labels has two projected paths in each factor, each running between the same two endpoints. In either projection slopes decrease on the upper path and increase on the lower path. The paths therefore bound a polygon (the decreasing path lies above its chord and the increasing one below it) or are the same single segment. In particular their sets of internal labels are disjoint. For each moving factor the number of labels on this pair of paths is the sum of their lengths, also in the segment case. Hence for a mixed bounded cell the number of finite vertices is the sum of the two label counts. It follows that $\dim\ker(\pi|_{W_Q})=1$. A generator has alternating coefficients $+1,-1$ at the changes of color around the boundary, and zero elsewhere. In fact the two endpoints of each monochromatic run have opposite coefficients and the same stationary label. A pure bounded cell and any cap have zero kernel.

Sweep the finite tiles from top to bottom in decreasing order of the vertical derivative of a strict lifting. Across a nonvertical seam the derivative on the upper tile is larger than the one below. The upper edges of a tile are consequently exposed when it is processed, since any cell above such an edge has already been processed or is an initial cap, and are replaced by its lower edges. Ties among unrelated tiles can be broken arbitrarily. The initial frontier is the upper path of the outside cell, or the concatenation of the lower paths of its caps. It is a forward path and the label projection has zero kernel there.

Suppose a replacement has lower length $s$, with projected lengths $s_X$ in the moving factors. It adds $s-1$ new grid vertices and $s_X-1$ new labels in each moving factor. Indeed an internal vertex on the new lower path lies strictly below the previous frontier at that abscissa. No earlier vertex can be there since the frontier only moves downward. The same argument applies in each projection, as a projected replacement lowers a path or leaves a segment unchanged. Thus the dimension of the kernel of the growing label projection increases by
\[
             (s-1)-\sum_{X\text{ moving}}(s_X-1).
\]
It increases by one exactly for a mixed tile. Its lower path has a change of color at a newly introduced vertex. The alternating vector is nonzero there, so the local vectors are independent by triangularity. We obtain
\begin{equation}\label{eq:kerpi}
               \ker\pi=\bigoplus_{Q\in\D}\ker(\pi|_{W_Q}).
\end{equation}
\end{proof}

Let $h$ be a strict lifting. On each cell its values are affine in the plane coordinates, so they annihilate the local kernel. By \eqref{eq:kerpi}, $h$ modulo a constant is the pullback of an element of $\mathcal U^*$. Writing this element as two functionals on the spaces of label differences and restoring the constant proves \eqref{eq:splitheight}.

\subsection{The dual restriction map}
\begin{proof}[Completion of the proof of Theorem~\ref{thm:rank}]
The dual height space of a cell with active marking is
\[
 T_Q=W_Q\cap\ker(x\pi)\cap\ker(y\pi),
 \qquad S_Q=\pi T_Q=\mathcal U_Q\cap\ker x\cap\ker y,
\]
omitting $y$ for a cap. A strict lifting annihilates every local kernel, so by \eqref{eq:kerpi} it is induced, modulo constants, by a functional $H\in \mathcal U^*$. On $\mathcal U_Q$ we have $H=g_Q^x x+g_Q^y y$, where $g_Q$ is the gradient of the cell and $g_Q^y=0$ for a cap.

Suppose there is a nonzero relation $\sum_{Q\in\mathcal I}v_Q=0$ with $v_Q\in S_Q$ of minimal support. The vectors $v_Q$ have only this scalar dependence up to proportionality, since any second dependence could be used to eliminate one vector. Vary $x$ arbitrarily with $y$ fixed. The spaces $\mathcal U_Q$ are fixed during the variation. We vary only the linear system of relations. Neither a regular drawing nor a strict lifting at the varied coordinates is required. By Definition~\ref{def:generic} the kernels of the matrices in \eqref{eq:relations} form a vector bundle locally. One can solve for pivot variables on a nonvanishing maximal minor. Thus we can extend this relation to a differentiable family, and pair its derivative with the \emph{fixed} $H$. We get
\[
      0=\sum_Q H(\dot v_Q)
             =-\dot x\left(\sum_Q g_Q^x v_Q\right).
\]
The omitted constraint on caps causes no term because $g_Q^y=0$ there. Varying $y$ similarly gives $\sum_Q g_Q^y v_Q=0$. The uniqueness of the scalar dependence forces all gradients on the support to agree. Two different maximal domains of affinity of a convex function cannot have the same gradient. Their supporting planes would coincide and their contact sets would lie in one domain. This contradiction proves independence of the $S_Q$.

Now a relation among the $T_Q$ lies in the local kernels and vanishes by \eqref{eq:kerpi}. This is injectivity of $L_{\D}^*$. On a single factor the same argument uses $\pi=\id$. Any unused mark is interior to a unique cell by the order conditions. Its height minus the interpolated height is an additional coordinate mapping identically to the corresponding cell coordinate. Restoring these marks preserves surjectivity.
\end{proof}

\subsection{Refinements}
\begin{cor}[Refinement and local persistence]\label{cor:ref}
Every prescribed system of supported regular refinements of the cells of a supported regular subdivision is simultaneously realizable. Moreover, all supported regular subdivisions, with their labelled cells and incidences, persist unchanged under sufficiently small perturbations of the sum points, even if the perturbations are independent.
\end{cor}
\begin{proof}
Lift the chosen cell heights simultaneously by Theorem~\ref{thm:rank} and add a small positive multiple of the result to the original lifting. Old bends remain strict. This proves the first assertion.

A strict lifting persists by openness of the bends and local constancy of the kernel dimension at a surjective restriction. Conversely, take a fixed labelled drawing admitting strict heights arbitrarily near the exact sum. The drawing remains embedded at the limit. Indeed one can triangulate the cells and, for caps, truncate at a high common level. The strict turns and the order of vertical rays persist. The triangles keep their orientations and the exterior boundary is mapped homeomorphically onto the limiting convex boundary, so the disk has multiplicity one.

For a nontrivial drawing subtract an affine function on active heights and normalize the residual to norm one. More explicitly, take the orthogonal complement of the varying space of affine functions in \eqref{eq:height}. A subsequence gives a nonaffine weakly convex lifting at the limit. Its maximal domains form a nontrivial supported coarsening. A surviving finite edge cannot be a union of several edges by noncollinearity. In the rooted case a finite region with limiting vertical derivative zero joins a cap. Indeed the derivatives are nondecreasing on a vertical segment going up to the cap. Equality of vertical derivatives across a nonvertical seam forces equality of both affine pieces by continuity. Thus the unbounded regions of the coarsening are again caps. If some seams flattened, each maximal domain inherits a drawing strictly realizable arbitrarily near it by restriction. Its boundary remains convex under these nearby perturbations by the strict turns and the order of the rays. By induction on the number of cells these refinements exist at the limit. The first assertion realizes them simultaneously. Finiteness of the patterns gives a common neighborhood. Incidence orientations for facets transport continuously in the restriction sequences.
\end{proof}

\section{Orientation lines and the cellular identities}\label{app:signs}

\subsection{The map associated to a facet}
For a supported facet $\D$ of $P$, condition \eqref{eq:surj} gives
\begin{equation}\label{eq:res}
     0\longrightarrow \R h_{\D}\longrightarrow V_P
         \longrightarrow\bigoplus_{Q\in\D}V_Q\longrightarrow0 ,
\end{equation}
where $h_{\D}$ is a strict convex height modulo the affine functions. Give the first line its positive ray. The content sets satisfy $U_P=\coprod_{Q\in\D}U_Q$. To see this, assign a mark to the cell into whose interior a very short upward ray with a small left tilt points. The left tilt resolves the vertical seams. It exits the exterior exactly at the marks omitted from $U_P$. The rule is compatible with iterated subdivision.

Order the cells, taking bounded cells first in an arbitrary order and then caps from left to right. Group the two types of lines in \eqref{eq:or}, applying the graded symmetry. Take the normal first in \eqref{eq:res} and concatenate the determinants of the content sets. This gives a map $\bigotimes O_Q\to O_P$ of degree one. Tensor it with the degree-zero pasting, first bringing all orientation lines in front of the coefficient factors. The result is graded symmetric in the bounded inputs and ordered in the cap inputs. A choice of a different order for bounded cells gives precisely the Koszul symmetry on those slots.

\subsection{The two flags of a subdivision}
\begin{proof}[Proof of the cellular assertion of Proposition~\ref{prop:d2}]
We write $\mathcal Q=\mathcal Q_X$. Since $\mathcal Q$ is odd, $\mathcal Q^2$ is a coderivation. It is enough to project to the finite and rooted cogenerators. Indeed, by induction on total length the reduced coproduct of the first possible nonzero value is zero. In mixed bidegree $(k,n)$ with $k,n>0$, the cut with all finite inputs on the left and all bar inputs on the right detects the element. In the pure bidegrees the primitives are exactly the cogenerators of the symmetric and tensor coalgebras. This argument uses the coaugmentations at the objects.

The differential terms cancel because the pastings are chain maps and the maps on the lines have degree one. For the two-facet terms it suffices to project to cogenerators. Each nested composition is a supported subdivision obtained by refining a single cell of a facet by a facet. The refinement argument in Corollary~\ref{cor:ref}, which uses only \eqref{eq:surj}, shows it is regular. The dimension difference $d_P-\sum_Q d_Q$ adds under refinement, so its cone has dimension two.

Let $\D$ be this final subdivision. Its closed cone of convex heights in $\ker L_{\D}$ is pointed and two-dimensional, hence has precisely two extremal rays. Each ray determines a coarsening $\D_0$ by joining the cells whose affine pieces agree. Its strict cone is the relative interior of that ray, since the seams on which equality holds cut out the corresponding face. The coarsening is supported. An internal edge retained by it is an old edge, since no three points are collinear and a vertical ray is determined by its abscissa. All unused marks remain interpolated.

Write $\D_Q$ for the refinement of $Q\in\D_0$ induced by $\D$. The restriction maps give an exact sequence
\[
    0\longrightarrow\ker L_{\D_0}\longrightarrow\ker L_{\D}
            \longrightarrow\bigoplus_{Q\in\D_0}\ker L_{\D_Q}
            \longrightarrow0 .
\]
Surjectivity follows by lifting a tuple by $L_{\D_0}$ and using transitivity of restriction. The right hand side is one-dimensional. Every nontrivial regular refinement has a positive-dimensional cone, so precisely one cell has been refined, by a facet. Conversely each flag with two facet steps gives one such ray. It follows that exactly two flags contribute to each labelled final subdivision.

To compare the signs, regard the incidence map as the insertion of a positive normal of degree one followed by degree-zero determinant identifications, permutations and contractions. In a nested composition let the inner map occur after a prefix of total degree $D$. The sign $(-1)^D$ in the coderivation is cancelled by moving the new normal through that prefix to the front of the terminal factors. In both flags we are left with the outer normal followed by a lift of the inner normal. All other determinants and all contractions agree by the transitivity of the content partition and of evaluation. The unshuffle signs give the same chosen order of the labelled terminal inputs.

In the plane $\ker L_{\D}$ the first vector points along one extremal ray and the second points into the cone modulo that ray. Interchanging the two extremal rays reverses the orientation of this ordered basis. The two terms therefore cancel. This proves $\mathcal Q^2=0$.
\end{proof}

\subsection{Unused marks}
\begin{lem}\label{lem:marks}
Adding an interior mark to a cell, with its interpolated height, does not change the incidence map under the canonical cancellation of the new height and content factors. The assertion holds for finite and rooted cells.
\end{lem}
\begin{proof}
Append one interior mark to the ambient and the affected cell lists, say cell $k$. Subtract its interpolated height so that the new coordinate restricts identically to the new cell coordinate. In both lines insert the cancelling height and content coordinates at the end, moving the height past the old content. With $m=m_P$, $m_i=m_{Q_i}$ and $d_i=d_{Q_i}$ the total parity change is
\[
 (m+m_k)+\sum_{i>k}(d_i+m_i)+
                      \sum_{i<k}m_i+\sum_{i>k}d_i\equiv 0\pmod 2 .
\]
The first term comes from the two insertions, the second from moving the added coordinates into the $k$th lists, and the last two sums from interleaving the two types of lines. The equality uses $\sum m_i=m$. The total degrees are unchanged. Repeat for all extra marks. Elementary cap frames, joins and the single insertion then identify the normalized maps before and after adding the marks.
\end{proof}

\subsection{The two subdivisions of the pentagon}\label{app:pentagon}
We compute the two contributions to the finite Maurer--Cartan equation for Figure~\ref{fig:area}. Write
\[
     (O,P,M,Q,L,T)=(c_{00},c_{10},c_{01},c_{11},c_{20},c_{21}).
\]
For the computation take $O=(0,0)$, $P=(1,2)$, $M=(2,1)$, $L=(4,0)$, $Q=P+M$ and $T=L+M$. These coordinates give the same two subdivisions as in the figure. All strict bends and determinant signs below persist under a sufficiently small generic change of the factor coordinates.

Take degree-zero lines on the three horizontal edges $e_1,e_2,e_{02}$ and on the vertical edge $f$. Give the triangle $e_1 e_2\mapsto e_{02}$ coefficient one in the coordinates of Definition~\ref{def:coords}. Use the ordinary switches. Since $s_{e_1}>s_f>s_{e_{02}}>s_{e_2}$, where $s$ denotes slope, the possible sweeps from the upper to the lower path are
\[
 \begin{aligned}
  \D_2:\quad &e_1 f e_2\longmapsto e_1 e_2 f\longmapsto e_{02} f,\\
  \D_3:\quad &e_1 f e_2\longmapsto f e_1 e_2\longmapsto f e_{02}
                          \longmapsto e_{02} f.
 \end{aligned}
\]
Indeed the first replacement must exchange $f$ with one of its neighbors, after which each step is forced. Write $[u/l]$ for a cell with upper and lower vertex lists $u,l$. The cell orders given by the sweeps are
\[
 \begin{aligned}
 \D_2&=\big([PQT/PLT],[OPL/OL]\big),\\
 \D_3&=\big([OPQ/OMQ],[MQT/MT],[OMT/OLT]\big).
 \end{aligned}
\]
The point $M$ is an unused mark of $[OPL/OL]$ in $\D_2$.

\begin{figure}[htb]
\centering
\begin{tikzpicture}[x=.92cm,y=.88cm,pt/.append style={inner sep=1.35pt}]
\foreach \shiftx/\mode in {0/2,7.9/3}{
\begin{scope}[shift={(\shiftx,0)}]
\coordinate (O) at (0,0);\coordinate (P) at (1,2);\coordinate (M) at (2,1);
\coordinate (Q) at (3,3);\coordinate (L) at (4,0);\coordinate (T) at (6,1);
\ifnum\mode=2
\fill[teal!9] (P)--(Q)--(T)--(L)--cycle;
\fill[brick!8] (O)--(P)--(L)--cycle;
\draw[thick,ink!75] (P)--(L);
\else
\fill[teal!9] (O)--(P)--(Q)--(M)--cycle;
\fill[brick!8] (M)--(Q)--(T)--cycle;
\fill[teal!9] (O)--(M)--(T)--(L)--cycle;
\draw[thick,ink!75] (O)--(M)--(Q) (M)--(T);
\fi
\draw[very thick,teal] (O)--(P)--(Q)--(T);
\draw[very thick,brick] (O)--(L)--(T);
\foreach \v/\pos in {O/below,P/above left,Q/above,L/below,T/right}{
\node[pt,label={\pos:$\v$}] at (\v) {};}
\ifnum\mode=2
\node[pt,draw=ink,fill=white,label=below:$M$] at (M) {};
\else
\node[pt,label=below right:$M$] at (M) {};
\fi
\node at (3,-.76) {$\D_{\mode}$};
\end{scope}}
\end{tikzpicture}
\caption{The two facets. The hollow point on the left receives the interpolated height of the triangular cell. On the right it is a vertex of three cells.}
\label{fig:pentfacets}
\end{figure}
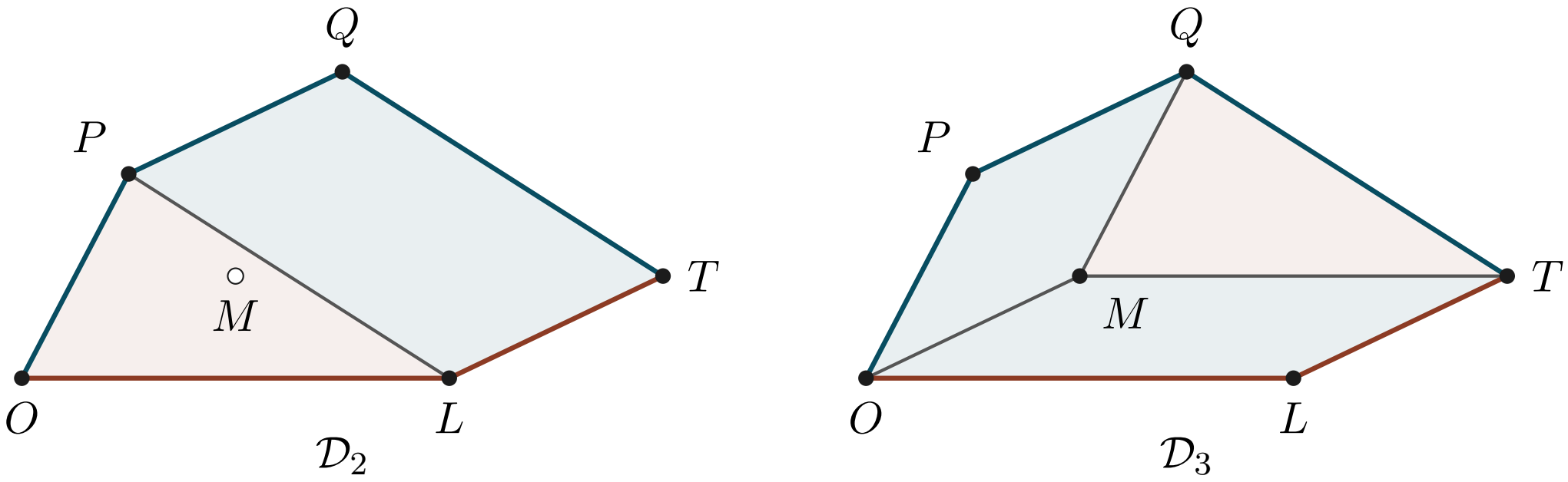

Order marks and content by abscissa. For the frame of $V_R$ set the first three heights to zero for a bounded cell $R$, and the first two for a cap. Use the remaining coordinates in order. For a facet with cells $R_1,\ldots,R_t$, write $K$ for the restriction matrix in these frames, and $h$ for a positive generator of its kernel. In the degree-zero coefficient calculation the incidence sign before normalizing the cap frames is
\[
  \operatorname{sgn}\det[\,h\mid K^{\mathsf t}\,]\,
  (-1)^{\sum_{i<j}m_{R_i}d_{R_j}}\,
  \operatorname{sgn}(U_{R_1},\ldots,U_{R_t}\to U_R),
\]
where the last sign orders the concatenated content lists. Indeed $K^{\mathsf t}(KK^{\mathsf t})^{-1}$ is a right inverse when the target is nonzero and $\det(KK^{\mathsf t})>0$.

In the ambient coordinates $(h_Q,h_L,h_T)$ the two restrictions and strict rays are
\[
 \begin{aligned}
 K_2&=\begin{pmatrix}-1&-1&1\\0&1&0\end{pmatrix},\qquad&
 h_2&=(1,0,1)^{\mathsf t},\\
 K_3&=\begin{pmatrix}1&0&0\\0&-1&1\end{pmatrix},&
 h_3&=(0,1,1)^{\mathsf t}.
 \end{aligned}
\]
The first ray is represented by $\max(0,(2x+3y-8)/7)$ and bends across $PL$. For the second the three affine pieces on the indicated cells are $0$, $(2x-y-3)/8$ and $(x-2y)/4$, respectively, with the height given by their maximum. Both determinants are negative. The interleaving sign is negative for both lists, and the content permutations have signs $-1,+1$, respectively. The finite incidence signs are therefore $-1,+1$.

To evaluate $J_R$ use the same formula on the rooted facet of Definition~\ref{def:coords}, taking $R$ first. For a two-step lower path with break at $x_*$, the cap generator is normalized by the join with height $\max(0,x-x_*)$. For a single edge take the chosen coordinate frame. The signs are
\[
\begin{array}{c|rrr}
 R &\text{rooted incidence}&\text{lower join}&J_R\\ \hline
 {[PQT/PLT]}&-1&-1&+1\\
 {[OPL/OL]}&-1&+1&-1\\ \hline
 {[OPQ/OMQ]}&-1&-1&+1\\
 {[MQT/MT]}&+1&+1&+1\\
 {[OMT/OLT]}&+1&-1&-1
\end{array}
\]
For instance the insertion for $[PQT/PLT]$ has matrix $(-1,1)$, positive ray $(1,1)^{\mathsf t}$ and one content inversion. The lower join has matrix $(1,0)$, ray $(0,1)^{\mathsf t}$ and no other sign. Dividing the two incidences gives $J_R=+1$ in this row.

Finally the input coefficients are one in the $J_R$-coordinates. Each contribution is the finite incidence times the product of the inverse coordinate signs. The two contributions are $(-1)(+1)(-1)=+1$ and $(+1)(+1)(+1)(-1)=-1$. They cancel in the same output frame.

\end{document}